\documentclass[reqno, 11pt]{article}

\usepackage[utf8]{inputenc}	
\usepackage[T1]{fontenc}
\usepackage[english]{babel} 
\usepackage{amsmath}
\usepackage{comment,bbm,ulem}
\usepackage{mathtools}
\usepackage{mathrsfs}
\usepackage{amssymb,amsfonts}
\usepackage{amsthm}
\usepackage{array}
\usepackage{xcolor}
\usepackage{multirow}
\usepackage{todonotes}
\usepackage{bm}
\usepackage{lineno}
\usepackage[pdftex,
colorlinks=true, 
linkcolor=blue, 
citecolor=blue, 
pagebackref=false, 
]{hyperref}
\usepackage{algorithm}
\usepackage{algpseudocode}

\usepackage{transparent}

\usepackage{enumitem}

\usepackage{fontawesome5}

\usepackage{graphicx}
\usepackage{subcaption}

\usepackage{dsfont}

\usepackage{hyperref}
\usepackage{vmargin}
\setmarginsrb{3.5cm}{2cm}{3.5cm}{2cm}{0cm}{1cm}{0cm}{1.5cm}

\allowdisplaybreaks[3]

 {\everymath{\displaystyle\everymath{}}\array}%
 {\endarray}

\theoremstyle{plain}
\newtheorem{theorem}{Theorem}
\newtheorem{proposition}[theorem]{Proposition}
\newtheorem{lemma}[theorem]{Lemma}

\newtheorem{definition}[theorem]{Definition}

\theoremstyle{remark}
\newtheorem{example}[theorem]{Example}
\newtheorem{remark}[theorem]{Remark}

\newcommand{\R}{\mathbb{R}}

\newenvironment{frcseries}{\fontfamily{frc}\selectfont}{}

\def\<{{\langle}}
\def\>{{\rangle}}

\def\1Lip{1\text{-Lip}}

\def\dd{\mathrm{d}}

\DeclareMathOperator*{\argmax}{arg\,max}
\DeclareMathOperator*{\argmin}{arg\,min}
\DeclareMathOperator{\interior}{int}

\title{Regularized mean-field optimization problems: \\
A conditional gradient approach in the flat geometry}

\author{Pierre Lavigne
\thanks{
Université Côte d'Azur, CNRS, Laboratoire J.A. Dieudonné,   
06108 Nice, France;
Emails:  \texttt{pierre.lavigne@univ-cotedazur.fr};
P. Lavigne  acknowledge the financial support of the European Research Council (ERC) under the European Union's Horizon Europe research and innovation program (ELISA project, Grant agreement No. 101054746). Views and opinions expressed are however
those of the author only and do not necessarily reflect those of the European Union or the
European Research Council Executive Agency. Neither the European Union nor the granting
authority can be held responsible for them.
}
}

\date{\today}

\begin{document}
\maketitle

\begin{abstract}
We study regularized mean-field optimization problems over the space of probability measures, with possibly non-convex energy functionals and three classes of regularization: entropy, Fisher information, and \(L^p\)-norm regularization. We propose a generalized conditional gradient algorithm based on the flat geometry of the space of measures, which linearizes the energy functional while preserving the regularization term.
We establish existence of solutions and first-order optimality results and establish convergence rates. In the general non-convex setting, we derive sublinear convergence estimates for the minimum exploitability. Under convexity, we obtain an \(O(n^{-1})\) convergence rate for the primal gap, while relative strong convexity and relative smoothness yield linear convergence rates. We also identify broad classes of energy functionals satisfying these assumptions.
Finally, we develop several extensions, including a multi-measure formulation and a stochastic version of the algorithm. Numerical experiments on distribution approximation, generative modeling, and neural network training illustrate the theoretical results and the versatility of the proposed approach.
\end{abstract}

{\small Keywords: Mean-field optimization; Mean-field machine learning; Conditional gradient; Convergence analysis; Relative convexity; Relative smoothness.
\vskip 4pt

}
\tableofcontents

\section{Introduction}

Let $\Omega \subseteq \mathbb{R}^d$ be either $\mathbb{R}^d$ itself or a nonempty, convex, and compact subset with smooth boundary. Denote by $\mathcal{P}(\Omega)$ the set of Borel probability measures on $\Omega$. We consider the following regularized mean-field optimization problem:
\begin{equation} \label{pb:mean-field}
    \tag{P}
    \inf_{m \in \mathcal{P}(\Omega)} \mathsf{F}(m)
    \coloneqq
    \inf_{m \in \mathcal{P}(\Omega)}
    \big\{ \mathsf{G}(m) + \varphi(m) \big\}.
\end{equation}
Here, $\mathsf{G} \colon \mathcal{P}(\Omega) \to \mathbb{R}$ denotes an energy functional, assumed to be differentiable in the flat sense, but not necessarily convex, while $\varphi \colon \mathcal{P}(\Omega) \to \mathbb{R}$ is a regularization functional. Problems of this form naturally arise in mean-field approaches to machine learning, where optimization over probability measures provides a flexible framework for describing distributions of model parameters, approximate target distributions, and interacting particle systems. In this work, we focus on three classes of regularization functionals, namely entropy, Fisher information, and $L^p(\Omega)$ regularization, which lead to different algorithmic and analytical properties.

To address this class of problems, we develop a generalized conditional gradient (which we simply call conditional gradient) method on the space of probability measures, equipped with the flat geometry. The key idea is to exploit the linear structure of the space of measures while retaining the regularization term in each optimization step. More precisely, given the current iterate $m_k$, we compute a new measure $\mu_k$ by solving the semi-linearized subproblem
\begin{equation*}
    \mu_k \in \argmin_{\mu \in \mathcal{P}(\Omega)}
    \left\{
        \int_{\Omega}
        \frac{\delta \mathsf{G}}{\delta m}(m_k)(x)
        \dd \mu(x)
        + \varphi(\mu)
    \right\}.
\end{equation*}
In this formulation, the smooth part of the objective is linearized, while the regularization term is left unchanged. We then update the current iterate through a convex combination
\begin{equation*}
    m_{k+1} = \theta_k \mu_k + (1-\theta_k)m_k,
\end{equation*}
where $(\theta_k)_{k\in\mathbb{N}}$ is a sequence of step sizes taking values in $[0,1]$. This formulation preserves the regularization structure at every iteration.

This article aims to establish a unified framework for addressing regularized mean-field optimization problems with a broad range of energy and regularization terms,  based on the conditional gradient method.

\paragraph{Mean-field optimization}
Mean-field optimization, which consists in minimizing a functional over the space of probability measures, has emerged as a powerful framework for studying large-scale optimization problems involving distributions of interacting particles or model parameters. Such problems arise naturally in multi-agent systems \cite{bonnans2023large,liu2026mean} and have attracted growing interest in machine learning and statistics \cite{chu2019probability}. A central motivation comes from the analysis of neural networks: in the mean-field regime, the training of an overparameterized two-layer network is recast as the optimization of a convex functional over the distribution of its parameters, which yields global convergence guarantees for gradient-based methods despite the non-convexity of the landscape in parameter space \cite{chen2023entropic,chizat2018global, mei2018mean, rotskoff2022trainability, sirignano2020mean}. The same formalism arises in variational inference, kernel and Stein methods, sampling, and the training of generative models, where one seeks a measure that best fits a target distribution or a given objective \cite{arbel2019maximum,caucheteux2026unifying,liu2016stein}.

From a mathematical standpoint, a natural framework is provided by Wasserstein gradient flows and the associated differential calculus on the space of measures \cite{ambrosio, jordan1998variational, santambrogio2015}, while an alternative viewpoint relies on the first-order optimality conditions expressed through the flat derivative of the functional. When the energy is convex, entropic regularization leads to mean-field Langevin dynamics, for which exponential rate of convergence to the unique minimizer has been established under suitable log-Sobolev inequalities \cite{chizat2022mean, chen2024uniform, hu2021mean, nitanda2022convex}. More recently, Fisher information has been investigated in order to regularize mean-field optimization problems \cite{claisse2026mean}.

\paragraph{Numerical methods}

Several numerical methods have been proposed in the literature to find the
minimum of a mean-field mapping. The JKO scheme, introduced in
\cite{jordan1998variational} and later developed in \cite{Santambrogio2017},
consists in performing implicit Wasserstein proximal steps. 
Its practical
implementation requires solving a variational problem in the space of measures
at each iteration, which has been addressed through Dykstra’s algorithm
\cite{peyre2015entropic}, primal-dual methods \cite{carrillo2022primal}, or neural methods \cite{fan2021variational} to name a few.
An 
alternative is the explicit Euler discretization of the Wasserstein gradient
flow, which amounts to simulating an interacting particle system. When $\varphi$
is the entropy, the gradient flow converges toward a Fokker-Planck equation of second order, whose drift is the Lions (or Wasserstein) gradient of the energy $\mathsf{G}$, as the discretization stepsize tends to zero.  The corresponding interacting particle system is a system of Mckean-Vlasov stochastic differential equations, also known as mean-field Langevin
dynamics \cite{arbel2019maximum,hu2021mean, chizat2022mean, nitanda2022convex}. 

Alternatively to the JKO scheme, mirror descent algorithm has been studied.
In this framework, each iteration is obtained by minimizing the descent direction with respect to a Bregman divergence that encodes the underlying geometry of the ambient space.  In \cite{bonet2024mirror} the author designs a Bregman divergence tailored to the Wasserstein geometry. By contrast, \cite{aubin2022mirror} and \cite{chizat2022convergence} study ordinary and entropic mirror descent on the probability simplex, employing the negative entropy as mirror map and thus the Kullback–Leibler divergence as Bregman distance.

Despite the extensive literature on optimization over probability measures, designing algorithms that combine computational tractability with rigorous convergence guarantees remains a central challenge. Existing approaches typically rely on Wasserstein gradient flows, proximal schemes, or mirror descent, each of which exploits a different geometric structure of the space of probability measures. Our approach takes a complementary perspective: rather than directly discretizing a Wasserstein gradient flow or constructing proximal steps, we exploit the linear structure of the space of measures and develop a conditional gradient scheme for regularized mean-field optimization. This allows us to incorporate potentially non-differentiable regularization terms directly into the algorithmic updates, while retaining a structure that is amenable to theoretical analysis and particle-based numerical implementations.

The conditional gradient algorithm, also called the Frank–Wolfe method, was originally proposed in \cite{frank1956algorithm} for constrained optimization problems in finite-dimensional Euclidean spaces. Comprehensive introductions and surveys can be found in \cite{braun2025conditional,jaggi2013revisiting}. Beyond the classical setting, the method has been generalized to infinite-dimensional Hilbert spaces \cite{bredies2009generalized} and, more recently, to Banach spaces \cite{kunisch2021fast}. In the last few years, these extensions have been carried over to the space of measures in the non-regularized setting: in the flat geometry case \cite{bonnans2023large,yu2026deterministic} or 
in the Wasserstein geometry case, in the context of mean-field Distributionally Robust Optimization (DRO) \cite{kent2021modified}. 

The work most closely related to our approach is \cite{chen2023entropic}. In the context of two-layer neural network training with entropic regularization, the authors introduce a procedure referred to as ``entropic fictitious play''. Although developed from a slightly different perspective, their Algorithm 1 exactly coincides with ours when the regularization is given by the entropy, the energy functional $\mathsf{G}$ corresponds to a neural network loss penalized by a coercive potential, and $\Omega = \mathbb{R}^d$. Our work can therefore be viewed as a generalization of their approach, extending the framework to a broader class of regularization functions and energy functionals. Beyond this extension, our analysis and numerical framework also allow us to investigate the choice of step sizes and the use of acceleration strategies in certain settings.

\paragraph{Main results}

The main contribution of this work is the development and theoretical analysis of a conditional gradient framework for regularized mean-field optimization. Our approach provides a unified treatment of several regularization mechanisms that naturally arise in mean-field optimization and machine learning, including entropy, Fisher information, and $L^p(\Omega)$ regularization. We establish existence and optimality results, derive convergence guarantees under different convexity assumptions, and identify conditions under which linear convergence can be achieved. Beyond the theoretical analysis, we develop algorithmic extensions and numerical implementations that illustrate the applicability of the proposed framework to generative modeling and mean-field neural network training.

We consider two settings for the underlying parameter space: $\Omega = \mathbb{R}^d$ and $\Omega \subset \mathbb{R}^d$, where the latter is assumed to be bounded and convex, possibly with smooth boundary.

Our analysis is structured in decreasing order of generality, starting from the least restrictive setting. We first consider the general case in which no convexity assumption is imposed on the energy mapping $\mathsf{G}$. In this setting, we establish the existence and uniqueness of a minimizer for the semi-linearized problem (Lemma \ref{lemma:existence-uniqueness}). Following the finite-dimensional framework of \cite{jaggi2013revisiting}, we introduce the notion of exploitability (see \eqref{def:sigma-m}) and show that a point in $\mathsf{F}$ is stationary if and only if its exploitability vanishes, in the spirit of \cite{lacoste2016convergence}. Furthermore, we prove that Problem \eqref{pb:mean-field} admits at least one global minimizer $m \in \mathcal{P}(\Omega)$ (Proposition \ref{lemma:optimality}). Any such minimizer is characterized by the following first-order optimality condition:
\begin{equation*}
    \frac{\delta \mathsf{F}}{\delta m}(m)(x) = \mathrm{const}, \quad \dd x \text{ almost everywhere}.
\end{equation*}
We emphasize that the case of Fisher information regularization requires particular care and deserves separate consideration. Indeed, the Fisher information is not differentiable in general. Nevertheless, we show that it becomes differentiable at stationary points, and thus $\mathsf{F}$ is flat-differentiable at $m$ as mentionned above. 

Building on these preliminary results, and following the approach of \cite{lacoste2016convergence}, we establish convergence rates of order $O(\ln(n)^{-1})$ and $O(n^{-1/2})$ for the minimum exploitability along the sequence generated by the conditional gradient algorithm \ref{alg:GCG-varphi}, under suitable assumptions on the step-size sequence.

We then turn to the convex setting, where $\mathsf{G}$ is assumed to be convex. In this case, similar to the finite dimensional-setting \cite{jaggi2013revisiting}, we show that exploitability can serve as a certificate of the primal gap (Lemma \ref{lemma:varepsilon-leq-sigma}), a property that is particularly useful in numerical implementations, as it provides a computable criterion for monitoring the algorithm's convergence. Moreover, as in the finite-dimensional setting, we recover an $O(n^{-1})$ convergence rate for the primal gap (Theorem \ref{thm:convergence-convex}).

Finally, drawing on the framework developed in \cite{aubin2022mirror}, we identify a regime in which the regularization term $\varphi$ is relatively strongly convex and the energy mapping $\mathsf{G}$ is relatively smooth. Under these assumptions, we establish linear convergence rates for both the primal gap and the exploitability, of order $O(\lambda^n)$ for some $\lambda \in (0,1)$, provided that the step-size sequence $(\theta_k)_{k\in\mathbb{N}}$ is suitably chosen, either explicitly or through an appropriate line-search rule.  

We provide examples of energy functionals \(\mathsf{G}\) satisfying the relative smoothness assumption with respect to each Bregman divergence associated with the regularizations considered in this work, both in the case \(\Omega = \mathbb{R}^d\) and when \(\Omega \subset \mathbb{R}^d\) is compact. More precisely, under suitable assumptions on \(U\), \(k\), \(f\), and \(g\), depending on the regularization under consideration (see Section \(\ref{sec:relative-strong-Lip}\)), we show that functionals of the form
\[
\mathsf{G}(m)
=
\int_{\Omega} U(x)\,\mathrm{d}m(x)
+
\frac{1}{2}
\int_{\Omega \times \Omega}
k(x,y)\,\mathrm{d}m(x)\,\mathrm{d}m(y)
+
f\left(
\int_{\Omega} g(x)\,\mathrm{d}m(x)
\right)
\]
satisfy the relative smoothness assumption whenever \(\Omega\) is compact and convex. We further establish that this regularity remains valid when \(\Omega = \mathbb{R}^d\), provided that the interaction kernel \(k\) vanishes. These results complement and extend those of \cite{aubin2022mirror}.

\paragraph{Discussion}
We next present several extensions of our analysis and algorithmic framework. We first discuss alternative regularization functionals and provide formal, albeit heuristic, derivations of the corresponding algorithms. In particular, using the Benamou–Brenier formulation, we show that regularizing the mean-field optimization problem with the squared $2$-Wasserstein distance reveals a connection with finite-horizon variational mean-field games, featuring a quadratic running cost and a terminal mean-field interaction. In this setting, the conditional gradient algorithm naturally falls within the framework developed in \cite{lavigne2023generalized}.

We then extend the conditional gradient algorithm in two directions. First, we consider optimization problems in which the energy functional depends on a vector of measures, a setting that naturally arises in multi-layer neural network training. In this framework, we highlight that the update of each component of the measure vector can be computed independently and thus in parallel at each iteration.

We also introduce a stochastic variant of the conditional gradient algorithm, inspired by \cite{bonnans2023large}, in which the step size is interpreted as a random resampling rate. This variant is motivated by a practical issue arising when the measures are represented by empirical distributions. Indeed, successive convex combinations of empirical measures generally lead to an ever-increasing support size, making the algorithm increasingly costly to implement. Our approach circumvents this issue by interpreting the step size as the proportion of particles to be resampled from the current support and replaced at each iteration. This allows us to maintain a constant support size throughout the algorithm.

Finally, we investigate the continuous-time limit of the conditional gradient algorithm as the step size \(\theta\) vanishes. This limit is governed by a linear ordinary differential equation on the space of measures. We also explore its connection with the mean-field Schr{\"o}dinger equation introduced in \cite{claisse2026mean}.

\paragraph{Numerical experiments}
Finally, we present several numerical experiments in the entropic regularization setting.

We first consider a one-dimensional example in which the energy functional $\mathsf{G}$ is given by the maximum mean discrepancy (MMD) with respect to a prescribed bimodal target measure supported on a compact interval. This example falls within the relatively strongly convex and smooth regime identified in our theoretical analysis, and allows us to empirically illustrate the linear convergence rate established above.

We then consider a generative modeling problem, again based on minimizing the maximum mean discrepancy with respect to a target distribution. At each iteration, the mean-field Gibbs measure is approximated using reflected Unadjusted Langevin Algorithm, while the new measure is constructed through the resampling procedure introduced in our stochastic conditional gradient algorithm. This approach prevents the support size of the empirical measures from growing throughout the iterations.

Next, we investigate the training of neural networks with either one hidden layer (convex setting) or two hidden layers (non-convex setting), considering both a toy data-fitting problem and the MNIST classification task. In the single hidden layer setting, both problems fall within the convex framework of our analysis, up to a quadratic regularization term in the MNIST case.

For the data-fitting problem, we consider two discretization strategies for the underlying probability measure space: fixed-support empirical measures, in which the weights are optimized, and Gaussian mixtures with fixed means and variances, in which the mixture weights are optimized. For both approaches, we empirically recover the predicted $O(n^{-1})$
 convergence rate of the primal gap across all activation functions considered in the single-hidden-layer setting.

Finally, we investigate the MNIST classification task. The probability measure space is approximated through a particle-based discretization, with particle dynamics simulated using the Unadjusted Langevin Algorithm (ULA). The resulting test accuracy reaches up to $92\%$ and $95.5\%$ for the one and two hidden layer architectures, respectively.
These experiments demonstrate the applicability of our framework to large-scale learning problems in both convex and non-convex settings. We mention the work of \cite{de2025mean}, which, to the best of our knowledge, is the only existing reference on training mean-field neural networks for MNIST classification. The authors train the network using consensus-based optimization (CBO), but do not report any classification accuracy.

\paragraph{Organization}
The rest of the article in organized as follows. 
Section \ref{sec:def-ass} introduces the main definitions and assumptions used throughout the article, together with examples of convex and non-convex energy functionals.
In Section \ref{sec:conditional-gradient}, we introduce the conditional gradient algorithm \ref{alg:GCG-varphi} and establish our main theoretical results. Proposition \ref{lemma:optimality} establishes the existence of a stationary point and characterizes it through a first-order optimality condition. Under the convexity assumption on the energy functional, this stationary point is unique. In the general non-convex setting, we establish quantitative convergence estimates for the minimum exploitability along the generated sequence (Lemma \ref{lemma:min-exploit}). In the convex case, we derive a sublinear convergence rate for the primal gap (Theorem \ref{thm:convergence-convex}). Finally, under relative strong convexity and relative smoothness assumptions, we establish a linear convergence rate (Theorem \ref{thm:main-conv-exp}).
Section \ref{sec:extensions-gradient-flows} is devoted to extensions of our framework. We consider alternative regularization functionals and introduce two variants of the conditional gradient algorithm: an extension to the multi-measure setting and a stochastic version. We also investigate the gradient flows induced by the algorithm in the vanishing step-size regime, for the different regularization functionals considered.
Finally, Section \ref{sec:num} presents our numerical experiments, illustrating the theoretical results and the various algorithmic extensions.

\section{Definitions and assumptions} \label{sec:def-ass}

This section introduces the main definitions and assumptions used throughout the article. Subsection \ref{sub:def} presents the fundamental definitions, while Subsection \ref{sub:assumptions} sets out the assumptions underlying our analysis. Finally, Subsection \ref{subsection:exemples} provides examples of energy functionals that are either convex or non-convex with respect to the flat geometry.

\subsection{Definitions} \label{sub:def}

\paragraph{Spaces} When $\Omega$ is a closed set, we denote $\interior (\Omega)$ its interior and $\partial \Omega$ its boundary. 
We denote $\mathcal{C}_b(\Omega)$ the set of bounded continuous functions on $\Omega$. We denote $\mathcal{C}^{k,\alpha}(\Omega)$ the set of $k \in \mathbb{N}^*$ times differentiable continuous functions, with $\alpha \in (0,1]$ H{\"o}lder continuous $k$-th derivative.
We denote $\mathcal{P}(\Omega)$ the space of probability measures over $\Omega$. Let $p \geq 1$, we define the set of probability measure with finite $p$-order moment

\begin{equation*}
\mathcal{P}_p(\Omega) = \left\{ m \in \mathcal{P}(\Omega) : \int_{\Omega} |x|^p  \mathrm{d}m(x) < +\infty \right\}.
\end{equation*}
Given a probability measure $m$ on $\Omega$, we denote by $L_m^2(\Omega)$ the space of (equivalence classes of) $m$-measurable functions $u \colon \Omega \to \mathbb{R}$ such that
\begin{equation*}
    \int_{\Omega} |u(x)|^2  \mathrm{d}m(x) < +\infty.
\end{equation*}
For any $k \geq 1$, we denote by $H^k_m(\Omega)$ the Sobolev space of functions $u \in L^2_m(\Omega)$ whose weak derivatives $(D^i u)_{i \in \{1,\ldots, k\}}$ exists and belongs to $L^2_m(\Omega)$. It is equipped with the norm
\begin{equation*}
    \|u\|_{H^k_m(\Omega)}^2 \coloneqq \sum_{i \in \{1,\ldots, k\}}\|D^i u\|_{L^2_m(\Omega)}^2.
\end{equation*}
When $m$ is the Lebesgue measure we omit the notation: typically we write $L^2(\Omega) \coloneqq L^2_{\text{Leb}}(\Omega)$ and $H^k(\Omega) = H^k_{\text{Leb}}(\Omega)$.

\paragraph{Distances}
Let $p \geq 1$. For $m,\nu \in \mathcal{P}_p(\Omega)$, the $p$-Wasserstein distance is defined by
\begin{equation*}
\mathsf{W}_p(m,\nu)
= \left( \inf_{\pi \in \Pi(m,\nu)} \int_{\Omega \times \Omega} |x - y|^p  \mathrm{d}\pi(x,y) \right)^{\frac{1}{p}},
\end{equation*}
where $\Pi(m,\nu)$ denotes the set of probability measures on $\Omega \times \Omega$ with marginals $m$ and $\nu$. 
We also define the total variation distance by
\begin{equation*}
\mathsf{TV}(m,\nu)
= \sup_{\|\varphi\|_{\infty} \leq 1} \int_{\Omega} \varphi  \mathrm{d}(m - \nu).
\end{equation*}

\paragraph{Functionals}
Three fundamental functionals play a central role in the regularization of mean-field problems: the entropy, the Fisher information and the $L^p$ norm for $p > 1$. Let $m \in \mathcal{P}(\Omega)$ and assume that $m$ is absolutely continuous with respect to the Lebesgue measure, with density $\rho$, i.e., $m = \rho\mathrm{d}x$.
The Boltzmann entropy is defined by
\begin{equation*}
    \mathsf{H}(m)
    \coloneqq
    \int_{\Omega} \rho(x)\ln \rho(x)\mathrm{d}x,
\end{equation*}
with the convention $\mathsf{H}(m)=+\infty$ if $m$ is not absolutely continuous with respect to the Lebesgue measure or if $\rho\ln\rho\notin L^1(\Omega)$.
The relative entropy (or Kullback--Leibler divergence) of $\mu$ with respect to $m$ is defined by
\begin{equation*}
    \mathsf{H}(\mu \vert m)
    \coloneqq
    \int_{\Omega}
    \ln\!\left(\frac{\mathrm{d}\mu}{\mathrm{d}m}\right)
    \mathrm{d}\mu(x),
\end{equation*}
with the convention $\mathsf{H}(\mu\vert m)=+\infty$ whenever $\mu\not\ll m$.
The Fisher information is defined by
\begin{equation*}
    \mathsf{I}(m)
    \coloneqq
    \int_{\Omega}
    \frac{|\nabla \rho(x)|^2}{\rho(x)}
    \mathrm{d}x
    =
    4\int_{\Omega}
    |\nabla \sqrt{\rho}(x)|^2
    \mathrm{d}x,
\end{equation*}
with the convention $\mathsf{I}(m)=+\infty$ whenever $\sqrt{\rho}\notin H^1(\Omega)$.
Given two probability measures $\mu$ and $m$ with respective densities $\eta$ and $\rho$, the relative Fisher information of $\mu$ with respect to $m$ is defined by
\begin{equation*}
    \mathsf{I}(\mu \vert m)
    \coloneqq
    \int_{\Omega}
    \left|
        \nabla
        \ln\!\left(
            \frac{\eta(x)}{\rho(x)}
        \right)
    \right|^2
    \mathrm{d}\mu(x).
\end{equation*}
Equivalently,
\begin{equation*}
    \mathsf{I}(\mu \vert m)
    =
    \int_{\Omega}
    \left|
        \frac{\nabla \eta(x)}{\eta(x)}
        -
        \frac{\nabla \rho(x)}{\rho(x)}
    \right|^2
    \eta(x)\mathrm{d}x.
\end{equation*}
When $m$ is the Lebesgue measure on $\Omega$, one recovers the standard Fisher information:
\begin{equation*}
    \mathsf{I}(\mu \vert \mathrm{d}x)
    =
    \mathsf{I}(\mu).
\end{equation*}
The convention $\mathsf{I}(\mu\vert m)=+\infty$ is adopted whenever $\mu\not\ll m$ or $\sqrt{\eta/\rho}\notin H^1(m)$.
The $L^p(\Omega)$ regularization is defined as 
\begin{equation*}
\mathsf{J}_p(m) = \int_{\Omega} \frac{1}{p}|\rho|^p \dd x,
\end{equation*}
with the convention that $\mathsf{J}_p(m) = +\infty$ if $m$ is not absolutely continuous with respect to the Lebesgue measure or if $|\rho|^p \notin L^1(\Omega)$.

\paragraph{Definitions}
In this paragraph, we collect the main notions used throughout the article. Let $F \colon \mathcal{P}(\Omega) \to \mathbb{R}$ be a mean-field functional.

\begin{itemize}
    \item \textit{Flat differentiability.} We say that $F$ is flat differentiable over a given set $\mathcal{X} \subseteq \mathcal{P}(\Omega)$ if there exists a mapping 
    $\frac{\delta F}{\delta m} \colon\mathcal{X} \times \Omega \to \mathbb{R}$ such that, for all $m, m' \in \mathcal{X}$,
    \begin{equation*}
        F(m') = F(m) + \int_0^1 \int_{\Omega} \frac{\delta F}{\delta m}\big(m + \theta (m' - m)\big)(x)  \mathrm{d}(m' - m)(x)  \mathrm{d}\theta.
    \end{equation*}

    \item \textit{Flat convexity.} We say that $F$ is flat convex if, for all $m, m' \in \mathcal{P}(\Omega)$ and $\theta \in [0,1]$,
    \begin{equation*}
        F\big(\theta m' + (1-\theta)m\big) \leq \theta F(m') + (1-\theta) F(m).
    \end{equation*}
    If the inequality is strict for $m \neq m'$ and $\theta \in (0,1)$, we say that $F$ is strictly flat convex. Moreover, if $F$ is both flat convex and flat differentiable, then, for all $m, m' \in \mathcal{P}(\Omega)$,
    \begin{equation*}
        F(m') \geq F(m) + \int_{\Omega} \frac{\delta F}{\delta m}(m)(x)  \mathrm{d}(m' - m)(x).
    \end{equation*}

    \item \textit{Properness.} We say that $F$ is proper if there exists $m \in \mathcal{P}(\Omega)$ such that $F(m) < +\infty$, and $F(m') > -\infty$ for all $m' \in \mathcal{P}(\Omega)$.

    \item \textit{Lower semicontinuity.} Let $\mathcal{X} \subset \mathcal{P}(\Omega)$ be endowed with a given (strong) topology. We say that $F$ is lower semicontinuous on $\mathcal{X}$ if, for every sequence $(m_k)_{k \geq 1}$ converging to $m$ in $\mathcal{X}$, it holds that
    \begin{equation*}
        F(m) \leq \liminf_{k \to +\infty} F(m_k).
    \end{equation*}

    \item \textit{Weak lower semicontinuity.} We say that $F$ is weakly lower semicontinuous with respect to the narrow topology if, for every sequence $(m_k)_{k \geq 1}$ such that $m_k \rightharpoonup m$, one has
    \begin{equation*}
        F(m) \leq \liminf_{k \to +\infty} F(m_k).
    \end{equation*}
    \item \textit{Positive kernel.} We say that a kernel $k \colon \Omega \times \Omega \to \mathbb{R}$ is positive definite, if
\begin{equation}
    \label{eq:positive-definite-kernel}
    \int_{\Omega\times\Omega}
    k(x,y)\,\mathrm{d}\nu(x)\mathrm{d}\nu(y)
    \geq 0
\end{equation}
for every finite signed measure $\nu$ for which the integral is well-defined.
\end{itemize}

\subsection{Assumptions} \label{sub:assumptions}
This section sets out the key assumptions underpinning the analysis presented in this article.

\begin{enumerate}[label=A\arabic*]
    \item \label{hyp:F} \textit{On the criterion.} We assume that the functional $\mathsf{F} \colon \mathcal{P}(\Omega) \to \mathbb{R} \cup \{+\infty\}$ is proper.

    \item \label{hyp:G} \textit{On the energy.} We assume that $\mathsf{G} \colon \mathcal{P}(\Omega) \to \mathbb{R} \cup \{+\infty\}$ is weakly lower semicontinuous.

    When $\Omega \subset \mathbb{R}^d$ is compact  with smooth boundary, we assume that $\mathsf{G}$ is flat differentiable
    \begin{equation} \label{eq:delta-G-bounded}
        \frac{\delta \mathsf{G}}{\delta m}(m) \in L^\infty(\Omega), \quad \text{for all} \; m \in \mathcal{P}(\Omega),
    \end{equation}
    In addition, $\mathsf{G}$ has finite curvature over $\mathcal{P}(\Omega)$, that is, there exists a constant $C > 0$ such that
    \begin{equation} \label{eq:finite-curvature}
        \frac{2}{\theta^2} \left( \mathsf{G}(m^{\theta}) - \mathsf{G}(m) - \int_{\Omega} \frac{\delta \mathsf{G}}{\delta m}(m)(x) \mathrm{d}(m^{\theta} - m)(x) \right) \leq C,
    \end{equation}
    for all $m, \mu \in \mathcal{P}(\Omega)$ and all $\theta \in (0,1)$, where $m^{\theta} = (1-\theta)m + \theta \mu$.

    When $\Omega = \mathbb{R}^d$, we consider a coercive function $V \colon \mathbb{R}^d \to \mathbb{R}$. We define 
    \begin{equation*}
        \mathcal{P}_V(\mathbb{R}^d) = \left\{ m \in \mathcal{P}(\mathbb{R}^d), \; \int_{\mathbb{R}^d} V \dd m < +\infty\right\}.
    \end{equation*}
    We assume that $\mathsf{G}$ is flat differentiable on $ \mathcal{P}_V(\mathbb{R}^d)$
    \begin{equation*}
        \frac{\delta \mathsf{G}}{\delta m}(m) \in L^1_{\mu}(\mathbb{R}^d), \quad \text{for all} \; m, \mu \in \mathcal{P}_V(\mathbb{R}^d),
    \end{equation*}
    We assume that $\mathsf{G}$ satisfies, for some constant $C>0$ independent of $m$,
    \begin{align} 
        \mathsf{G}(m) &\geq \int_{\mathbb{R}^d} V(x) \mathrm{d}m(x) - C, \nonumber \\ 
        \frac{\delta \mathsf{G}}{\delta m}(m)(x) &\geq V(x) - C, \quad \text{for a.e. } x \in \mathbb{R}^d. \label{eq:delta-G-coercive}
    \end{align}
    We assume that $\mathsf{G}$ satisfies the finite curvature condition \eqref{eq:finite-curvature} on $ \mathcal{P}_V(\mathbb{R}^d)$.

    \item \textit{On the regularization.} \label{hyp:varphi}
    We assume that $\varphi \colon \mathcal{P}(\Omega) \to \mathbb{R} \cup \{+\infty\}$ is one of the following regularization functionals:
    \begin{equation*}
    \varphi(m)
    = \varepsilon \mathsf{H}(m),
    \qquad
    \varphi(m)
    = \varepsilon \mathsf{I}(m),
    \qquad
    \varphi(m)
    = \varepsilon \mathsf{J}_p(m),
    \end{equation*}
    where $\varepsilon>0$. For simplicity, we will most often take $\varepsilon=1$. The power $p>1$ is fixed for the rest of the article. 
\end{enumerate}

\begin{remark}[On the regularizations] \label{rem:regularization}
In all cases, $\varphi$ is proper, weakly lower semicontinuous (for the narrow topology), strictly convex (with the exception of the Fisher information, which is only a priori convex), and bounded from below. More precisely for any 
 sequence $(m_n)_{n \in \mathbb{N}}$ in $\mathcal{P}(\Omega)$ weakly converging to $m \in \mathcal{P}(\Omega)$ satisfying
\begin{equation*}
    \sup_{n \in \mathbb{N}} \varphi(m_n) < +\infty,
\end{equation*}
then $\varphi(m) \leq \liminf_{n \in \mathbb{N}} \varphi(m_n)$ (see Appendix \ref{app:reg-mapping}).

We emphasize that we do not assume global flat differentiability of $\varphi$ on $\mathcal{P}(\Omega)$, which does not hold in general. Instead, in deriving the first-order optimality condition, we only require the existence of the first variation of $\varphi$ along the admissible perturbations considered in the analysis.
\end{remark}

We distinguish between the cases where $\Omega \subset \mathbb{R}^d$ is compact with smooth boundary (which we abreviate ``$\Omega$ compact" in the text) and $\Omega = \mathbb{R}^d$. In the latter case, the existence of a coercive function $V$ is essential to obtain tightness of sublevel sets (both of $\mathsf{F}$ and of its semi-linearizations), which is crucial to obtain weak compactness.  When $\Omega$ is compact, tightness holds automatically.

To lighten the notations we define the set 
\begin{equation} \label{notation:p-v-bar}
\bar{\mathcal{P}}_V(\Omega) = \left\{ \begin{array}{ll} \mathcal{P}(\Omega), & \text{if} \; \Omega \; \text{is compact},\\[0.3em]
\mathcal{P}_V(\mathbb{R}^d), & \Omega = \mathbb{R}^d. \end{array} \right.
\end{equation}

\subsection{Examples} \label{subsection:exemples}

This section presents several classes of energy functionals $\mathsf{G}$ arising in different settings. We classify these functionals according to their convexity properties. The discussion is intentionally informal; mathematical details are provided in Appendix \ref{appendix:functionals}.

\paragraph{Convex energies}

A class of convex and flat differentiable functionals is given by functionals of the form
\begin{equation*}
    \mathsf{G}(m)
    =
    \int_{\Omega} U(x)\mathrm{d}m(x)
    + \frac{1}{2}
    \int_{\Omega \times \Omega}
    k(x,y)\mathrm{d}m(x)\mathrm{d}m(y),
\end{equation*}
where $U$ a lower bounded and coercive potential and $k$ is a symmetric and positive definite kernel (in the sens of definition \eqref{eq:positive-definite-kernel}). A typical example of a positive definite kernel is given by the Gaussian kernel of variance $\sigma >0$,
\begin{equation*}
    k(x,y)
    =
    e^{-\frac{|x-y|^2}{2\sigma^2}},
    \qquad \text{for all } x,y \in \Omega.
\end{equation*}

A particularly important example is provided by the Maximum Mean Discrepancy (MMD) \cite{arbel2019maximum}. Denote by $\mathcal{H}$ the reproducing kernel Hilbert space associated with $k$. For a fixed reference measure $\nu$ (in an appropriate space), consider the functional
\begin{align*}
    \mathsf{G}(m) & = \frac{1}{2} \left\| \int_{\Omega} k(x,\cdot)\mathrm{d}(m-\nu)(x) \right\|_{\mathcal{H}}^{2}, \\
    & = \frac{1}{2} \int_{\Omega \times \Omega} k(x,y) \mathrm{d}(m-\nu)(x) \mathrm{d}(m-\nu)(y).
\end{align*}

Another important example is provided by the Kernel Stein Discrepancy (KSD) \cite{gorham2017measuring, liu2016kernelized}. Let \(\nu\) be a reference probability measure with a sufficiently smooth density, and denote by \(s_\nu=\nabla\log\nu\) its score function. For a sufficiently smooth positive definite kernel \(k\), the KSD functional is defined by
\begin{align*}
    \mathsf{G}(m)
    &= \frac{1}{2}\int_{\Omega\times\Omega}
    k_\nu(x,y)\,\mathrm{d}m(x)\mathrm{d}m(y),
\end{align*}
where \(k_\nu\) is the Stein kernel associated with \(k\) and \(\nu\), given by
\begin{align*}
    k_\nu(x,y)
    ={}& s_\nu(x)^\top s_\nu(y) k(x,y)\\
    &+s_\nu(x)^\top\nabla_y k(x,y)
    +s_\nu(y)^\top\nabla_x k(x,y)\\
    &+\operatorname{Tr}\big(\nabla_x\nabla_y k(x,y)\big).
\end{align*}
Under suitable regularity and integrability conditions, \(k_\nu\) is a symmetric positive definite kernel, and \(\mathsf{G}(m)\) vanishes when \(m=\nu\).

Another class of convex and flat differentiable functionals is given by cylindrical functionals of the form
\begin{equation*}
    \mathsf{G}(m)
    =
    f\left(
        \int_{\Omega} g^1(x)\mathrm{d}m(x), \ldots,
        \int_{\Omega} g^d(x)\mathrm{d}m(x)
    \right),
\end{equation*}
where $f \colon \mathbb{R}^d \to \mathbb{R}$ is convex and differentiable, and $(g^i)_{1 \leq i \leq d}$ are measurable functions $g^i \colon \Omega \to \mathbb{R}$. Since the mappings
$m \mapsto \int_{\Omega} g^i \mathrm{d}m$ are linear, the functional $\mathsf{G}$ is convex with respect to $m$ whenever $f$ is convex. Of course, depending on the assumptions on $f$, one can also construct cylindrical functionals that are neither convex nor differentiable. Rigorous mathematical statements and justifications of this paragraph can be found in Section \ref{appendix:subsection-convex-diff}.

\paragraph{Non-convex energies}
A first example is the interaction energy
\begin{equation*}
    \mathsf{G}(m) = \int_{\Omega \times \Omega} |x - y|^2  \mathrm{d}m(x) \mathrm{d}m(y),
\end{equation*}
which is known to be flat concave (see, e.g., \cite[Vol.~I, p.~454]{carmona2018probabilistic}).

A further important class of non-convex functionals arises from deep residual neural networks. Let $(x,y) \sim \mu$ be a data distribution on $\mathcal{X} \times \mathcal{Y}$ and let $\Phi_\theta$ denote a residual neural network with parameters $\theta$. We associate to $\theta$ the pushforward measure
\[
m_\theta \coloneqq (\Phi_\theta)_\# \mu_x,
\]
where $\mu_x$ denotes the marginal $\int_{\Omega} \mu(x,y) \dd y$, and $\Phi_\theta(x)$ represents the learned feature or prediction.
A typical supervised learning functional can then be written as a mean-field cost \label{def:energy-NN}
\begin{equation*}
    \mathsf{G}(m_\theta)
    = \int_{\mathcal{X} \times \mathcal{Y}} \ell\big(\Phi_\theta(x), y\big)\mathrm{d}\mu(x,y).
\end{equation*}
Due to the nonlinear dependence of the residual network $\Phi_\theta$ on $\theta$ through a composition of nonlinear residual blocks, the mapping $\theta \mapsto m_\theta$ is highly nonlinear. As a consequence, the induced functional $\mathsf{G}$ is, in general, non-convex with respect to the underlying measure representation. Moreover, differentiability depends on the regularity of the activation function. A detailed analysis is provided in Section \ref{appendix:derivative-nn}.

\section{Conditional gradient} \label{sec:conditional-gradient}

This section presents the conditional gradient method and derives our main convergence results. It is organized as follows. The first three subsections are ordered by increasing specificity: the first considers the general non-convex energy case, the second the convex case, and the third the relatively strongly convex and Lipschitz continuous case.

Subsection \ref{cg-algo-analysis} studies the mean-field optimization problem \eqref{pb:mean-field} and a related semi-linearized problem and presents our main algorithm, Algorithm \ref{alg:GCG-varphi}. Subsection \ref{non-convex} derives convergence results for the exploitability in the non-convex setting. Subsection \ref{sec:convex} is devoted to the convex case, while Subsection \ref{sec:relative-strong-Lip} considers the relatively strongly convex and Lipschitz continuous setting.

\subsection{Conditional gradient algorithm and optimality conditions} \label{cg-algo-analysis}

We introduce the conditional gradient algorithm. 
\begin{algorithm}[H]
\caption{Conditional Gradient for Mean Field Optimisation}
\label{alg:GCG-varphi}
\begin{algorithmic}[1]
\Require  $m_0 \in \bar{\mathcal{P}}_V(\Omega)$.
\For{$k = 0, 1, 2, \dots$}
    \State Solve linearized subproblem:
    \begin{equation} \label{seq:muk-algo}
        \mu_k = \argmin_{\mu \in \mathcal{P}(\Omega)} \left\{\int_{\Omega} \frac{\delta \mathsf{G}}{\delta m}(m_k)(x) \dd \mu(x) +  \varphi(\mu) \right\}.
    \end{equation}
    \State Choose step size $\theta_k \in [0,1]$ (e.g., line search or predefined)
    \State Update:
    \begin{equation*}
        m_{k+1} = \theta_k \mu_k + (1 - \theta_k )m_k.
    \end{equation*}
\EndFor
\end{algorithmic}
\end{algorithm}

To study the convergence of the algorithm, we introduce two quantities: 
\begin{align} \label{def:varepsilon-m}
    \varepsilon(m) & \coloneqq \mathsf{F}(m) - \inf_{m' \in \mathcal{P}(\Omega)} \mathsf{F}(m'), \\
    \sigma(m) & \coloneqq \sup_{\mu \in \mathcal{P}(\Omega)} \left\{ \int_{\Omega} \frac{\delta \mathsf{G}}{\delta m}(m)(x) \dd (m-\mu)(x) +  \varphi(m) -  \varphi(\mu) \right\}, \label{def:sigma-m}
\end{align}
 for any $m \in \bar{\mathcal{P}}_V(\Omega)$. The first quantity $\varepsilon(m)$ is called the \textit{optimality gap} and measures  
the gap to optimality, in the criterion sens, at point $m \in \bar{\mathcal{P}}_V(\Omega)$. 
The second quantity $\sigma(m)$ can be seen as a regularized version of the primal gap appearing in the Frank-Wolfe literature \cite{jaggi2013revisiting}. It measures the highest  improvement that can be obtained by minimizing the regularized linear model compare to the actual value of $F(m)$,
\begin{equation*}
    \sigma(m) = \mathsf{F}(m) - \inf_{\mu \in \mathcal{P}(\Omega)} \left\{ \mathsf{G}(m) + \int_{\Omega} \frac{\delta \mathsf{G}}{\delta m}(m)(x) \dd (\mu -m)(x) +  \varphi(\mu) \right\}.
\end{equation*}
Another interpretation, which underlines the proof of the following Lemma \ref{lemma:main-ineq-sigma-eps}, is that it measures how much the first order condition \eqref{eq:charac-min} is violated at point $m \in \bar{\mathcal{P}}_V(\Omega)$. We already note that $\varepsilon(m), \sigma(m) \geq 0$ for any $m \in \bar{\mathcal{P}}_V(\Omega)$ by definition of the infimum. 

In addition to the two sequences $(m_k)_{k \in \mathbb{N}}$ and $(\mu_k)_{k \in \mathbb{N}}$ generated by Algorithm \ref{alg:GCG-varphi}, we  define the sequence of optimality gap $(\varepsilon_k)_{k \in \mathbb{N}}$ and the sequence of primal gap $(\sigma_k)_{k \in \mathbb{N}}$ whose elements are defined as
\begin{align} \label{def:epsilonk-sigmak}
    \varepsilon_k = \varepsilon(m_k), \quad \sigma_k = \sigma(m_k).
\end{align}
Again, notice that each element of each sequence $(\varepsilon_k)_{k \in \mathbb{N}}$ and $(\sigma_k)_{k \in \mathbb{N}}$ are non-negative.

\begin{lemma}[] \label{lemma:main-ineq-sigma-eps} We have that $\mathsf{F}(m^{\theta}) - \mathsf{F}(m) + \theta \sigma(m) \leq \frac{\theta^2 C}{2}$, for  any $\theta \in [0,1]$ and $\mu, m \in \bar{\mathcal{P}}_V(\Omega)$ where $m^\theta = \theta \mu + (1 - \theta) m$.
\end{lemma}

\begin{proof}
    Let $\theta \in [0,1]$ and $\mu, m \in \bar{\mathcal{P}}_V(\Omega)$. By Assumption \ref{hyp:G}, $\mathsf{G}$ has finite curvature on $\bar{\mathcal{P}}_V(\Omega)$ (recalling the definition \eqref{notation:p-v-bar}), thus
    \begin{equation} \label{ineq:cuvrature-G-k}
         \mathsf{G}(m^{\theta}) - \mathsf{G}(m) -  \theta \int_{\Omega}\frac{\delta \mathsf{G}}{\delta m}(m)(x) \dd (\mu - m)(x) \leq \frac{\theta^2 C}{2}.
    \end{equation}
    By convexity of $\varphi$ we have that
    \begin{equation*}
        \varphi(m^{\theta}) - \varphi(m) \leq \theta \left( \varphi(\mu) - \varphi(m) \right).
    \end{equation*}
    Adding the negative term $\varphi(m^{\theta}) - \varphi(m) + \theta (\varphi(m) - \varphi(\mu))$ in the left-hand side of \eqref{ineq:cuvrature-G-k} and using the last inequality yields that
    \begin{equation*}
        \mathsf{F}(m^{\theta}) - \mathsf{F}(m) + \theta \sigma(m) \leq \frac{\theta^2 C}{2},
    \end{equation*}
    which proves the first inequality. 
\end{proof}

Notice that compare to the finite dimensional case (see \cite{jaggi2013revisiting} for example), the Assumption \ref{hyp:G} on the finite curvature, which plays a crucial role in the latter proof, is stated here on the all space rather than restricted to a compact set.

\paragraph{The semi-linearized problem}

Motivated by the first step of Algorithm \ref{alg:GCG-varphi}, given $m \in \bar{\mathcal{P}}_V(\Omega)$, we introduce and study the semi-linearized problem 
\begin{equation} \tag{P\textsubscript{$\delta$}}\label{pb:semi-linearized}
     \inf_{\mu \in \mathcal{P}(\Omega)} \left\{\int_{\Omega}\frac{\delta \mathsf{G}}{\delta m}(m)(x) \dd \mu(x) +  \varphi(\mu)  \right\}.
\end{equation} 
We show that the minimum is uniquely attained. This is required to study the convergence of the method in the next sections. The proof follows the same line as the one of the existence proof of Lemma \ref{lemma:optimality}.

Given $m, \mu \in \mathcal{P}$ such that $\varphi(m)<+\infty$, we define 
\begin{equation*}
\delta \mathsf{\varphi}(m)(\mu - m) = \lim_{\varepsilon \to 0} \frac{1}{\varepsilon} \left(\mathsf{\varphi}(m + \varepsilon(\mu - m)) - \mathsf{\varphi}(m)\right).
\end{equation*}
This definition is necessary since we do not know at this stage whether $\varphi$ is flat differentiable. The most problematic case being the flat differentiablity of the Fisher information  when $\Omega = \mathbb{R}^d$. Lemma \ref{lemma:first-variation} in Appendix \ref{app:reg-mapping} establishes the finiteness of the first variation for each  regularization mapping considered.

\begin{lemma}[Uniqueness of a minimizer] \label{lemma:existence-uniqueness}
    For each $m \in \bar{\mathcal{P}}_V(\Omega)$ there exists a unique solution $\mu \in \bar{\mathcal{P}}_V(\Omega)$ to Problem \eqref{pb:semi-linearized}. The solution satisfies the variational inequality 
    \begin{equation} \label{inequality:opt-semi-linear}
        \int_{\Omega}\frac{\delta \mathsf{G}}{\delta m}(m)(x) \dd (\mu - m)(x) + \delta \varphi(m)(\mu - m) \geq 0.
    \end{equation}
    for any $\mu \in \mathcal{P}(\Omega)$.
\end{lemma}

\begin{proof}
    \textit{Step 1: Existence.}
    Let $m \in \bar{\mathcal{P}}_V(\Omega)$ (recalling the definition \eqref{notation:p-v-bar}). The proof of the existence of a solution to Problem \eqref{pb:semi-linearized} follows by the same arguments developed in Step 1 of Lemma \ref{lemma:optimality}. The only difference is that we need to ensure that the sublevel set 
    \begin{equation*}
        \text{Sub}_{\delta}(m) \coloneqq \left\{ \mu \in \mathcal{P}(\Omega), \; \int_{\Omega}\frac{\delta \mathsf{G}}{\delta m}(m)(x) \dd \mu(x) +  \varphi(\mu) \leq \int_{\Omega}\frac{\delta \mathsf{G}}{\delta m}(m)(x) \dd \mu_0(x) +  \varphi(\mu_0) \right\},
    \end{equation*}
    is tight for any $m \in \bar{\mathcal{P}}_V(\Omega)$. In addition, using that $\varphi$ is lower bounded, any point $\mu \in \text{Sub}_{\delta}(m)$ satisifies
    \begin{equation*}
        \int_{\Omega}\frac{\delta \mathsf{G}}{\delta m}(m)(x) \dd \mu(x)  < +\infty.
    \end{equation*}
    
    Assume that $\Omega = \mathbb{R}^d$. By Assumption \ref{hyp:G} there exists a coercive function $V$ and a universal constant $C>0$ such that 
    \begin{equation*}
        \frac{\delta \mathsf{G}}{\delta m}(m)(x) \geq V(x) - C,
    \end{equation*}
    for almost every $x \in \mathbb{R}^d$. Hence, using that $\varphi$ is lower bounded, we obtain that any $\mu \in \text{Sub}_{\delta}(m)$ belongs to $\mathcal{P}_V(\mathbb{R}^d)$.
    In addition, by coercivity of $V$, for any $M>0$ there exists $R>0$ such that for all $x \in \mathbb{R}^d$ satisfying $|x|\geq R$ we have $V(x) \geq M$. Then for any $\mu \in \text{Sub}_{\delta}(m)$, 
\begin{equation*}
    M \mu(|x| \geq R) \leq \int_{\{|x| \geq R\}} V \dd \mu \leq C + \int_{\mathbb{R}^d} V(x) \dd \mu(x) \leq C,
\end{equation*}
where we used that $\varphi(\mu) + \int_{\{|x| \leq R\}} V(x) \dd \mu(x) \geq - C$ since $V$ and $\varphi$ are assumed to be bounded from below (see Assumption \ref{hyp:G} and \ref{hyp:varphi}). The constant $C>0$ is independent on $m$. Then 
\begin{equation*}
    \mu(|x| \geq R) \leq C/M
\end{equation*}
and the conclusion follows by the same arguments as in Step 1 of the proof of Lemma \ref{lemma:optimality}, where the weak lower-semicontinuity of $\varphi$ also holds on $\text{Sub}_{\delta}(m)$ for any $m \in \bar{\mathcal{P}}_V(\Omega)$.

The case $\Omega \subset \mathbb{R}^d$ being straightforward, this concludes the step.

\noindent \textit{Step 2: Uniqueness.}  When $\varphi$ is the entropy or the $L^p$ norm, 
the uniqueness is a direct consequence of the fact that the criterion of Problem \eqref{pb:semi-linearized} is strictly convex as an addition of convex and strictly convex function.

The case $\varphi$ is the Fisher information, is a direct consequence of the next Proposition \ref{prop:minimization} applied with the function $V = \frac{\delta G}{\delta m} (m)$.

\noindent \textit{Step 3: Variational inequality.} Let $\mu \in \bar{\mathcal{P}}_V(\Omega)$ be the minimizer of Problem \eqref{pb:semi-linearized}. Then for any $\mu' \in \mathcal{P}(\Omega)$ and $\varepsilon\in [0,1]$
\begin{equation*}
\int_{\Omega}\frac{\delta \mathsf{G}}{\delta m}(m)(x) \dd (\mu' - \mu)(x) + \frac{1}{\varepsilon}\left( \varphi(\mu + \varepsilon (\mu' - \mu)) -\varphi(\mu) \right) \geq 0.
\end{equation*}
Taking the limit $\varepsilon \to 0$, Lemma \ref{lemma:first-variation} in Appendix \ref{app:reg-mapping}
yields \eqref{inequality:opt-semi-linear}.
\end{proof}

\begin{proposition}[Uniqueness of a minimizer: the Fisher case] \label{prop:minimization}
Consider the minimization problem
\begin{equation} \label{def:mathcal-E}
    \inf_{\mu \in \mathcal{P}(\Omega)} \mathcal{E}(\mu)
    \coloneqq
    \int_\Omega V(x)\mathrm{d}\mu(x)
    +
    \mathsf{I}(\mu).
\end{equation}
Then $\mathcal E$ admits at most one minimizer:
\begin{enumerate}
    \item If $\Omega\subset\mathbb{R}^d$ is a compact convex domain with smooth boundary and $V\in L^\infty(\Omega)$, the minimizer $\mu \in \mathcal{P}(\Omega)$ is characterized by $\dd \mu = \rho \dd x$ where $(\rho,\lambda) \in H^1(\Omega) \times \mathbb{R}$ is the solution to 
    \begin{equation}\label{eq:charac-flat-derivative-omega-compact}\left\{
\begin{array}{rll}
    -4\frac{\Delta \sqrt{\rho}}{\sqrt{\rho}} + V & \! \! = \lambda, & x \in \interior (\Omega), \\ \partial_n \rho & \! \! = 0,
& x \in \partial\Omega.
\end{array}\right.
\end{equation}
    \item Or if $\Omega = \mathbb{R}^d$ and $V$ is coercive, the minimizer $\mu \in \mathcal{P}_V(\Omega)$ is characterized by $\dd \mu = \rho \dd x$ where $(\rho,\lambda) \in H^1(\Omega) \times \mathbb{R}$ is the solution to 
  \begin{equation} \label{eq:charac-flat-derivative-omega-r-d}
    -4\frac{\Delta \sqrt{\rho}}{\sqrt{\rho}} + V = \lambda, \quad x \in \mathbb{R}^d.
\end{equation}
\end{enumerate}
\end{proposition}

\begin{proof}
\textit{Step 1: An alternative minimization problem.} Consider the minimization problem
\begin{equation} \label{pb:Q-u}
\inf_{\mathcal{A}} \mathcal Q(u)
\coloneqq
\int_\Omega Vu^2\mathrm{d}x + 4\int_\Omega |\nabla u|^2\mathrm{d}x
\end{equation}
where $\mathcal A
=
\left\{
u\in H^1(\Omega):
u\ge0,
\ \|u\|_{L^2(\Omega)}=1
\right\}$. We mention that Problem \eqref{pb:Q-u} is also known as the  Rayleigh quotient minimization problem $\inf_{\mathcal{A}} \mathcal Q(u)/\|u\|_{H^1(\Omega)}$, also appearing in Fredholm theory \cite[Chapter 8.12]{gilbarg1998elliptic}.

\textit{Step 2: Existence of a solution.}
We first show that Problem \eqref{pb:Q-u} admits at least one solution. Consider the sublevel set $\text{Sub}_{\mathcal{Q}} = \{ u \in \mathcal{A}, \mathcal{Q}(u) \leq \mathcal{Q}(u_0)\}$ where $u_0 = \mathds{1}$ if $\Omega$ is compact and $u_0 = \sqrt{\exp(-|x|^2 )/(\sqrt{2\pi})}$ (the square root of the density of the Gaussian distribution with zero mean vector and identity variance matrix) when $\Omega = \mathbb{R}^d$. In both situations $\mathcal{Q}(u_0)$ is clearly finite.

Consider a minimizing sequence $(u_n)_{n \in \mathbb{N}}$. When $\Omega = \mathbb{R}^d$, using that $V$ is coercive, there exists a constant $C>0$ such that $V(x) \geq -C$ for every $x \in \mathbb{R}^d$. Otherwise, $V \in L^\infty(\Omega)$ and
\begin{align*}
4\int_\Omega |\nabla u_n|^2\mathrm{d}x \leq \mathcal{Q}(u_0) -
\int_\Omega Vu_n^2\mathrm{d}x  \leq \mathcal{Q}(u_0) - C
\int_\Omega u_n^2\mathrm{d}x \leq \mathcal{Q}(u_0) - C,
\end{align*}
where the last inequality follows from $\|u_n\|_{L^2(\Omega)} = 1$, by definition of the minimizing sequence. Then
\begin{equation*}
\|u_n\|_{H^1(\Omega)} \leq C,
\end{equation*}
for some constant $C>0$ independent of $n \in \mathbb{N}$. The existence of a solution to Problem \eqref{pb:Q-u} follows by continuity and convexity (and thus weak lower-semicontinuity) of $\mathcal{Q}$.

\noindent \textit{Step 3: Euler--Lagrange equation, positivity, and uniqueness of solutions.}
By a standard variational argument, there exists
a Lagrange multiplier $\lambda\in\mathbb{R}$ such that any minimizer
$u\in\mathcal{A}$ of \eqref{pb:Q-u} satisfies
\begin{equation}
\label{eq:compact-eigen}
-4\Delta u + Vu = \lambda u
\quad\text{in } \interior (\Omega),
\end{equation}
in the weak sense, together with the homogeneous Neumann boundary
condition
\begin{equation}
\label{def:outward-boundary}
\partial_n u = 0
\quad\text{on }\partial\Omega.
\end{equation}
Since $u$ minimizes the Rayleigh quotient, $\lambda$ is the lowest
eigenvalue of the self-adjoint operator
\[
H=-4\Delta+V
\]
with homogeneous Neumann boundary conditions.

We now assume that $\Omega\subset\mathbb{R}^d$ is compact and that
$V\in L^\infty(\Omega)$.
By \cite[Theorem 8.38]{gilbarg1998elliptic}, the lowest eigenvalue of
$H$ is simple and admits a positive eigenfunction. Let $\phi$ be such
an eigenfunction, normalized so that
\[
\|\phi\|_{L^2(\Omega)}=1.
\]
Since $\lambda$ is simple, any minimizer $u\in\mathcal{A}$ associated
with $\lambda$ must be of the form
\[
u=c\phi
\]
for some $c\in\mathbb{R}$. Since $u\geq0$ and $\phi>0$ in $\Omega$, we
necessarily have $c\geq0$. Moreover, the normalization constraint
$u\in\mathcal{A}$ yields
\[
1=\|u\|_{L^2(\Omega)}
=c\|\phi\|_{L^2(\Omega)}
=c.
\]
Hence $c=1$, and therefore $u=\phi$. This proves the uniqueness of the
solution to \eqref{pb:Q-u} in the case where $\Omega$ is compact.

The case $\Omega=\mathbb{R}^d$ and $V$ coercive is treated separately in
Theorem~\ref{thm:semi-spectral} in Appendix~\ref{appendix:positive-ground-state}.

\noindent \textit{Step 4: Value and minimal argument.}
We now establish that the sets of minimizers of Problem \eqref{def:mathcal-E} and Problem \ref{pb:Q-u} are in one-to-one correspondence. First we verify that the values of Problems \eqref{def:mathcal-E} and \eqref{pb:Q-u} coincide. By definition of the Fisher information, any probability measure $\mu$ minimizing \eqref{def:mathcal-E} admits a density $\mathrm{d}\mu = \rho\mathrm{d}x$. Then
\begin{align*}
    \min_{\mu' \in \mathcal{P}(\Omega)} \mathcal{E}(\mu')  = \mathcal{E}(\mu)  &= \int_\Omega V(x) \rho(x) \mathrm{d}x
    + \int_{\Omega} |\nabla \sqrt{\rho}(x)|^2 \mathrm{d}x \\
    & = \int_\Omega V(x) u^2(x) \mathrm{d}x
    + \int_{\Omega} |\nabla u(x)|^2 \mathrm{d}x \\
    & \geq \min_{u' \in \mathcal{A}} \mathcal{Q}(u')
\end{align*}
where we used the change of variable $u = \sqrt{\rho}$ and the last inequality holds since $u \in \mathcal{A}$. By an analogous argument, if $u \in \mathcal{A}$ minimizes \eqref{pb:Q-u} then $\mu$, defined by $\mathrm{d}\mu = u^2\mathrm{d}x$, belongs to $\mathcal{P}(\Omega)$ and $\min_{u' \in \mathcal{A}} \mathcal{Q}(u') \geq \min_{\mu' \in \mathcal{P}(\Omega)} \mathcal{E}(\mu')$. Hence
\begin{equation*}
\min_{\mu \in \mathcal{P}(\Omega)} \mathcal{E}(\mu) = \min_{u \in \mathcal{A}} \mathcal{Q}(u),
\end{equation*}
and $\mu \in \argmin_{\mu' \in \mathcal{P}(\Omega)} \mathcal{E}(\mu')$ if and only if $\mathrm{d}\mu = u^2\mathrm{d}x$ with $u \in \argmin_{u' \in \mathcal{A}}  \mathcal{Q}(u')$. Recalling that the solution to \eqref{eq:compact-eigen}--\eqref{def:outward-boundary} is unique implies that there exists only one minimizer of \eqref{pb:Q-u}.

\noindent \textit{Step 5: Characterization.}
The characterization of the solution to Problem \eqref{def:mathcal-E} follows by the previous steps, defining $\rho = u^2$ where $u$ is the solution to Problem \eqref{pb:Q-u}. Hence \eqref{eq:charac-flat-derivative-omega-compact} and \eqref{eq:charac-flat-derivative-omega-r-d} holds. The boudary condition in \eqref{eq:charac-flat-derivative-omega-compact} follows using that $\sqrt{\rho} >0$.
\end{proof}

\paragraph{First variation and stationnarity}

Given $m, \mu \in \bar{\mathcal{P}}_V(\Omega)$, we define 
\begin{equation*}
\delta \mathsf{F}(m)(\mu - m) = \lim_{\varepsilon \to 0} \frac{1}{\varepsilon} \left(\mathsf{F}(m + \varepsilon(\mu - m)) - \mathsf{F}(m)\right).
\end{equation*}
This definition is necessary since we do not know at this stage whether $\varphi$ is flat differentiable. The most problematic case being the flat differentiablity of the Fisher information  when $\Omega = \mathbb{R}^d$. 

The first variation is well defined because $\mathsf{G}$ is assumed to be flat differentiable under Assumption \ref{hyp:G}. Moreover, Lemma \ref{lemma:first-variation} in Appendix \ref{app:reg-mapping} establishes the finiteness of the first variation for each  regularization mapping considered. Hence
\begin{equation*}
        \delta \mathsf{F} (m)(\mu - m) = \int_{\Omega} 
        \frac{\delta \mathsf{G}}{\delta m} (m)(x)\dd (\mu - m)(x) + \delta \mathsf{\varphi}(m)(\mu - m).
\end{equation*}

\begin{definition}[Variational stationary point] \label{def:stationary-point}
We say that $m \in \bar{\mathcal{P}}_V(\Omega)$ is a (variational) stationary point of $\mathsf{F}$ if and only if 
\begin{equation} \label{eq:charac-min}
    \delta \mathsf{F}(m)(\mu - m) = 0, \quad \text{for all} \; \mu \in \bar{\mathcal{P}}_V(\Omega).
\end{equation}
\end{definition}

\begin{lemma} \label{lemma:optimality-gap-non-convex}
    A point $m \in \bar{\mathcal{P}}_V(\Omega)$ is a stationary point of $\mathsf{F}$ if and only if the exploitability $\sigma(m) = 0$. 
\end{lemma}

\begin{proof} \textit{Step 1: the only if part.} Let $m \in \bar{\mathcal{P}}_V(\Omega)$ be a stationary point of $\mathsf{F}$, i.e.
    \begin{equation} \label{eq:first-var-F}
        \delta \mathsf{F} (m)(\mu - m) = \int_{\Omega} 
        \frac{\delta \mathsf{G}}{\delta m} (m)(x)\dd (\mu - m)(x) + \delta \mathsf{\varphi}(m)(\mu - m) = 0.
\end{equation}
    Using first the convexity of $\varphi$ and then the latter characterization we have
    \begin{align*}
        \varphi(\mu) - \varphi(m) & \geq \delta \mathsf{\varphi}(m)(\mu - m) \\
        & \geq - \int_{\Omega} \frac{\delta \mathsf{G}}{\delta m} (m)(x) \dd (\mu - m)(x)
    \end{align*}
    for any $\mu \in \mathcal{P}(\Omega)$. Re-arranging the terms we have that 
    \begin{align*}
        0 \geq &\sup_{\mu \in \mathcal{P}(\Omega)} \left\{\int_{\Omega} \frac{\delta \mathsf{G}}{\delta m}(m)(x) \dd (m-\mu)(x) +  \varphi(m) - \varphi(\mu) \right\} = \sigma(m).
    \end{align*}
    The conclusion of the step follows recalling that $\sigma(m) \geq 0$.

    \noindent \textit{Step 2: the if part.} Let $m \in \bar{\mathcal{P}}_V(\Omega)$ be such that $\sigma(m) = 0$. Then 
    \begin{equation} \label{charac:argmax-sigma-m}
        m \in \argmax_{\mu \in \mathcal{P}(\Omega)} \left\{\int_{\Omega} \frac{\delta \mathsf{G}}{\delta m}(m)(x) \dd (m-\mu)(x) +  \varphi(m) - \varphi(\mu) \right\}.
    \end{equation}
    In addition, the first order condition of the mapping
    \begin{equation*}
        \bar{\mathcal{P}}_V(\Omega) \ni \mu \mapsto \int_{\Omega} \frac{\delta \mathsf{G}}{\delta m}(m)(x) \dd \mu(x) + \varphi(\mu)
    \end{equation*}
    involved in the definition of $\sigma$ is given by
    \begin{equation*}
         \int_{\Omega} \frac{\delta \mathsf{G}}{\delta m} (m)(x) \dd (\mu' - \mu) + \delta \mathsf{\varphi}(\mu)(\mu' - \mu) = 0,
    \end{equation*}
    for any $\mu' \in \bar{\mathcal{P}}_V(\Omega)$.
    Using \eqref{charac:argmax-sigma-m}, we have that 
    \begin{equation*}
         \int_{\Omega} \frac{\delta \mathsf{G}}{\delta m} (m)(x) \dd (\mu' - m) + \delta \mathsf{\varphi}(m)(\mu' - m) = 0,
    \end{equation*}
    for any $\mu' \in \bar{\mathcal{P}}_V(\Omega)$, implying that $m$ is a stationary point. 
\end{proof}

\paragraph{Optimality conditions of Problem \eqref{pb:mean-field}}

From this point onward, we do not rely on the flat differentiability of the regularization $\varphi$. We neither study Problem \eqref{pb:mean-field} nor derive its first-order optimality conditions. Indeed, Lemma \ref{lemma:optimality-gap-non-convex} alone suffices to characterize stationary points and establish the results presented in the next two sections, \ref{non-convex} and \ref{sec:convex}. However, it is not clear whether minimizers of Problem \eqref{pb:mean-field} are stationary points. Indeed, optimality of a point $m \in \bar{\mathcal{P}}_V(\Omega)$ only implies the inequality 
\begin{equation*}
\delta \mathsf{F}(m)(\mu - m) \geq 0, \quad \text{for all} \; m \in \bar{\mathcal{P}}_V(\Omega).
\end{equation*}
To obtain equality, we need to establish flat differentiability of $\mathsf{F}$ to derive a first order condition of the form 
\begin{equation} \label{eq:charac-min-flat}
    \frac{\delta \mathsf{F}}{\delta m}(m)(x) = \mathrm{const}, \quad \dd x \; \text{almost everywhere},
\end{equation}
we need to justify the flat differentiability of $\mathsf{F}$ at $m$.

The next results justify the use of flat differentiability of $\varphi$ and characterize minimizers of $\mathsf{F}$ via the first order condition \eqref{eq:charac-min-flat}. This characterization is useful for the practical implementation of Algorithm \ref{alg:GCG-varphi}.

\begin{lemma} \label{lemma:flat-diff-reg}
Let $m \in \bar{\mathcal{P}}_V(\Omega)$ be a stationary point of $\mathsf{F}$. Then $\varphi$ (and hence $\mathsf{F}$) is flat differentiable at $m$. In particular,
\begin{align*}
    \frac{\delta \mathsf{H}}{\delta m}(m) = \ln(\rho), \quad 
    \frac{\delta \mathsf{I}}{\delta m}(m) = \frac{\Delta \sqrt{\rho}}{\sqrt{\rho}}, \quad
    \frac{\delta \mathsf{J}_p}{\delta m}(m) = |\rho|^{p-1},
\end{align*}
where $\mathrm{d}m = \rho \mathrm{d}x$.
\end{lemma}

\begin{proof}
For the entropic and $L^p$ regularization terms, the result follows directly from Lemma \ref{lemma:first-variation} in Appendix \ref{app:reg-mapping}.

We now consider the Fisher information term. By Lemma \ref{lemma:optimality-gap-non-convex}, any stationary point $m$ of $\mathsf{F}$ satisfies $\sigma(m)=0$, and hence \eqref{charac:argmax-sigma-m} holds. Moreover, by Proposition \ref{prop:minimization}, any maximizer in the right-hand side of \eqref{charac:argmax-sigma-m} satisfies \eqref{eq:charac-flat-derivative-omega-compact} when $\Omega$ is compact, and \eqref{eq:charac-flat-derivative-omega-r-d} when $\Omega=\mathbb{R}^d$, with $V=\frac{\delta G}{\delta m}(m)$.

We present the argument for the compact case, as the case $\Omega=\mathbb{R}^d$ follows analogously. Combining \eqref{charac:argmax-sigma-m} with \eqref{eq:charac-flat-derivative-omega-compact}, we obtain $\mathrm{d}m=\rho\,\mathrm{d}x$, where $(\rho,\lambda)$ solves
\begin{equation*}
\left\{
\begin{array}{rll}
    -4\frac{\Delta \sqrt{\rho}}{\sqrt{\rho}}
    + \frac{\delta G}{\delta m}(m) & \! \! \! \! = \lambda,
    & x\in \interior (\Omega),\\[2pt]
    \partial_n \rho & \! \! \! \! = 0,
    & x\in\partial\Omega.
\end{array}
\right.
\end{equation*}
Integrating the first equation against $\mu-m$, for any $\mu\in\mathcal{P}(\Omega)$, and using that $\mu$ and $m$ have the same total mass, we obtain
\begin{equation*}
-4\int_{\Omega}\frac{\Delta\sqrt{\rho}}{\sqrt{\rho}}\,\mathrm{d}(\mu-m)
+\int_{\Omega}\frac{\delta G}{\delta m}(m)\,\mathrm{d}(\mu-m)
=0.
\end{equation*}
Combining this identity with \eqref{eq:first-var-F} yields
\begin{equation*}
\delta\mathsf{\varphi}(m)(\mu-m)
=-4\int_{\Omega}\frac{\Delta\sqrt{\rho}}{\sqrt{\rho}}\,\mathrm{d}(\mu-m),
\end{equation*}
which establishes the claimed flat differentiability and completes the proof.
\end{proof}

\begin{proposition}[Existence, uniqueness and optimality condition] \label{lemma:optimality}
Problem \eqref{pb:mean-field} admits at least one global minimizer $\bar{m} \in \bar{\mathcal{P}}_V(\Omega)$. Any minimizer is absolutely continuous with respect to the Lebesgue measure. 
In addition, $m  \in \bar{\mathcal{P}}_V(\Omega)$ is a stationnary point if and only if it satisfies \eqref{eq:charac-min-flat}, i.e.
\begin{equation*}
    \frac{\delta \mathsf{F}}{\delta m}(m)(x) = \mathrm{const}, \quad \dd x \; \text{almost everywhere}.
\end{equation*}
If $\mathsf{F}$ is (resp. strictly) convex, $m  \in \bar{\mathcal{P}}_V(\Omega)$ is a stationary point if and only if it is a (resp. the unique) solution to Problem \eqref{pb:mean-field}.
\end{proposition}
\begin{proof}
    \noindent \textit{Step 1: Existence.}
The proof follows a standard calculus of variation approach. 
By Assumption \ref{hyp:F} the mapping $\mathsf{F}$ is proper. Then there exists $m_0 \in \mathcal{P}(\Omega)$ such that 
$\mathsf{F}(m_0) < +\infty$. Consider the sublevel set 
\begin{equation} \label{def:sub}
    \text{Sub} \coloneqq \left\{m \in \mathcal{P}(\Omega),  \mathsf{F}(m) \leq \mathsf{F}(m_0) \right\}.
\end{equation}

We argue that the set $\text{Sub}$ is weakly compact in $\mathcal{P}(\Omega)$. We distinguish between two cases $\Omega \subset \mathbb{R}^d$ compact and $ \Omega = \mathbb{R}^d$. When $ \Omega = \mathbb{R}^d$, by Assumption \ref{hyp:G} there exists a coercive function $V$ and a universal constant $C>0$ such that 
\begin{equation*}
\mathsf{G}(m) \geq \int_{\mathbb{R}^d} V(x) \dd m(x) - C.
\end{equation*}
In particular using that $\varphi$ is lower bounded, we obtain that any $m \in \text{Sub}$ belongs to $\bar{\mathcal{P}}_V(\Omega)$.
In addition, by coercivity of $V$, for any $M>0$ there exists $R>0$ such that for all $x \in \mathbb{R}^d$ satisfying $|x|\geq R$ we have $V(x) \geq M$. Hence, for any $m \in \mathrm{Sub}$,
\begin{align*}
    M m(|x|\geq R)
    \leq \int_{|x|\geq R} V(x)\mathrm{d}m(x)
    \leq \int_{\mathbb{R}^d} V(x)\mathrm{d}m(x) 
    \leq & C + \mathsf{G}(m),
\end{align*}
where we used that there exists a constant $C>0$, independent of $m$, such that $\int_{\{|x| \leq R\}} V(x) \dd m(x) \geq - C$ since $V$ is assumed to be bounded from below by Assumption \ref{hyp:varphi}.
Using that $\varphi$ is also assumed to be bounded from below (Assumption \ref{hyp:varphi}) and $m \in \text{Sub}$ yields 
\begin{equation*}
\mathsf{G}(m) = \mathsf{F}(m) - \varphi(m) \leq C + \mathsf{F}(m_0).
\end{equation*}
Combining the two set of inequalities yields 
\begin{align*}
    M m(|x|\geq R)
    \leq C,
\end{align*}
for some constant $C>0$ independent of $m$.
Then 
\begin{equation*}
    m(|x| \geq R) \leq \frac{C}{M}.
\end{equation*}
Let $\varepsilon>0$. 
Choosing $M$ such that $C/M \leq \varepsilon$ and $R$ associated to this choice of $M$, for any $m$ in the sublevel set, we have 
\begin{equation*}
    m(|x| \geq R) \leq \varepsilon,
\end{equation*}
and the set $\text{Sub}$ is tight. By Prokhorov's criterion, $\text{Sub}$ is weakly relatively compact. 
When $\Omega \subset \mathbb{R}^d$ is compact, the set $\text{Sub}$ automatically tight and thus weakly relatively compact. Then the closure of $\text{Sub}$ is weakly compact.

Next, by Assumption~\ref{hyp:varphi} and Remark \ref{rem:regularization} (see also Appendix \ref{app:reg-mapping} for details), the functional $\varphi$ is  weakly lower semicontinuous on $\text{Sub}$ since 
\begin{equation*}
\sup_{m \in \text{Sub}} \varphi(m) < +\infty.
\end{equation*}
Together with Assumption~\ref{hyp:G}, this implies that $\mathsf{F}$ is weakly lower semicontinuous. Therefore, any minimizing sequence admits a weakly convergent subsequence whose limit $\bar{m}$ satisfies
\begin{equation*}
\mathsf{F}(\bar{m}) \leq \liminf_{k \to \infty} \mathsf{F}(m_k)
= \inf_{m \in \mathcal{P}(\Omega)} \mathsf{F}(m),
\end{equation*}
which proves existence.

\noindent \textit{Step 2: Absolute continuity.} By Assumption \ref{hyp:varphi}, the finiteness of the regularization $\varphi$ implies that any minimizer is absolutely continuous with respect to the Lebesgue measure.

\noindent \textit{Step 3: Stationary points.} We start with the if part. Let $m \in \bar{\mathcal{P}}_V(\Omega)$ be a stationary point (recall Definition \ref{def:stationary-point}). Then by Lemma \ref{lemma:flat-diff-reg}, we have that 
\begin{equation*}
\delta \mathsf{F}(m)(\mu - m) = \int_{\Omega} \frac{\delta F}{\delta m}(m)(x) \dd (\mu - m)(x) =  0
\end{equation*}
for all $\mu \in \bar{\mathcal{P}}_V(\Omega)$. Hence \eqref{eq:charac-min-flat} holds. 

We now turn to the only if part. Assume that $m \in \bar{\mathcal{P}}_V(\Omega)$ satisfies \eqref{eq:charac-min-flat}. Integrating both sides with respect to $(\mu - m)$ yields that \eqref{eq:charac-min} holds. Thus $m$ is a stationary point. 

\noindent \textit{Step 4: Characterization of solutions.} 
Assume that \(\mathsf{F}\) is (resp. strictly) convex. We first prove the only if direction.

Let $m \in \bar{\mathcal{P}}_V(\Omega)$ be a minimizer of Problem \eqref{pb:mean-field}. Then $\mathsf{F}(\mu) \geq \mathsf{F}(m)$ for any $\mu \in \mathcal{P}(\Omega)$. By the first variation and flat differentiability, we obtain
\begin{equation*}
    \int_{\Omega} \frac{\delta \mathsf{F}}{\delta m}(m)(x) \dd (\mu - m)(x) \geq 0.
\end{equation*}
Let $\varepsilon >0$, $x \in \Omega$ and consider the absolutely continuous measure
\begin{equation*}
\dd \mu^{\varepsilon, x} = \frac{\mathds{1}_{B(x,\varepsilon)}}{\int_{\Omega} \mathds{1}_{B(x,\varepsilon)}(y) \dd y} \dd y,
\end{equation*}
where $B(x,\varepsilon)$ denotes the ball of $\Omega$ of radius $\varepsilon$, centered in $x$.
Plugging into the last inequality yields 
\begin{equation*}
    \frac{1}{\int_{\Omega} \mathds{1}_{B(x,\varepsilon)}(y) \dd y} \int_{B(x,\varepsilon)} \frac{\delta \mathsf{F}}{\delta m}(m)(y) \dd y \geq \int_{\Omega} \frac{\delta \mathsf{F}}{\delta m}(m)(x) \dd m(x).
\end{equation*}
By Lebesgue differentiation theorem, taking the limit $\varepsilon \to 0$
\begin{equation*}
     \frac{\delta \mathsf{F}}{\delta m}(m)(x) \geq \int_{\Omega} \frac{\delta \mathsf{F}}{\delta m}(m)(x) \dd m(x), \quad \dd x \; \text{almost everywhere}.
\end{equation*}
Since any minimizer of $\mathsf{F}$ is absolutely continuous with respect to the Lebesgue measure, we obtain
\begin{equation*}
    \frac{\delta \mathsf{F}}{\delta m}(m)(x) \geq \int_{\Omega} \frac{\delta \mathsf{F}}{\delta m}(m)(x) \rho(x) \dd x \eqqcolon C, \quad \dd x \; \text{almost surely}.
\end{equation*}
Defining
\begin{equation*}
g(x) = \frac{\delta \mathsf{F}}{\delta m}(m)(x) - C,
\end{equation*}
we have that $g(x) \geq 0$, $\dd x$ almost surely and $\int_{\Omega} g \rho \dd x = 0$,
implying that 
\begin{equation*}
g(x) = 0, \quad \dd x \; \text{almost everywhere}.
\end{equation*}
Hence \eqref{eq:charac-min-flat} holds.

We now prove the if direction. Let $m \in \bar{\mathcal{P}}_V(\Omega)$ be a stationary point. By the (resp. strict) convexity of $\mathsf{F}$, we have
\begin{equation} \label{ineq:convexity-F}
\mathsf{F}(\mu) \geq \mathsf{F}(m) +  \int_{\Omega} \frac{\delta \mathsf{F}}{\delta m}(m)(x) \dd (\mu - m)(x),
\end{equation}
for any $\mu \in \mathcal{P}(\Omega)$ (resp. the inequality is strict). Combining \eqref{ineq:convexity-F} with \eqref{eq:charac-min-flat}, we obtain
\begin{equation*}
\mathsf{F}(\mu) \geq \mathsf{F}(m),
\end{equation*}
for any $\mu \in \mathcal{P}(\Omega)$ (resp. the inequality is strict), which concludes the proof.

\noindent \textit{Step 5: Uniqueness.} If $\mathsf{F}$ is strictly convex, then \eqref{ineq:convexity-F} holds with a strict inequality, concluding the proof. 
\end{proof}

As a consequence of Proposition \ref{lemma:optimality}, we derive the first-order optimality condition for the semi-linearized problem \eqref{pb:semi-linearized}. This condition could also be established directly, using arguments similar to those in the proof of Proposition \ref{lemma:optimality}. We adopt the present approach to avoid unnecessary repetition.

\begin{remark}[First order condition of Problem \eqref{pb:semi-linearized}] \label{remark:FOC-P-delta} Let $m \in \bar{\mathcal{P}}_V(\Omega)$. By Lemma \ref{lemma:existence-uniqueness}, let  $\mu \in \bar{\mathcal{P}}_V(\Omega)$ be the minimizer of Problem \eqref{pb:semi-linearized}. Then, by Proposition \ref{lemma:optimality} applied to the problem
    \begin{equation*}
        \inf_{\mu \in \mathcal{P}(\Omega)} \left\{\mathsf{G}_m(\mu) + \varphi(\mu)\right\}, \quad  \mathsf{G}_m(\mu) \coloneqq \int_{\Omega} \frac{\delta \mathsf{G}}{\delta m}(m)(x) \dd \mu(x),
    \end{equation*}
    the minimizer satisfies the first order condition
    \begin{equation*}
        \frac{\delta \mathsf{G}}{\delta m}(m)(x) + \frac{\delta \varphi}{\delta m}(\mu)(x) = \text{const}, \quad \dd x \; \text{almost everywhere}.
    \end{equation*}
\end{remark}

\paragraph{Vanishing regularization}
We conclude this section by discussing the vanishing regularization regime, in which the regularization term is weighted by a parameter $\varepsilon>0$ that tends to zero. More precisely, we consider the minimization problem
\[
    \inf_{m \in \mathcal{P}(\Omega)} \big\{ \mathsf{G}(m)+\varepsilon\varphi(m)\big\}.
\]
As $\varepsilon\to 0$, the regularization term becomes negligible, and the minimizers of the regularized problem are expected to converge to minimizers of the unregularized energy $\mathsf{G}$. Indeed, as shown in 
Proposition \ref{lemma:optimality}, the weak compactness property of the sublevet sets is independant of the regularization term. Thus any weak limit point $m^0$ of a family of minimizers $(m^\varepsilon)_{\varepsilon>0}$ satisfies
\[
    m^0\in\argmin_{m \in \mathcal{P}(\Omega)}  \mathsf{G}(m).
\]

The same remark applies to the semi-linearized \eqref{pb:semi-linearized} involved at each step of Algorithm \ref{alg:GCG-varphi}. Again, the weak compactness property is independant on the regularization. However here the vanishing regularization limit leads to concentration on Dirac masses. If $\frac{\delta \mathsf{G}}{\delta m}(m)$ admits a unique minimizer of the form $\delta_{\bar{x}}$, we obtain
\[
    \mu^\varepsilon\rightharpoonup\delta_{\bar{x}},
    \quad\text{as }\varepsilon\to 0.
\]
We emphasize that this concentration phenomenon is driven by the structure of the unregularized flat derivative energy $\frac{\delta \mathsf{G}}{\delta m}$, while the regularization $\varphi$ may only influence the selection of a minimizer when $\frac{\delta \mathsf{G}}{\delta m}(m)$ admits multiple minimizers.

\subsection{The non-convex case} \label{non-convex}

In this subsection, we derive convergence rates in the non-convex setting. As in the previous section, and unlike in the subsequent sections, we do not assume that $\mathsf{G}$ is convex. We establish quantitative convergence rates for the sequence of minimal exploitabilities, thereby proving convergence towards stationary points of $\mathsf{F}$.

The next result is an adaptation of \cite[Theorem 1]{lacoste2016convergence} to the mean-field setting. Quite remarkably, the arguments developed in the finite dimensional setting easily adapt to the mean-field case even in absence of vectorial space structure. 

Recall the definition \eqref{def:epsilonk-sigmak} of the sequence $(\sigma_k)_{k \in \mathbb{N}}$.

\begin{lemma} \label{lemma:min-exploit}
    The sequence of exploitability satisfies $\min_{0 \leq k \leq n} \sigma_k \leq \sigma(n)$
    with 
    \begin{itemize}
        \item  $\sigma(n) = \max \{2 \varepsilon_0, C \} /\ln(n+1)$ when $\theta_k = 1/(1+k)$ (Prescribed case),
        \item $\sigma(n) = \max \{2 \varepsilon_0, C \} / \sqrt{n + 1}$  when $\theta_k = \min\{\sigma_k/C, 1\}$ (Exploitability based),
    \end{itemize}  
    for any $n \in \mathbb{N}$.
\end{lemma}

\begin{proof}
    Let $(m_k)_{k \in \mathbb{N}}$ and $(\mu_k)_{k \in \mathbb{N}}$ be the sequence generated by Algorithm \ref{alg:GCG-varphi}. Using that $m_0 \in \bar{\mathcal{P}}_V(\Omega)$, we have that $\mu_k \in \bar{\mathcal{P}}_V(\Omega)$ for all $k \in \mathbb{N}$ by Lemma \ref{lemma:existence-uniqueness}. Then by convexity of the space $\bar{\mathcal{P}}_V(\Omega)$ we further have that $m_k \in \bar{\mathcal{P}}_V(\Omega)$ for all $k \in \mathbb{N}$.
    Hence we can apply Lemma \ref{lemma:main-ineq-sigma-eps},
    \begin{equation} \label{ineq:Fk-sigmak-thetak}
        \mathsf{F}(m_{k + 1}) - \mathsf{F}(m_k) \leq - \theta_k \sigma_k + \frac{\theta_k^2 C}{2}.
    \end{equation}
    \noindent \textit{Step 1: Prescribed step size.} Let $\theta_k = 1/(k+1)$. 
    Re-arranging the terms in the last inequality and summing over the $n \in \mathbb{N}$ first one, we have that 
    \begin{equation*}
        \sum_{k = 0}^n \theta_k \sigma_k \leq F(m_0) - F(m_{n+1}) + \frac{C}{2} \sum_{k = 0}^n \theta_k^2.
    \end{equation*}
    On the one hand we use that $F(m_{n+1}) \geq \inf_{m \in \mathcal{P}(\Omega)} F(m)$ together with definition of $\varepsilon_0$, on the other hand, by definition of the minimum we derive that 
    \begin{equation} \label{ineq:intermediary-sigma-k}
        \min_{0 \leq k \leq n} \sigma_k \sum_{k = 0}^n \theta_k \leq \varepsilon_0 + \frac{C}{2} \sum_{k = 0}^n \theta_k^2.
    \end{equation}
    Then we have that 
    \begin{equation*}
        \sum_{k = 0}^n \theta_k = \sum_{k = 0}^n \frac{1}{k+1} \geq \ln(n + 1), \quad  \sum_{k = 0}^n \theta_k^2 \leq \sum_{k = 0}^{\infty} \frac{1}{(k+1)^2}  = \frac{\pi^2}{6}.
    \end{equation*}
    Together with \eqref{ineq:intermediary-sigma-k} yields
    \begin{equation*}
        \min_{0 \leq k \leq n} \sigma_k \leq \max\{2 \varepsilon_0, C \}/\ln(n+1).
    \end{equation*}
    \noindent \textit{Step 2: Exploitability based.}
    Let $\theta_k = \min\{\sigma_k/C, 1\}$ be the minimum in the right-hand side of the inequality \eqref{ineq:Fk-sigmak-thetak}. If $\sigma_k/C \leq 1$, we have that 
    \begin{equation*}
        \frac{\sigma_k^2}{2C} \leq  \mathsf{F}(m_k) - \mathsf{F}(m_{k + 1}).
    \end{equation*}
    Summing both sides we obtain and considering the minimum of the exploitability terms and the definition of $\varepsilon_0$ yields 
    \begin{equation} \label{eq:rate-sqrt}
        \min_{0 \leq k \leq n} \sigma_k \leq  \sqrt{\frac{2C\varepsilon_0}{n+1}}.
    \end{equation}
    When $\sigma_k/C \geq 1$, the inequality \eqref{ineq:Fk-sigmak-thetak} yields 
    \begin{equation*}
        \frac{\sigma_k}{2} \leq  \mathsf{F}(m_k) - \mathsf{F}(m_{k + 1}).
    \end{equation*}
Taking the sum and the minimum as before, 
    \begin{equation*}
        \min_{0 \leq k \leq n} \sigma_k \leq  \frac{\varepsilon_0}{n+1}.
    \end{equation*}
    The worst case is thus given by \eqref{eq:rate-sqrt}, concluding the step and the proof. 
\end{proof}

\subsection{The convex case} \label{sec:convex}
In this subsection, we further assume that $\mathsf{G}$ is convex, implying that $\mathsf{F}$ is also convex. In this situation, we show, without any additional structure, the convergence of the method toward the global minimum of Problem \eqref{pb:mean-field}.

To be more precise, by Proposition \ref{lemma:optimality}, a point $m \in \bar{\mathcal{P}}_V(\Omega)$ is a global minimizer of Problem \eqref{pb:mean-field} if and only if the exploitability $\sigma(m) = 0$. Hence, Theorem \ref{thm:convergence-convex} below establishes a sublinear rate of convergence of Algorithm \ref{alg:GCG-varphi} toward a (resp. the) minimizer of Problem \eqref{pb:mean-field} (resp. if $\mathsf{F}$ is strictly convex).

\begin{lemma} \label{lemma:varepsilon-leq-sigma}
    We have that $\varepsilon(m) \leq \sigma(m)$ for all $m \in \bar{\mathcal{P}}_V(\Omega)$.
\end{lemma}

\begin{proof}
     This inequality is a direct consequence of the convexity assumption and is well known in the Frank-Wolfe literature \cite{jaggi2013revisiting}. Let $m \in \bar{\mathcal{P}}_V(\Omega)$ and $\mu \in \mathcal{P}(\Omega)$. Using the flat convexity of $\mathsf{G}$, we have that 
    \begin{equation*}
        \int_{\Omega} \frac{\delta \mathsf{G}}{\delta m}(m)(x) \dd (\mu-m)(x) \leq \mathsf{G}(\mu) - \mathsf{G}(m).
    \end{equation*}
    Adding $\varphi(\mu) - \varphi(m)$ both sides yields 
    \begin{equation*}
        \int_{\Omega} \frac{\delta \mathsf{G}}{\delta m}(m)(x) \dd (\mu-m)(x) + \varphi(\mu) - \varphi(m) \leq \mathsf{F}(\mu) - \mathsf{F}(m).
    \end{equation*}
    First multiplying by $-1$ and then considering the supremum with respect to $\mu$ both sides yields 
    \begin{equation*}
        \sup_{\mu \in \mathcal{P}(\Omega)} \left\{\int_{\Omega} \frac{\delta \mathsf{G}}{\delta m}(m)(x) \dd (m-\mu)(x) + \varphi(m) - \varphi(\mu) \right\} \geq  \mathsf{F}(m) - \inf_{\mu \in \mathcal{P}(\Omega)} \mathsf{F}(\mu).
    \end{equation*}
    By definition \eqref{def:varepsilon-m}-\eqref{def:sigma-m} the conclusion follows.
\end{proof}
From this estimate, we can derive a quantitative convergence rate on the primal gap. 

\begin{theorem} \label{thm:convergence-convex}
    For all $k \in \mathbb{N}$, let $\theta_k = \frac{2}{k+2}$. Then $\varepsilon_k \leq \frac{2C}{k+2}$.
\end{theorem}

\begin{proof}
    \noindent \textit{Step 1: Inequalities.}
    By Lemma \ref{lemma:main-ineq-sigma-eps}, we have that 
    \begin{equation*}
        \mathsf{F}(m^{\theta}) - \inf_{\mu \in \mathcal{P}(\Omega)} \mathsf{F}(\mu) \leq \mathsf{F}(m) -\inf_{\mu \in \mathcal{P}(\Omega)} \mathsf{F}(\mu) - \theta \sigma(m) + \frac{\theta^2 C}{2},
    \end{equation*}
    for  any $\theta \in [0,1]$ and $\mu, m \in \bar{\mathcal{P}}_V(\Omega)$ where $m^\theta = \theta \mu + (1 - \theta) m$. 
    By definition  of the primal gap \eqref{def:varepsilon-m} we have
    \begin{equation*}
         \varepsilon(m^{\theta}) \leq \varepsilon(m) - \theta \sigma(m) + \frac{\theta^2 C}{2}.
    \end{equation*}
    By Lemma \ref{lemma:varepsilon-leq-sigma}, we have that 
    \begin{equation} \label{ineq:vareps-theta}
         \varepsilon(m^{\theta}) \leq \varepsilon(m)(1 - \theta) + \frac{\theta^2 C}{2}.
    \end{equation}
    Before turning to the proof of the convergence rate, we derive two additional inequalities. First, remark that applying \eqref{ineq:vareps-theta} with $\theta = 1$ yields the uniform bound on the primal gap
    \begin{equation} \label{ineq:unifo-bound-varepsilon}
        \varepsilon(\mu) \leq \frac{C}{2},
    \end{equation}
    for any $\mu \in \mathcal{P}(\Omega)$. Then, choosing $m = m_k$ and $\mu = \mu_k$ and $\theta = \theta_k$ (and thus  fixing $m^{\theta} = m_{k+1}$) the following inequality for the primal gap sequence holds
    \begin{equation} \label{ineq:varepsilonk-k-plus-1}
         \varepsilon_{k+1} \leq \varepsilon_k (1 - \theta_k) + \frac{\theta^2_k C}{2}.
    \end{equation}
    
    \noindent \textit{Step 2: Convergence result.} The proof is completed by induction exactly as in the proof of \cite[Theorem 1]{jaggi2013revisiting}. Suppose that $\varepsilon_k \leq \frac{2C}{k+2}$ holds at step $k \in \mathbb{N}$. By  \eqref{ineq:varepsilonk-k-plus-1}, we have that 
    \begin{align*} \label{ineq:varepsilon-theta}
         \varepsilon_{k+1} & \leq \frac{2}{k+2}\varepsilon_{k} + \frac{2}{(k+2)^2} C \\
         & \leq \frac{2C}{k+2} \left(1 - \frac{1}{k+2}\right) \\
         & \leq \frac{2C}{k+3}, 
    \end{align*}
    where from the first line to the second line, we used the induction hypothesis $\varepsilon_{k} \leq \frac{2C}{k+2}$. The conclusion of the step follows by induction verifying that $\varepsilon_{0} \leq C$ holds by \eqref{ineq:unifo-bound-varepsilon}.
\end{proof}

\begin{remark}
If the value of the infimum of $\mathsf{F}$ is known, one can further obtain
$\epsilon_k \leq \frac{C}{2}(1-\frac{1}{2C})^{k}$
by choosing $\theta_k = \frac{\varepsilon_k}{C}$.

Indeed, consider the minimizer
$\theta_k = \min\{\frac{\varepsilon_k}{C},1\}$
with respect to $\theta \in [0,1]$ on the right-hand side of \eqref{ineq:vareps-theta}.
By \eqref{ineq:unifo-bound-varepsilon}, we have
$\frac{\varepsilon_k}{C} \leq \frac{1}{2}$.
Hence, $\theta_k = \frac{\varepsilon_k}{C}$, and \eqref{ineq:vareps-theta} yields
\begin{equation*}
    \varepsilon_{k+1} \leq \varepsilon_k \left(1 - \frac{1}{2C} \right).
\end{equation*}
We state this result as a remark, since its applicability is rather limited.
\end{remark}

\subsection{Relatively strong convex and Lipschitz continuous case} \label{sec:relative-strong-Lip}

In this section, we further assume that there exists a divergence mapping
$$
d_{\varphi} \colon \mathcal{P}(\Omega) \times \mathcal{P}(\Omega) \to [0,+\infty],
$$
convex with respect to its first variable, such that
\begin{equation} \label{hyp:d-convexity}
\varphi(m) \geq \varphi(\mu)
+ \delta \varphi (\mu) (m - \mu)
+ d_{\varphi}(m, \mu).
\end{equation}
Notice that, at this stage, both the first variation term and the divergence may be infinite.
Following the terminology of \cite{lu2018relatively}, we say that $\varphi$ is relatively strongly convex with respect to the divergence $d_{\varphi}$.

We also assume that the first variation of the Gibbs functional is Lipschitz continuous with respect to the divergence $d_{\varphi}$. More precisely, there exists a constant $L>1$ such that
\begin{equation} \label{hyp:Lip-delta-G}
\left |
\int_{\Omega}
\left(
\frac{\delta \mathsf{G}}{\delta m}(\mu)(x)
- \frac{\delta \mathsf{G}}{\delta m}(m)(x)
\right)
\dd (\mu - m)(x)
\right |
\leq L d_{\varphi}(m, \mu),
\end{equation}
for all $\mu, m \in \bar{\mathcal{P}}_V(\Omega)$ such that 
\begin{equation} \label{eq:mu-argmin-step}
    \mu = \argmin_{\mu' \in \mathcal{P}(\Omega)} \left\{\int_{\Omega} \frac{\delta \mathsf{G}}{\delta m}(m)(x) \dd \mu'(x) +  \varphi(\mu') \right\}.
\end{equation}
We say that $\mathsf{G}$ is relatively Lipschitz continuous with respect to the divergence $d_{\varphi}$.

We first discuss these two assumptions and their relation to the Bregman divergence.
We then state a technical lemma, which provides an estimate of the primal gap in terms of the optimality gap.
This estimate is the key ingredient in the proof of the main convergence result, stated in Theorem \ref{thm:main-conv-exp}.
Finally, we provide examples of functionals fitting the present setting.

\paragraph{Some remarks}
We start with some remarks on the assumptions \eqref{hyp:d-convexity} and \eqref{hyp:Lip-delta-G}.
\begin{remark}[Link with Bregman divergence] \label{rem:bregman-divergence}
The mapping
$$
D_{\varphi} \colon \mathcal{P}(\Omega) \times \mathcal{P}(\Omega)
\to [0,+\infty]
$$
defined as
\begin{equation*}
D_{\varphi}(m,\mu)
\coloneqq
\varphi(m)-\varphi(\mu)
- \delta \varphi (\mu) (m - \mu)
\end{equation*}
is called the Bregman divergence associated with the convex functional $\varphi$.
Whenever this quantity is well-defined, a canonical choice of divergence is 
$$
d_{\varphi} = D_{\varphi},
$$
in which case \eqref{hyp:d-convexity} holds as an equality.

Assume that the regularization $\varphi$ is flat differentiable at $\mu \in \mathcal{P}(\Omega)$.
This typically holds if $\mu$ is the the minimizer of the semi-linearized problem \eqref{pb:semi-linearized} which is involved at each step of Algorithm \ref{alg:GCG-varphi}, see Remark \ref{remark:FOC-P-delta}.

\begin{enumerate}
\item \textit{Boltzmann entropy.}
If $\varphi$ is the Boltzmann entropy, then the Bregman divergence $D_{\varphi}(m,\mu)$ coincides with the relative entropy

$$
D_{\varphi}(m,\mu) = \mathsf{H}(m\vert\mu).
$$

\item \textit{$L^p(\Omega)$ norm.}
If $\varphi = \mathsf{J}_p$, then the Bregman divergence is given by
\begin{equation*}
D_{\varphi}(m,\mu) = \int_{\Omega} \left(\rho_{m}^p - \rho_{\mu}^p - p |\rho_{\mu}|^{p-1}(\rho_{m} - \rho_{\mu}) \right)\dd x.
\end{equation*}

\item \textit{Fisher information}.
If $\varphi$ is the Fisher information, then the Bregman divergence is the relative Fisher information
  \begin{equation*}
    D_{\varphi}(m,\mu) = \mathsf{I}(m\vert\mu).
  \end{equation*}
\end{enumerate}
\end{remark}

\begin{remark}[Convexity of the divergence]
We require the convexity of the divergence mapping with respect to its first variable. When $\varphi$ is the regularization associated with the entropy or the $L^p$ norm, $p \geq 2$, it is readily seen that both the relative entropy and the divergence associated with the $L^p$ norm are convex with respect to their first variable. The same property holds in the case of the Fisher information.

Let us explain the latter point. We consider three probability measures
$m^1,m^2,\mu\in\mathcal{P}(\Omega)$, absolutely continuous with respect to the Lebesgue measure, and denote their densities by $\rho_{m}^1,\rho_{m}^2$ and $\rho$, respectively. We allow the Fisher information to take the value $+\infty$. For $\theta\in[0,1]$, let
\begin{equation*}
m^\theta=(1-\theta)m^1+\theta m^2,
\qquad
\rho^\theta=(1-\theta)\rho_{m}^1+\theta\rho_{m}^2.
\end{equation*}
By Remark \ref{rem:bregman-divergence}, provided that the divergence associated with the Fisher information is given by the relative Fisher information, we have
\begin{align*}
    d_{\varphi}(m^\theta,\mu)
    =\mathsf{I}(m^\theta\vert \mu)
    =
    \int_{\Omega}
    \left|
        \frac{\nabla\rho^\theta}{\rho^\theta}
        -
        \frac{\nabla \rho_{\mu}}{\rho_{\mu}}
    \right|^2
    \rho^\theta \mathrm{d}x.
\end{align*}
For any $x \in \Omega$, we consider the convex perspective function 
\begin{equation*}
\Phi_x(a,b) 
=
\begin{cases} 
a \left|\frac{b}{a} - \frac{\nabla \rho_{\mu}(x)}{\rho_{\mu}(x)} \right|^2, & a>0,\\[0.5em]
0, & (a,b)=(0,0),\\
+\infty, & a=0, b\neq 0.
\end{cases}
\end{equation*}
Therefore, pointwise,
\begin{align*}
    \Phi_x(\rho^\theta(x),\nabla\rho^\theta(x))  \leq  (1-\theta) \Phi_x(\rho^1_m(x),\nabla\rho^1_m(x))  + \theta \Phi_x(\rho^2_m(x),\nabla\rho^2_m(x)).
\end{align*}
Hence, the convexity of the relative Fisher information follows from integrating over $\Omega$ both sides and from the fact that
\begin{equation*}
\mathsf{I}(m^\theta \vert \mu) =
    \int_{\Omega}  \Phi_x(\rho^\theta(x),\nabla\rho^\theta(x)) \mathrm{d}x.
\end{equation*}
\end{remark}

\begin{remark}[Link with the curvature of $\mathsf{G}$.] \label{rem:finite-curvature} Provided that the divergence is finite, the relative smoothness assumption \eqref{hyp:Lip-delta-G} implies that $\mathsf{G}$ has finite curvature. Indeed, let $m,\mu \in \bar{\mathcal{P}}_V(\Omega)$ such that $d_{\varphi}(\mu,m)$ is finite. 
Let $\theta \in [0,1]$ and denote $m^\theta = (1-\theta) m + \theta \mu$. We have 
    \begin{equation*}
        \mathsf{G}(m^\theta)-\mathsf{G}(m) = \int_0^\theta \int_{\Omega}\frac{\delta \mathsf{G}}{\delta m}(m^s)(x) \dd (\mu - m)(x) \dd s, \quad m^s \coloneqq (1-s) m + s \mu,
    \end{equation*}
    Then  
    \begin{align} \nonumber
        &\mathsf{G}(m^\theta)-\mathsf{G}(m) - \int_{\Omega}\frac{\delta \mathsf{G}}{\delta m}(m)(x) \dd (m^\theta - m)(x)\\
          & = \int_0^\theta \int_{\Omega} \left(\frac{\delta \mathsf{G}}{\delta m}(m^s)(x) -  \frac{\delta \mathsf{G}}{\delta m}(m)(x) \right) \dd (\mu - m)(x) \dd s. \label{eq:G-delta-G}
    \end{align}
Using \eqref{hyp:Lip-delta-G} and \eqref{eq:G-delta-G} yields
\begin{align*}
    \left | \int_0^\theta \int_{\Omega} \left(\frac{\delta \mathsf{G}}{\delta m}(m^s)(x) -  \frac{\delta \mathsf{G}}{\delta m}(m)(x) \right) \dd (\mu - m)(x) \dd s  \right |\leq  L \int_0^\theta d_{\varphi}(m,m^s) \dd s.
\end{align*}
By convexity of $d$, we have that $d(m^s,m) \leq s d(\mu,m)$ for any $s \in [0,\theta]$. Thus
\begin{align*}
    \left | \int_0^\theta \int_{\Omega} \left(\frac{\delta \mathsf{G}}{\delta m}(m^s)(x) -  \frac{\delta \mathsf{G}}{\delta m}(m)(x) \right) \dd (\mu - m)(x) \dd s  \right | 
    \leq \frac{\theta^2 L}{2} d_{\varphi}(m,\mu),
\end{align*}
Together with \eqref{eq:G-delta-G}, yields
\begin{align}  \label{ineq:general-curvature}
        \mathsf{G}(m^\theta)-\mathsf{G}(m) - \int_{\Omega}\frac{\delta \mathsf{G}}{\delta m}(m)(x) \dd (m^{\theta} - m)(x) \leq \frac{\theta^2 L}{2} d_{\varphi}(m,\mu).
\end{align}
For any $m, \mu \in \bar{\mathcal{P}}_V(\Omega)$ such that $d_{\varphi}(m,\mu) \leq C/L$, we obtain \eqref{eq:finite-curvature} which concludes the remark. 
\end{remark}

\paragraph{Main result}
This paragraph is dedicated to the proof of the main convergence result of this section, Theorem \ref{thm:main-conv-exp}.

\begin{lemma} \label{lemma:sigma-leq-varepsilon}
For any $m \in \bar{\mathcal{P}}_V(\Omega)$, there exists a universal constant $C>0$, such that $\sigma(m) \leq C \varepsilon(m).$
\end{lemma}

\begin{proof}
Let $m \in \bar{\mathcal{P}}_V(\Omega)$ and consider 
\begin{equation} \label{def:mu-argmin}
    \mu = \argmin_{\mu' \in \mathcal{P}(\Omega)} \left\{\int_{\Omega} \frac{\delta \mathsf{G}}{\delta m}(m)(x) \dd \mu'(x) +  \varphi(\mu') \right\},
\end{equation}
the argmin being uniquely attained by Lemma \ref{lemma:existence-uniqueness}.
On the one hand, by definition of $\mu$ we have 
\begin{align*}
    \sigma(m) & = \varphi(m) -  \varphi(\mu)  + \int_{\Omega}\frac{\delta \mathsf{G}}{\delta m}(m)(x) \dd (m-\mu)(x)  \\
    & \geq   \varphi(m) -  \varphi(\mu) -  \delta \varphi (\mu) (m - \mu)
\end{align*}
where the second equality follows by the variational condition \eqref{inequality:opt-semi-linear} satisfied by the minimizer $\mu$ established in Lemma \ref{lemma:existence-uniqueness}.
Then \eqref{hyp:d-convexity} yields 
\begin{align} \label{ineq:expolit-dist}
    \sigma(m) & \geq d_{\varphi}(m,\mu).
\end{align}
On the other hand, for any $m \in \bar{\mathcal{P}}_V(\Omega)$ and $\mu \in \mathcal{P}(\Omega)$ we can refine the inequality obtained in Lemma \ref{lemma:main-ineq-sigma-eps}, replacing the inequality \eqref{ineq:cuvrature-G-k} by the inequality \eqref{ineq:general-curvature} obtained in Remark \ref{rem:finite-curvature}. Then it is direct that 
\begin{equation*}
        \mathsf{F}(m^{\theta}) - \mathsf{F}(m) + \theta \sigma(m) \leq \frac{L \theta^2}{2} d_{\varphi}(m,\mu).
\end{equation*}
By definition of the primal gap \eqref{def:varepsilon-m} and using \eqref{ineq:expolit-dist}, we  derive that 
\begin{equation} \label{ineq:epsilon-sigma-d}
        \theta \sigma(m) \leq \varepsilon(m) + \frac{L \theta^2}{2} \sigma(m).
\end{equation}
Re-arranging, we obtain 
\begin{equation*}
        \sigma(m) \theta \left( 1 - \frac{L \theta}{2} \right) \leq  \varepsilon(m).
\end{equation*}
Choosing $\theta = 1/L$, the conclusion follows.
\end{proof}

We can now formulate the main convergence result of this section. Given $m_k$ and $\mu_k$ generated by Algorithm \ref{alg:GCG-varphi} we denote $m^\theta_{k} = \theta \mu_k + (1-\theta) m_k$. Let us notice that from \eqref{ineq:epsilon-sigma-d}, the following inequality holds
\begin{equation} \label{ineq:epsilon-sigma-d-k}
        \varepsilon(m_k^\theta) \leq \varepsilon(m_k) - \theta \sigma_k + \frac{C \theta^2}{2} d_{\varphi}(m_k,\mu_k),
\end{equation}
for any $k \in \mathbb{N}$ and any $C \geq L$.
We can now introduce three different updating rules for the weight sequence $(\theta_k)_{k \in \mathbb{N}}$.

\begin{itemize} \label{def:constants}
    \item (Constant) The stepsize $\theta_k = \frac{1}{C}$ with $C \geq L$.
    \item (Exploitability-based) The stepsize $\theta_k = \min \left\{1, \frac{\sigma_k}{C d_{\varphi}(m_k,\mu_k)} \right\}$, with $C \geq L$, which corresponds to the minimal argument in the right-hand side of \eqref{ineq:epsilon-sigma-d-k}.
    \item (Quasi-Armijo-Goldstein) Fix two parameters $c\in(0,1)$ and $\tau \in (0,1)$. At iterate $k$, we say that $\theta \in [0,1]$ satisfies the Quasi-Armijo-Goldstein condition (QAG) if 
    \begin{equation} \label{def:QAG}
        \mathsf{F} (\theta \mu_k + (1 -\theta) m_k) \leq \mathsf{F} (m_k) - c \theta \sigma_k.
    \end{equation}
    Then $\theta_k = \tau^{i_k}$ where $i_k$ is the smallest index in $\mathbb{N}$ such that $\tau^{i_k}$ satisfies the QAG condition. 
    
    \item (Optimal) \label{page:optimal} The stepsize $\theta_k$ is defined as 
    \begin{equation*}
        \theta_k \in \argmin_{ \theta \in [0,1]}  \mathsf{F} (\theta \mu_k + (1 -\theta) m_k).
    \end{equation*}
\end{itemize}

\begin{remark}
    The two first updating rules require the knowledge of a good constant $C\geq L$, close enough to $L$, which might not be available in practice. 
\end{remark}

\begin{theorem}[Linear convergence rate] \label{thm:main-conv-exp}There exists a constant $\lambda \in (0,1)$ such that $\varepsilon_k \leq \lambda^k \varepsilon_0$ if $(\theta_k)_{k \in \mathbb{N}}$ satisfies one of the four updating rule given above. 
\end{theorem}

The proof closely follows the proof of \cite[Theorem 8]{lavigne2023generalized}.

\begin{proof} Let $k \in \mathbb{N}$. The proof is divided into four steps, each considering an update rule defined above. We first recall that $m_k, \mu_k \in \bar{\mathcal{P}}_V(\Omega)$ since $m_0 \in \bar{\mathcal{P}}_V(\Omega)$ and by Lemma \ref{lemma:existence-uniqueness}.
    Combining Lemma \ref{lemma:varepsilon-leq-sigma} and Lemma \ref{lemma:sigma-leq-varepsilon}, inequality \eqref{ineq:epsilon-sigma-d-k} yields 
\begin{equation} \label{ineq:vareps-m-theta-m}
        \varepsilon(m_k^\theta) \leq \varepsilon(m_k) \left(1 - \theta  + \frac{C \theta^2}{2} \right).
\end{equation}

\noindent \textit{Step 1: Constant stepsize.} 
Replacing $\theta = 1/C$ in \eqref{ineq:vareps-m-theta-m} yields $\varepsilon_{k + 1} \leq \varepsilon_{k} /C$ and the conclusion of the step follows. 

\noindent \textit{Step 2: Exploitability-based stepsize.}   First, suppose that 
$\min \{1, \frac{\sigma_k}{C d_{\varphi}(m_k,\mu_k)} \} = 1$, then $\sigma_k \geq C d_{\varphi}(m_k,\mu_k)$. In this case, the inequality
\eqref{ineq:epsilon-sigma-d-k} yields 
\begin{equation*}
        \varepsilon_{k+1} \leq \varepsilon_k - \frac{1}{2} \sigma_k \leq \frac{1}{2} \varepsilon_k,
\end{equation*}
since $\varepsilon_k \leq \sigma_k$ by Lemma \ref{lemma:varepsilon-leq-sigma}.
Now if $\delta_k = \frac{\sigma_k}{C d_{\varphi}(m_k,\mu_k)}$, then equation \eqref{ineq:epsilon-sigma-d-k} yields 
\begin{equation*} 
        \varepsilon_{k+1} \leq \varepsilon_k - \frac{ \sigma_k^2}{2 C d_{\varphi}(m_k,\mu_k)}.
\end{equation*}
First using that $\sigma_k \leq d_{\varphi}(m_k,\mu_k)$ by \eqref{ineq:expolit-dist} and that $\varepsilon_k \leq \sigma_k$ by Lemma \ref{lemma:varepsilon-leq-sigma}, yields 
\begin{equation*}
        \varepsilon_{k+1} \leq \varepsilon_k \left(1 - \frac{1}{2 C}\right),
\end{equation*}
concluding the step. 

\noindent \textit{Step 3: QAG stepsize.}  The following inequality is a direct consequence of Lemma \ref{lemma:varepsilon-leq-sigma} and  the definition of the optimal stepsize \eqref{def:QAG}, 
    \begin{equation} \label{ineq:vareps-tau-i}
        \varepsilon_{k+1} \leq    \varepsilon_{k}\left( 1  - c \tau^{i_k} \right).
    \end{equation}
To conclude, we only need to verify that there exists a $\theta \in (0,1)$ verifying the \eqref{def:QAG}. We use a reasoning by contraposition. Suppose that \eqref{def:QAG} does not hold for some $\theta \in (0,1)$. By Lemma \ref{lemma:main-ineq-sigma-eps} and Lemma \ref{lemma:varepsilon-leq-sigma}, we have
\begin{equation*}
F(m_k) - c \theta \sigma_k < F(\theta \mu_k + (1-\theta)m_k) \leq F(m_k) - \theta \sigma_k + \frac{C \theta}{2} \sigma_k.
\end{equation*}
Re-arranging, we obtain that $\theta > \bar{\theta} \coloneqq 2(1-c) /C$. Then \eqref{def:QAG} holds for any  $0 < \theta \leq \bar{\theta}$.

Then we show that $(i_k)_{k \in \mathbb{N}}$ is uniformly bounded. If $\bar{\theta} \geq  1$ then $i_k = 0$ and $\delta_k = 1$. Otherwise, $\bar{\theta} < 1$ and $\tau^i \leq \bar \theta$ if and only if $i \leq \bar{i} \coloneqq \ln(\bar \theta)/ \ln(\tau)$. Then $i_k \leq \bar{i}$ and \eqref{ineq:vareps-tau-i} yields 
\begin{equation*}
    \varepsilon_{k+1} \leq    \varepsilon_{k}\left( 1  - c \tau^{\bar{i}} \right),
\end{equation*}
concluding the step. 

\noindent \textit{Step 4: Optimal stepsize.} Taking the minimum with respect to $\theta \in [0,1]$ both sides in \eqref{ineq:vareps-m-theta-m} yields $ \varepsilon_{k + 1} \leq \varepsilon_{k} /C$ as in Step 1, concluding the step and the proof. 
\end{proof}

\paragraph{Examples} 
This paragraph is dedicated to examples of functional $\mathsf{G}$ and $\varphi$ satisfying the assumptions \eqref{hyp:d-convexity}-\eqref{hyp:Lip-delta-G} of the current subsection. Before detailling each case, we start with two preliminary estimates on the energy functionals, in the case $\Omega = \mathbb{R}^d$ and $\Omega \subset \mathbb{R}^d$ compact.

Suppose $\Omega \subset \R^d$ is compact and convex.
Consider functionals of the form
\begin{equation} \label{def:energy-functional-G-omega}
\mathsf{G}(m)
=
\int_{\Omega} U(x)\dd m(x)
+
\frac{1}{2}
\int_{\Omega \times \Omega}
k(x,y)\dd m(x)\dd m(y) + f\left(
        \int_{\Omega} g(x)\dd m(x)
    \right)
\end{equation}
where $U\colon\Omega\to\R$ is bounded,  $k\colon \Omega \times \Omega \to \R$ is an even, positive definite kernel belonging to $\mathcal{C}^{1,1}(\Omega \times \Omega)$, $f\colon\mathbb{R}\to\mathbb{R}$ is convex and nondecreasing with Lipschitz derivative, and $g\colon\mathbb{R}^d\to\mathbb{R}$ is bounded and measurable.
The first term is linear, the positive definiteness of $k$ ensures the convexity of the interaction term, while the last term is convex by construction.
By Proposition \ref{prop:internal-interaction-G-Omega-bounde} and \ref{prop:cylindrical-omega} in Appendix \ref{appendix:functionals}, the derivative of $\mathsf{G}$ is given by
\begin{equation*}
\frac{\delta \mathsf{G}}{\delta m}(m)(x)
=
U(x)
+
\int_{\Omega} k(x,y)\dd m(y) + f'\left(
        \int_{\Omega} g \dd m
    \right) g(x).
\end{equation*}
Then, for any $\mu,m\in \mathcal{P}(\Omega)$ for which the densities are well defined, we have
\begin{align} \nonumber
&
\int_{\Omega}
\left(
\frac{\delta \mathsf{G}}{\delta m}(\mu)(x)
-
\frac{\delta \mathsf{G}}{\delta m}(m)(x)
\right)
\dd(\mu-m)(x)
\\ \nonumber
&=
\int_{\Omega^2}
k(x,y)\dd(\mu-m)(y)\dd(\mu-m)(x)
\\
&\quad+
\left(
f'\left(\int_{\Omega} g \dd\mu \right)
-
f'\left(\int_{\Omega}g \dd m \right)
\right)
\int_{\Omega}g(x)\dd(\mu-m)(x). \label{eq:lip-derivative}
\end{align}
The potential $U$ plays no role in the relative $L$-smoothness. We start with the interaction term. 
Expanding the product gives
\begin{align*}
&\int_{\Omega^2}k(x,y)\dd(\mu-m)(y)\dd(\mu-m)(x)
\\
&=
\int_{\Omega^2}k(x,y)\dd\mu(y)\dd\mu(x)
-
\int_{\Omega^2}k(x,y)\dd\mu(y)\dd m(x)
\\
&\quad
-
\int_{\Omega^2}k(x,y)\dd m(y)\dd\mu(x)
+
\int_{\Omega^2}k(x,y)\dd m(y)\dd m(x).
\end{align*}
Let $\gamma\in\Pi(\mu,m)$, so that $\mu=(\pi^1)_\sharp\gamma$ and $m=(\pi^2)_\sharp\gamma$. Then
\begin{align}
\nonumber
&
\int_{\Omega^2}
k(x,y)\dd(\mu-m)(y)\dd(\mu-m)(x)
\\
\label{eq:W-gamma}
&=
\int_{\Omega^4}
\Big(
k(x,y)
-
k(x',y)
-
k(x,y')
+
k(x',y')
\Big)
\dd\gamma(y,y')
\dd\gamma(x,x').
\end{align}
Since $k\in \mathcal{C}^{1,1}(\Omega\times\Omega)$, the fundamental theorem of calculus applied twice yields
\begin{equation*}
k(x,y)-k(x',y)-k(x,y')+k(x',y')
=
\int_0^1\int_0^1
(x-x')^\top
D k(x^s,y^t)
(y-y')
\dd s\dd t,
\end{equation*}
where
\[
x^s=(1-s)x+sx',
\quad
y^t=(1-t)y+ty'.
\]
Therefore,
\begin{equation*}
\left|
k(x,y)-k(x',y)-k(x,y')+k(x',y')
\right|
\le
\|D k\|_\infty
|x-x'||y-y'|,
\end{equation*}
where $D k$ denotes the Jacobian matrix $D_y (\nabla_x k)$.
Using Young's inequality,
\[
|x-x'||y-y'|
\le
\frac12
\left(
|x-x'|^2
+
|y-y'|^2
\right)
\]
and combining this estimate with \eqref{eq:W-gamma}, we obtain
\begin{align} \nonumber
&
\left|
\int_{\Omega^2}
k(x,y)\dd(\mu-m)(y)\dd(\mu-m)(x)
\right|
\\ \nonumber
&\le
\frac{\|Dk\|_\infty}{2}
\int_{\Omega^4}
\left(
|x-x'|^2
+
|y-y'|^2
\right)
\dd\gamma(y,y')
\dd\gamma(x,x')
\\
&=
\|D k\|_\infty
\mathsf W_2(m,\mu)^2, \label{ineq:k-Dk-infty}
\end{align}
where the last equality follows by choosing $\gamma$ to be an optimal transport plan.
We now turn to the last term of \eqref{eq:lip-derivative}. Using that $f'$ is Lipschitz yields and that $g$ is bounded
\begin{align}  \nonumber
\left(
f'\left(\int_{\Omega} g \dd\mu \right)
-
f'\left(\int_{\Omega}g \dd m \right)
\right)
\int_{\Omega}g \dd(\mu-m) & \leq \mathrm{Lip}(f')\left|
        \int_{\mathbb{R}^d}g\dd(\mu-m)\right|^2 \\
        & \leq 2\|g\|_\infty^2
    \mathsf{TV}(\mu,m)^2. \label{ineq:f-prime}
\end{align}
Taking the absolute value in \eqref{eq:lip-derivative} and combining with \eqref{ineq:k-Dk-infty}-\eqref{ineq:f-prime} yields that 
\begin{align}  \nonumber 
            \left| \int_{\Omega}
    \left(
    \frac{\delta \mathsf{G}}{\delta m}(\mu)(x)
    -
    \frac{\delta \mathsf{G}}{\delta m}(m)(x)
    \right)
    \dd(\mu-m)(x) \right| \leq & \|D k\|_\infty
    \mathsf W_2(\mu,m)^2 \\
    & + 2\|g\|_\infty^2
    \mathsf{TV}(\mu,m)^2.\label{ineq:pre-relative-smooth}
\end{align}

Now we turn to the case $\Omega = \mathbb{R}^d$. In this situation, we consider energy functionals without interactions 
\begin{equation}
    \mathsf{G}(m)
    =
    \int_{\mathbb{R}^d} U(x)\dd m(x)
    +
    f\left(
        \int_{\mathbb{R}^d} g(x)\dd m(x)
    \right),
    \label{eq:example-G-coercive}
\end{equation}
where $U\colon\mathbb{R}^d\to\mathbb{R}$ is bounded from below, convex and coercive, $f\colon\mathbb{R}\to\mathbb{R}$ is convex and nondecreasing with Lipschitz derivative, and $g\colon\mathbb{R}^d\to\mathbb{R}$ is bounded and measurable. Since $m\mapsto\int U\dd m$ and $m\mapsto\int g\dd m$ are affine, the convexity of $f$ implies that $\mathsf{G}$ is convex with respect to convex combinations of probability measures. Moreover, coercivity of $U$ implies the coercivity of $\mathsf{G}$ whenever $f$ is bounded from below. By Proposition \ref{prop:analysis-G U-k-R-d} (with $k = 0$) and Proposition \ref{prop:cylindrical-omega-r-d},  
the flat derivative is given by
\begin{equation*}
    \frac{\delta\mathsf{G}}{\delta m}(m)(x)
    =
    U(x)
    +
    f'\left(
        \int_{\mathbb{R}^d} g(y)\dd m(y)
    \right)g(x),
    \label{eq:flat-derivative-example}
\end{equation*}
whenever $f$ is differentiable, for any $m \in \mathcal{P}_V(\mathbb{R}^d)$. Following the same computation as in the $\Omega$ compact case directly yields the inequality
\begin{equation} \label{ineq:pre-relative-smooth-r-d}
\left|
\int_{\mathbb{R}^d}
\left(
\frac{\delta\mathsf{G}}{\delta m}(\mu)(x)
-
\frac{\delta\mathsf{G}}{\delta m}(m)(x)
\right)
\dd(\mu-m)(x)
\right|
\leq
2\operatorname{Lip}(f')\|g\|_\infty^2
\mathsf{H}(m\vert\mu).
\end{equation}

\begin{example}(Entropic case.)  \label{example:entropic}
    Consider
$d_{\varphi}(m,\mu) = \mathsf{H}(m\vert\mu)$, the Bregman divergence associated with the entropy. In this example, we derive the inequality \eqref{hyp:Lip-delta-G} for any $\mu \in \bar{\mathcal{P}}_V(\Omega)$, but notice that the inequality is only required to hold for probability measure $\mu \in \bar{\mathcal{P}}_V(\Omega)$ satisfying \eqref{eq:mu-argmin-step}.

Suppose $\Omega \subset \R^d$ is compact and convex. Consider energy functionals with interactions as in \eqref{def:energy-functional-G-omega}. Then inequality \eqref{ineq:pre-relative-smooth} holds. 
Since $\Omega$ is bounded,
\[
\mathsf W_2(m,\mu)
\le
\operatorname{diam}(\Omega)
\mathsf{TV}(m,\mu).
\]
Moreover, Pinsker's inequality gives
\[
\mathsf{TV}(m,\mu)
\le
\sqrt{\frac12\mathsf H(m\vert \mu)}.
\]
Therefore, combining the two last inequality with \eqref{ineq:pre-relative-smooth} yields
\begin{equation*}
\left|
\int_{\Omega}
\left(
\frac{\delta\mathsf G}{\delta m}(\mu)
-
\frac{\delta\mathsf G}{\delta m}(m)
\right)
\dd(\mu-m)
\right|
\le
C
\mathsf H(m\vert \mu),
\end{equation*}
with $C = \operatorname{diam}(\Omega) \|D k\|_\infty /2 + 2 \mathrm{Lip}(f') \|g\|_\infty^2$,
showing that $\mathsf G$ satisfies the relative curvature assumption.

The case $\Omega=\mathbb{R}^d$ is more subtle. Consider an energy functional without interactions of the form \eqref{eq:example-G-coercive}. In this setting, the estimate
\[
    \mathsf{W}_2(m,\mu)
    \leq
    \operatorname{diam}(\Omega)
    \mathsf{TV}(m,\mu)
\]
is no longer available. For this reason we moved from the interaction mean-field functional and rather consider simple (to lighten the presentation) cylindrical forms. The conclusion follows by \eqref{ineq:pre-relative-smooth-r-d} and Pinsker inequality. 
\end{example}

\begin{example}(Fisher information case.)
    Consider \(d_{\varphi}(m,\mu)=\mathsf{I}(m\vert\mu)\), the Bregman divergence associated with the entropy. Unlike in the entropic case, the argument relies on the fact that \(\mu\in\bar{\mathcal{P}}_V(\Omega)\) satisfies \eqref{eq:mu-argmin-step}. We also assume that \(m\) admits a strictly positive density \(\eta\) such that \(\sqrt{\eta}\in H^1(\Omega)\). 
    
    Along the iterations of Algorithm \ref{alg:GCG-varphi}, each \(m_k\) is a convex combination of the previous iterates \(\mu_k\) and the initial measure \(m_0\). Since the measures \(\mu_k\) have strictly positive densities with square roots in \(H^1(\Omega)\), the same property is preserved under convex combinations. Hence, it is sufficient to impose this regularity assumption on the initial condition \(m_0\).

    Let $\Omega \subset \mathbb{R}^d$ be compact with $\mathcal{C}^{\alpha}$ boundary.
    Consider energy functionals with interactions of the form \eqref{def:energy-functional-G-omega}. 
    We need to show that a log-Sobolev and Talagrand inequalities hold to bound the right-hand side of \eqref{ineq:pre-relative-smooth} by the conditional Fisher information.
    
    To establish the desired inequality, we assume that the density $\rho$ of $\mu$ is bounded and the density \(\eta\) of \(m\) satisfies the following uniform Harnack inequality:
\begin{equation}\label{ineq:harnack}
\rho \in L^\infty(\Omega), \quad \frac{\sup_{x\in\Omega}\eta(x)}
     {\inf_{y\in\Omega}\eta(y)}
\leq C,
\end{equation}
for some constant \(C>0\) independent of \(m\).
We justify this assumptions at the end of the example. Let us already mention that under the condition that \(m\) is a convex combination of measures whose densities solve the Euler--Lagrange equations \eqref{eq:charac-flat-derivative-omega-compact}, with uniformly bounded potentials \(V\in L^\infty(\Omega)\).
This assumption is satisfied in practice along the algorithm: at each iteration, \(m_k\) is a convex combination of $(\mu_i)_{i \in \{1, \ldots, k\}}$ and \(m_0\). Each measure \(\mu_k\) is characterized by \eqref{eq:charac-flat-derivative-omega-compact}, with $V=\frac{\delta\mathsf G}{\delta m}(m_{k-1})$ where $\frac{\delta\mathsf G}{\delta m}(m) \in L^\infty(\Omega)$ for $m \in \mathcal{P}(\Omega)$ by assumption \ref{hyp:G}, while \(m_0\) is chosen so as to satisfy the Harnack inequality.
Let \(\nu\) denote the normalized Lebesgue measure on \(\Omega\), namely \(\mathrm{d}\nu(x)=\text{Vol}(\Omega)^{-1}\mathrm{d}x\). Since \(\Omega\) is bounded, connected and has a sufficiently regular boundary, the Neumann logarithmic Sobolev inequality holds: there exists a constant \(C>0\), depending only on \(\Omega\), such that
\[
    \mathsf{H}(\mu \vert \nu) = \int_{\Omega} \rho \ln \rho \dd \nu
    \leq
    2C \int_\Omega |\nabla \sqrt{\rho}|^2\,\mathrm{d}\nu = 2C \mathsf{I}(\mu \vert \nu),
\]
since $\sqrt{\rho} \in H^1(\Omega)$. 
Recall that \(\mathrm{d}m=\eta\,\mathrm{d}x\). By the Harnack inequality \eqref{ineq:harnack}, we have
\[
    \frac{
    \sup_\Omega \frac{\mathrm{d}m}{\mathrm{d}\nu}
    }{
    \inf_\Omega \frac{\mathrm{d}m}{\mathrm{d}\nu}
    }
    =
    \frac{\sup_\Omega \eta}{\inf_\Omega \eta}
    \leq K.
\]
By the Holley--Stroock perturbation principle, the logarithmic Sobolev inequality therefore transfers from \(\nu\) to \(m\), with a multiplicative factor bounded by \(K\). In particular,
\begin{equation}\label{ineq:LSI-m}
    \mathsf{H}(\mu \vert m) 
    \leq
    2KC \int_\Omega |\nabla \sqrt{\rho}|^2\,\mathrm{d}m = 2KC \mathsf{I}(\mu \vert m).
\end{equation}

Combining with the results of Gigli-Ledoux on Otto--Villani's theorem 
(point (iv) of Proposition 1 and Theorem 5.2 in  \cite{gigli2013log}), the logarithmic Sobolev inequality \eqref{ineq:LSI-m} implies the quadratic transportation inequality
\begin{equation*}
    \mathsf W_2^2(\mu,m)
    \leq
    2KC_\Omega\,\mathsf H(\mu\vert m),
\end{equation*}
Moreover, Pinsker's inequality gives
\[
    \mathsf{TV}(\mu,m)^2
    \leq
    \frac12\mathsf H(\mu\vert m).
\]
Combining these two last inequalities with \eqref{ineq:pre-relative-smooth} yields
\begin{align*}
\left|
\int_\Omega
\left(
\frac{\delta\mathsf G}{\delta m}(\mu)(x)
-
\frac{\delta\mathsf G}{\delta m}(m)(x)
\right)
\,\mathrm{d}(\mu-m)(x)
\right| \leq
\left(
2KC_\Omega\|Dk\|_\infty+\|g\|_\infty^2
\right)
\mathsf H(\mu\vert m).
\end{align*}
Finally, since \(\eta\) is bounded away from zero and \(\sqrt{\eta},\sqrt{\rho}\in H^1(\Omega)\), with \(\rho\in L^\infty(\Omega)\), we have \(\mu\ll m\) and can write
\[
    \mathrm{d}\mu=q\,\mathrm{d}m,
    \qquad q=\frac{\rho}{\eta}.
\]
Moreover, \(\sqrt q=\sqrt\rho/\sqrt\eta\in H^1(\Omega)\), so that the logarithmic Sobolev inequality can be applied 
\begin{align*}
    \mathsf H(\mu\vert m) =\int_\Omega q\log q\,\mathrm{d}m \leq
    2KC \int_\Omega
    |\nabla\sqrt q|^2\,\mathrm{d}m =\frac{KC}{2}\mathsf I(\mu\vert m).
\end{align*}
Consequently,
\begin{align*}
&\left|
\int_\Omega
\left(
\frac{\delta\mathsf G}{\delta m}(\mu)(x)
-
\frac{\delta\mathsf G}{\delta m}(m)(x)
\right)
\,\mathrm{d}(\mu-m)(x)
\right|\\
&\qquad\leq
\frac{KC}{2}
\left(
2KC\|Dk\|_\infty+\|g\|_\infty^2
\right)
\mathsf I(\mu\vert m).
\end{align*}
Since \(K\) and \(C\) are independent of \(m\), the constant in this estimate is also independent of \(m\).

We conclude this case by justifying the assumptions \eqref{ineq:harnack} on \(\eta\) and \(\rho\). We show that, for any probability measure \(m\in\mathcal P(\Omega)\), any minimizer \(\mu\) of \eqref{eq:mu-argmin-step}, with density \(\rho\), satisfies the Harnack inequality \eqref{ineq:harnack-rho} below, with a constant independent of \(m\). 
This implies in particular that $\rho$ is bounded. Once this is established, it follows directly that any convex combination of densities satisfying the same uniform Harnack inequality also satisfies a uniform Harnack inequality. In particular, this applies to the density \(\eta\).
By Proposition \ref{prop:minimization}, given a probability measure $m \in \mathcal{P}(\Omega)$, the probability measure $\dd \mu= \rho \dd x = u^2\dd x$ where $(\lambda,u)$ is the positive ground state of 
        \begin{equation*}\left\{
\begin{array}{rll}
    -4\Delta u + V_m u & \! \! = \lambda u, & x \in \interior (\Omega), \\ \partial_n u & \! \! = 0,
& x \in \partial\Omega.
\end{array}\right.
\end{equation*}
    with $V_m =\frac{\delta \mathsf{G}}{\delta m}(m)$ and
    $\| u \|_{L^2(\Omega)} =1$.
Let \(p(t,x,y)\) denote the heat kernel of the Neumann Laplacian on
\(\Omega\), for \(t\geq 0\) and \(x,y\in\Omega\).
By the Gaussian heat kernel estimates for operators with Neumann
boundary conditions and $\mathcal{C}^\alpha$ boundary \cite[Theorems 3.1 and 3.4]{bass1991some},
their exists \(c_1,c_2>0\) such that
\begin{equation}\label{estimate:p}
    c_1\leq p(t,x,y)\leq c_2,
    \qquad x,y\in\Omega.
\end{equation}
By the Feynman--Kac formula, we have
\begin{equation*}
    u(x)
    =
    e^{\lambda t}
    \mathbb{E}\left[
        e^{-\int_0^t V_m(X_s^x)\,\mathrm{d}s}
        u(X_t^x)
    \right],
\end{equation*}
where
\[
    X_t^x
    =
    x+ 2 B_t
    +\int_0^t n(X_s^x)\,\mathrm{d}L_s.
\]
Here, \((B_t)_{t\geq0}\) is a standard Brownian motion in
\(\mathbb{R}^d\), \(n\) denotes the inward unit normal vector
on the boundary \(\partial\Omega\), and \((L_t)_{t\geq0}\)
is the boundary local time of the reflected Brownian motion.
Since \(V_m\) is uniformly bounded by Assumption \ref{hyp:G},
we obtain
\begin{equation}\label{ineq:u-x}
    e^{(\lambda-C)t}
    \mathbb{E}\left[u(X_t^x)\right]
    \leq u(x)
    \leq
    e^{(\lambda+C)t}
    \mathbb{E}\left[u(X_t^x)\right].
\end{equation}
On the other hand, by the definition of the transition density
\(p\) of the reflected Brownian motion,
\[
    \mathbb{E}\left[u(X_t^x)\right]
    =
    \int_\Omega p(t,x,y)u(y)\,\mathrm{d}y.
\]
Since \(u\) is positive, the bounds in \eqref{estimate:p}
therefore imply that
\begin{equation*}
    c_1\int_\Omega u(y)\,\mathrm{d}y
    \leq
    \mathbb{E}\left[u(X_t^x)\right]
    \leq
    c_2\int_\Omega u(y)\,\mathrm{d}y.
\end{equation*}
Combining this estimate with \eqref{ineq:u-x}, we obtain
\begin{equation*}
    c_1 e^{(\lambda-C)t}
    \int_\Omega u(y)\,\mathrm{d}y
    \leq u(x)\leq
    c_2 e^{(\lambda+C)t}
    \int_\Omega u(y)\,\mathrm{d}y.
\end{equation*}
Recalling that \(\rho=u^2\) then
taking the infimum and the supremum over \(x\in\Omega\),
respectively, and dividing the resulting inequalities yields
\begin{equation} \label{ineq:harnack-rho}
    \frac{\sup_{x\in\Omega}\rho(x)}
         {\inf_{y\in\Omega}\rho(y)}
    \leq
    K
    \coloneqq
    \left(\frac{c_2}{c_1}\right)^2 e^{4Ct}.
\end{equation}

    Now let $\Omega = \mathbb{R}^d$. Consider energy functionals without interactions of the form \eqref{eq:example-G-coercive}.
    In addition, assume that $U, g \in \mathcal{C}^{2,\alpha}_{loc}(\mathbb{R}^d)$, so that
    \begin{equation*}
        \frac{\delta \mathsf{G}}{\delta m}(m) = U + f'\big(\int g \dd m\big)\, g \in \mathcal{C}^{2,\alpha}_{loc}(\mathbb{R}^d)
    \end{equation*}
    and that there exists $c>0$ such that, for all $m \in \mathcal{P}_V(\mathbb{R}^d)$,
    \begin{equation*}
        D^2 \frac{\delta \mathsf{G}}{\delta m}(m)
        = D^2 U + f''\!\left(\int g \dd m\right) \nabla g \otimes \nabla g
        + f'\!\left(\int g \dd m\right) D^2 g \succcurlyeq c I_d .
    \end{equation*}
    Fix $m \in \mathcal{P}_V(\mathbb{R}^d)$ and apply Lemma \ref{lem:Bakry-emery} with $V = \frac{\delta \mathsf{G}}{\delta m}(m)$.
    The minimizer $\mu$ of the semi-linearized problem is $\dd \mu = u^2\dd x$, where $u$ is the positive ground state
    associated with $V$. Hence there exists a potential $U_m$ such that 
    \begin{equation*}
        \dd \mu = e^{-U_m}\dd x, \qquad D^2 U_m \succcurlyeq c' I_d,
    \end{equation*}
    where $c'>0$ depends only on $c$. In particular $c'$ is uniform over $\mathcal{P}_V(\mathbb{R}^d)$.
    Since $\mu$ is $c'$-strongly log-concave, it satisfies the Bakry--{\'E}mery criterion necessary to apply the Otto--Villani theorems \cite[Theorem 1-2]{otto2000generalization} that is to say for every
    probability measure $m \ll \mu$,
    \begin{equation*}
        W_2^2(m,\mu) \leq \frac{2}{c'}\, \mathsf{H}(\mu \vert m) \leq \frac{1}{c'^2}\, \mathsf{I}(\mu \vert m).
    \end{equation*}
    Then combining this inequality together with \eqref{ineq:pre-relative-smooth-r-d} yields that 
\begin{equation*}
\left|
\int_{\mathbb{R}^d}
\left(
\frac{\delta\mathsf{G}}{\delta m}(\mu)(x)
-
\frac{\delta\mathsf{G}}{\delta m}(m)(x)
\right)
\dd(\mu-m)(x)
\right|
\leq C \mathsf{I}(\mu \vert m).
\end{equation*}
\end{example}

\begin{example}{$L^p$ norm case.}
    Let $p \geq 2$ and let $\mu, m \in \bar{\mathcal{P}}_V(\Omega)$
    be two probability measures with strictly positive densities
    $\rho$ and $\eta$, respectively. Consider
    $\varphi_p(\mu)=\mathsf{J}_p(\mu)$ and denote by
    \begin{equation*}
        D_p(\mu,m)
        =
        \frac{1}{p} \int_\Omega
        \left(
             \rho^p-\eta^p-p\eta^{p-1}(\rho-\eta)
        \right)\dd x,
    \end{equation*}
    the associated Bregman divergence. 
    When $p=2$, the Bregman divergence is simply given by
    \begin{equation*}
        D_2(\mu,m)
        =
        \frac{1}{2} \int_\Omega |\rho(x)-\eta(x)|^2\dd x.
    \end{equation*}

    Let $\Omega\subset\mathbb{R}^d$ be a convex and compact set. Consider
    energy functionals with interactions of the form
    \eqref{def:energy-functional-G-omega}.
    We first show that $\rho$ is uniformly lower bounded 
    on $\Omega$. Let
    \begin{equation*}
        M = \sup_{x \in \Omega} \frac{\delta G}{\delta m}(m)(x).
    \end{equation*}
    We assume that 
    \begin{equation*}
        \int_{\Omega} \left(M - \frac{\delta G}{\delta m}(m)(x) \right)_+^{\frac{1}{p-1}} \dd x \leq 1 - \varepsilon, \quad \varepsilon >0.
    \end{equation*}
    By the first order condition of \eqref{eq:mu-argmin-step} established in Remark \ref{remark:FOC-P-delta}, the density $\rho$ satisfies
    \begin{equation*}
        \rho(x) = \left(\mathrm{const} - \frac{\delta G}{\delta m}(m)(x) \right)_+^{\frac{1}{p-1}}, \quad \dd x \text{ almost everywhere}.
    \end{equation*}
    Integrating both sides and using that $\int_{\Omega} \rho \dd x = 1$ we have
    \begin{equation*}
        \int_{\Omega} \left(\mathrm{const} - \frac{\delta G}{\delta m}(m)(x) \right)_+^{\frac{1}{p-1}} \dd x = 1. 
    \end{equation*}
    Since the application $[M, +\infty) \ni s \to \int_{\Omega} \left(s - \frac{\delta G}{\delta m}(m)(x) \right)_+^{\frac{1}{p-1}} \dd x$ is strictly increasing, there exists a constant $c >0$ such that 
    \begin{equation} \label{eq:rho-strict-positive}
        \rho(x) = \left(\mathrm{const} - \frac{\delta G}{\delta m}(m)(x) \right)_+^{\frac{1}{p-1}} \geq c, \quad \dd x \text{ almost everywhere}.
    \end{equation}

    Once this lower bound is established, we turn to the estimates of the total variation and the Wasserstein distance and show that both can be controlled by $D_p(m,\mu)$. We first consider the case $p=2$. By the Cauchy--Schwarz inequality,
    \begin{align} \nonumber
        \mathsf{TV}(\mu,m)^2
        &= \left(\int_\Omega|\rho-\eta|\dd x\right)^2\\
        &\leq \text{Vol}(\Omega)
        \int_\Omega|\rho-\eta|^2\dd x = 2 \text{Vol}(\Omega)  D_2(\mu,m). \label{ineq:tv-lp}
    \end{align}
    To obtain a similar estimate for $W_2$, let
    $\phi\in H^1(\Omega)$ be the zero-mean solution of
    \begin{equation*}
        \begin{cases}
            -\Delta\phi=\eta - \rho,
            & x \in \Omega,\\
            \partial_n\phi=0,
            & x \in \partial\Omega,\\
            \displaystyle\int_\Omega\phi\dd x=0,
        \end{cases}
    \end{equation*}
    which exists and is unique by Lax-Milgram's theorem since $\eta,\rho \in H^1(\Omega)$.
    By the Poincaré inequality,
    \begin{equation*}
        \int_\Omega|\nabla\phi|^2\dd x
        \leq C^2\int_\Omega|\rho-\eta|^2\dd x,
    \end{equation*}
    where $C>0$ denotes the Poincaré constant of $\Omega$.
    We now consider the interpolation
    \begin{equation*}
        \nu(t,x)=(1-t^2)\eta(x)+t^2\rho(x),
    \end{equation*}
    together with the flux $j(t,x)=-2t\nabla\phi(x)$ for any $(t,x) \in [0,1] \times \Omega$. It satisfies the
    continuity equation
    \begin{equation*}\left\{
        \begin{array}{rll}
        \partial_t\nu +\operatorname{div}(j) &=0, &  (t,x) \in  (0,1) \times \Omega, \\
        j \cdot n & =0,
        & (t,x) \in (0,1) \times \partial\Omega.
        \end{array} \right.
    \end{equation*}
    Moreover, since $\rho\geq c$ by \eqref{eq:rho-strict-positive}, we have
    $\nu(t)\geq t^2c$ for $t>0$. The Benamou--Brenier formula
    therefore yields
    \begin{align*}
        W_2^2(\mu,m)
        &\leq\int_0^1\int_\Omega
        \frac{|j|^2}{\nu}\dd x\dd t\\
        &\leq \frac{4}{c}
        \int_\Omega|\nabla\phi|^2\dd x\\
        &\leq \frac{4C^2}{c}
        \int_\Omega|\rho-\eta|^2\dd x.
    \end{align*}
    Consequently, there exists a positive constant $C>0$ such that 
    \begin{equation} \label{ineq:W-2-lp}
        W_2^2(\mu,m)
        \leq C D_2(\mu,m).
    \end{equation}
    Combining \eqref{ineq:pre-relative-smooth} with the two estimates \eqref{ineq:tv-lp}-\eqref{ineq:W-2-lp} 
    we obtain
    \begin{equation*}
        \left|\int_\Omega
        \left(
            \frac{\delta\mathsf G}{\delta m}(\mu)
            -\frac{\delta\mathsf G}{\delta m}(m)
        \right)\dd(\mu-m)\right|\leq C D_2(\mu,m),
    \end{equation*}
    for some constant $C>0$.
    There exists a constant $c>0$ depending on $p\geq 2$ such that for any scalar $a,b \in \mathbb{R}$
    \begin{equation*}
        b^p - a^p - p |a|^{p-2} a (b-a) \geq c |b-a|^p.
    \end{equation*}
    Using this inequality for $b = \rho(x)$ and $a = \eta(x)$ for $x \in \Omega$ and integrating both sides  yields 
    \begin{equation*}
        \|\eta - \rho\|_{L^p}^p \leq D_p(m,\mu).
    \end{equation*}
    Next by $L^p$ embedding, we have
    \begin{align} \nonumber
        D_2(\mu,m) = \int_\Omega |\rho(x)-\eta(x)|^2\dd x & \leq C \int_\Omega |\rho(x)-\eta(x)|^p \dd x \\
        & \leq  C D_p(\mu,m).  \label{ineq:D-2-D-p}
    \end{align}
    Finally, combining the last inequalities we obtain  the desired inequality
    \begin{equation*}
        \left|\int_\Omega
        \left(
            \frac{\delta\mathsf G}{\delta m}(\mu)
            -\frac{\delta\mathsf G}{\delta m}(m)
        \right)\dd(\mu-m)\right|\leq C D_p(\mu,m).
    \end{equation*}

    We now consider the case \(\Omega=\mathbb{R}^d\), and restrict our attention to energy functionals without interaction terms, of the form \eqref{eq:example-G-coercive}. We first show that the density \(\rho_m\) of the measure \(\mu\) defined by \eqref{def:mu-argmin} has compact support, uniformly with respect to \(m\).
The first-order optimality condition (see Remark \ref{remark:FOC-P-delta}) yields
\[
\rho_m(x)=\left(\mathrm{const}-\frac{\delta G}{\delta m}(m)(x)\right)_+^{\frac{1}{p-1}},
\qquad
\int_{\mathbb{R}^d}\rho_m \mathrm{d}x=1.
\]
A priori the term $\mathrm{const}$ might depend on $m$. We denote $\lambda_m = \mathrm{const}$ to highlight this dependance. 
We assume that there exist a ball \(B_R\subset\mathbb R^d\) and a constant \(A\in\mathbb R\) such that
\[
\frac{\delta G}{\delta m}(m)(x)\leq A,
\qquad \text{for a.e. }x\in B_R,\quad
\forall m\in\mathcal P(\mathbb R^d).
\]
This is trivially satisfied if 
$U$ and $g$ in \eqref{eq:example-G-coercive} are continuous for example. 
Using the mass constraint and the first-order optimality condition, we obtain
\[
1=\int_{\mathbb R^d}\rho_m\,\mathrm{d}x
\geq |B_R|(\lambda_m-A)_+^{\frac{1}{p-1}},
\]
which yields the uniform bound
\[
\lambda_m\leq \Lambda:=A+|B_R|^{-(p-1)}.
\]
Consequently,
\[
\rho_m(x)\leq \bigl(\Lambda+C-V(x)\bigr)_+^{\frac{1}{p-1}}.
\]
Since \(V\) is coercive, the right-hand side vanishes outside a compact set. Hence there exists a compact set \(K\subset\mathbb R^d\), independent of \(m\), such that \(\operatorname{supp}(\rho_m)\subseteq K\).
Consequently, provided that the initial measure \(m_0\) is supported in \(K\), all the iterates \(m_k\) of Algorithm \ref{alg:GCG-varphi} are also supported in \(K\). Indeed, each \(m_k\) is a convex combination of \(m_0\) and the measures \(\mu_i\), for \(i=1,\ldots,k\), whose densities are supported in \(K\).
We may thus restrict our analysis to measures supported in \(K\). By the \(L^p\)-embedding on the bounded set \(K\), together with \eqref{ineq:D-2-D-p}, we obtain
\[
\mathsf{TV}(\mu,m)^2
\leq \|\rho-\eta\|_{L^1(K)}^2
\leq C D_2(\mu,m)
\leq C D_p(\mu,m),
\]
for some constant \(C>0\). Combining this estimate with \eqref{ineq:pre-relative-smooth-r-d}, we conclude that
\[
\left|\int_{\mathbb{R}^d}
\left(
\frac{\delta\mathsf G}{\delta m}(\mu)
-\frac{\delta\mathsf G}{\delta m}(m)
\right) \mathrm{d}(\mu-m)\right|
\leq C D_p(\mu,m).
\]
\end{example}

\section{Extensions and gradient flows} \label{sec:extensions-gradient-flows}

In this section, we explore several possible extensions and further developments of the framework underlying Algorithm \ref{alg:GCG-varphi}. We first consider the $2$-Wasserstein distance, in Subsection \ref{subsec:non-diff}, as an alternative regularization mappings and show the link with variational mean-field games. In Subsection \ref{sec:multi-measure}, we extend the conditional gradient method to a multi-measure setting. We then introduce, in Subsection \ref{sec:sto-alg}, a stochastic variant of Algorithm \ref{alg:GCG-varphi}. Finally, we investigate the continuous-time perspective by discussing the gradient flows arising in the vanishing-stepsize limit of Algorithm \ref{alg:GCG-varphi}.

The purpose of this section is primarily exploratory. Rather than providing a fully rigorous treatment of each extension, we aim to outline potential directions for further investigation and highlight some of the open questions they raise.

\subsection{Regularization by non-differentiable distances}
\label{subsec:non-diff}

The semi-linearization step in the first step of Algorithm \ref{alg:GCG-varphi} does not require the regularization mapping to be flat differentiable. Flat differentiability is only needed to establish the first-order optimality condition \eqref{eq:charac-min-flat}. This distinction is particularly relevant in the case of Fisher information and also applies to the $2$-Wasserstein distance and the Stein divergence. However, as the Fisher information example illustrates, each of these settings requires a dedicated analysis. In what follows, we present informal results and discuss the main considerations arising in the latter two cases.

\paragraph{$2$-Waserstein distance regularization and mean-field games}
Let $\nu \in \mathcal{P}_2(\Omega)$ be a target distribution. We consider the squared \(2\)-Wasserstein distance as a regularization functional, namely
\begin{equation*}
\varphi(m) = W_2^2(m,\nu). 
\end{equation*}
Consider the regularized optimal transport problem
\begin{equation*}
    \inf_{m \in \mathcal{P}(\Omega)} \mathsf{F}(m) \coloneqq \left\{ \mathsf{G}(m) + W_2^2(m,\nu)\right\}.
\end{equation*}
At each iteration of Algorithm \ref{alg:GCG-varphi}, the semi-linearized problem takes the form
\begin{equation*}
\inf_{\mu\in\mathcal{P}(\Omega)}
\left\{
\int_{\Omega}\frac{\delta \mathsf{G}}{\delta m}(m)(x)\,\dd\mu(x)
+W_2^2(\mu,\nu)
\right\}.
\end{equation*}
Using the Benamou--Brenier formulation of optimal transport \cite{benamou2000computational}, this problem can equivalently be formulated as
\begin{equation} \label{def:pb-W_2}
\inf_{(\rho,\alpha)}
\left\{
\int_{\Omega}\frac{\delta \mathsf{G}}{\delta m}(m)(x)\,\dd\rho(1,x)
+
\int_0^1\int_{\Omega}|\alpha(t,x)|^2\,\dd\rho(t,x)\,\dd t
\right\},
\end{equation}
where the admissible pairs \((\rho,\alpha)\) satisfy the continuity equation
\begin{equation*}
\partial_t\rho+\operatorname{div}(\rho\alpha)=0,
\qquad
\rho(0)=\nu.
\end{equation*}
Here, \((\rho(t))_{t \in[0,T]}\) describes the evolution of the distribution along the transport trajectory, while \((\alpha(t))_{t \in[0,T]}\) represents the associated velocity field.

Problem \eqref{def:pb-W_2} can be interpreted as a first-order mean-field control problem, or equivalently as a variational mean-field game with a linear terminal cost. In particular, the terminal cost is given by the first variation of \(\mathsf{G}\) at the current iterate \(m\). This connection is particularly interesting from a numerical perspective. Indeed, second-order regularizations of the continuity equation, obtained by adding a diffusion term, lead to second order mean-field game systems. Such systems can be approached efficiently through the Hopf--Cole transform, which converts the associated viscous Hamilton--Jacobi equation into a linear equation under suitable assumptions. Efficient schemes, also relying on conditional gradient methods has been proposed in \cite{lavigne2023generalized}.

\subsection{The multi measure case} \label{sec:multi-measure}
Motivated by the training of multilayer neural networks, which we discuss in the numerical Section \ref{sec:neural-net}, we conclude this section by introducing a natural extension of Problem \eqref{pb:mean-field}. Let $L>0$ and $(d_i \geq 1)_{i \in \{1,\ldots,L\}}$ a sequence of dimensions. Let $(\Omega^i)_{i \in \{1,\ldots, L\}}$ a sequence of spaces, $\Omega^i \subseteq \mathbb{R}^{d_i}$. The mapping 
$\mathsf{G}$ is now defined on the extended product space $\prod_{i = 1}^{L} \mathcal{P}(\Omega^i)$ and valued in 
$\mathbb{R} \cup \{+\infty\}$. 
Consider the optimization problem
\begin{equation*}
\inf_{m = (m^1,\ldots,m^L) \in \prod_{i = 1}^{L} \mathcal{P}(\Omega^i)}
\left\{
\mathsf{G}(m)
+
\sum_{i = 1}^{L} \varphi(m^i)
\right\}.
\end{equation*}
To solve this problem, we propose a straightforward extension of Algorithm \ref{alg:GCG-varphi} to the multi-measure setting. The key idea is to perform a first-order semilinearization with respect to each component measure. As in the classical conditional gradient method, each iteration requires solving a linearized problem corresponding to the maximization of the exploitability (compare the update step \eqref{seq:muk-algo} with the definition \eqref{def:sigma-m} of the exploitability in the single measure case). In the present framework, the exploitability is defined by
\begin{align} \nonumber
& \sigma(m) = \\ & \sup_{\mu \in \Pi_{i = 1}^L \mathcal{P}(\Omega^i)} \Bigg\{\sum_{i = 1}^L \int_{\Omega^i} \frac{\delta \mathsf G}{\delta m^i}
(m^1,\ldots,m^L)(\omega_i) \dd (m^i - \mu^i)(\omega_i)
+ \varphi(m^i) - \varphi(\mu^i)\Bigg\}. \label{eq:exploitabilité-multi-measure}
\end{align}

\begin{remark}
The maximization problem \eqref{eq:exploitabilité-multi-measure} is completely decoupled. More precisely, any optimizer $\mu=(m^1,\ldots,\mu^L)$ can be obtained by solving, independently for each $i\in \{1,\ldots,L\}$,
\begin{equation*}
\mu^i
=
\argmin_{\mu\in\mathcal P(\Omega^i)}
\left\{
\int_{\Omega^i}
\frac{\delta \mathsf G}{\delta m^i}
(m^1,\ldots,m^L)(\omega_i)
 \mathrm d\mu(\omega_i)
+
\varphi(\mu)
\right\}.
\end{equation*}
\end{remark}

This observation naturally leads to the following block conditional gradient algorithm.

\begin{algorithm}[H]
\caption{Conditional Gradient for Multi-Measure Optimization}
\label{alg:BCG-L2}
\begin{algorithmic}[1]
\Require Initial measures
$(m_0^1,\ldots,m_0^L)\in
\Pi_{i = 1}^L \mathcal{P}(\Omega^i)$.
\For{$k=0,1,2,\ldots$}

\State Compute for each $i \in \{1,\ldots,L\}$,
\begin{equation*}
\mu_k^i
=
\argmin_{\mu\in\mathcal P(\Omega^i)}
\left\{
\int_{\Omega^i}
\frac{\delta \mathsf G}{\delta m^i}
(m_k^1,\ldots,m_k^L)(\omega_i)
d\mu(\omega_i)
+
\varphi(\mu)
\right\}.
\end{equation*}
\State Choose step size $\theta_k \in [0,1]$ (e.g., line search or predefined)
    \State Update :
    \begin{equation*}
        m^i_{k+1} = \theta_k \mu^i_k + (1 - \theta_k )m^i_k.
    \end{equation*}
\EndFor
\end{algorithmic}
\end{algorithm}

The analysis of this algorithm closely parallels that of the single-measure case. The following remark outlines the modifications to the main assumptions required to establish a convergence result analogous to Theorem \ref{thm:convergence-convex}.

\begin{remark}(On the assumptions for the multi-measure case.) \label{rem:multi-measure-case}
The mappings $\mathsf{F}$ and $\mathsf{G}$ are now defined on $\prod_{i = 1}^{L} \mathcal{P}(\Omega^i)$.

When each $\Omega^i \subset \mathbb{R}^{d_i}$ is compact, $i \in \{1,\ldots,L\}$ with smooth boundary, we assume that $\mathsf{G}$ is flat differentiable coordinate by coordinate and
    \begin{equation*}
        \frac{\delta \mathsf{G}}{\delta m^i}(m) \in L^\infty(\Omega^i) \quad \text{for all}\; i \in \{1,\ldots,L\}.
    \end{equation*}
    In addition, $\mathsf{G}$ has finite curvature over $\mathcal{P}(\Omega)$, that is, there exists a constant $C > 0$ such that
    \begin{equation} \label{eq:finite-curvature-multi-measure}
        \frac{2}{\theta^2} \left( \mathsf{G}(m^{\theta}) - \mathsf{G}(m) - \sum_{i = 1}^L \int_{\Omega^i} \frac{\delta \mathsf{G}}{\delta m^i}(m)(x) \mathrm{d}(m^{i,\theta} - m^i)(x) \right) \leq C,
    \end{equation}
    for all $m, \mu \in \prod_{i = 1}^{L} \mathcal{P}(\Omega^i)$ and all $\theta \in (0,1)$, where 
    \begin{equation*}
(m^{i,\theta} = (1-\theta)m^i + \theta \mu^i)_{i \in \{1,\ldots,L\}}.
    \end{equation*}

    When $\Omega = \mathbb{R}^d$, we assume the existence of a family of coercive functions $V^i \colon \mathbb{R}^{d_i} \to \mathbb{R}$ for $i \in \{1,\ldots,L\}$, such that for some constant $C>0$ independent of $m$,
    \begin{align*}
        \mathsf{G}(m) &\geq \sum_{i = 1}^L \int_{\mathbb{R}^{d_i}} V^i(x) \mathrm{d}m(x) - C, \\
        \frac{\delta \mathsf{G}}{\delta m^i}(m)(x) &\geq V^i(x) - C, \quad \text{for a.e. } x \in \mathbb{R}^d,
    \end{align*}
    for each $i \in \{1,\ldots,L\}$.
    We assume that $\mathsf{G}$ is flat differentiable on $ \Pi_{i = 1}^L \mathcal{P}_{V^i}(\mathbb{R}^{d_i})$
    \begin{equation*}
        \frac{\delta \mathsf{G}}{\delta m^i}(m) \in L^1_{\mu^i}(\mathbb{R}^{d_i}), \quad \text{for all} \; m, \mu \in \mathcal{P}_{V^i}(\mathbb{R}^{d_i}),
    \end{equation*}
    and satisfies the finite curvature condition \eqref{eq:finite-curvature-multi-measure} on $ \Pi_{i = 1}^L \mathcal{P}_{V^i}(\mathbb{R}^{d_i})$.
\end{remark}

\subsection{Stochastic conditional gradient}
\label{sec:sto-alg}

Motivated by generative problems, we introduce a stochastic variant of the conditional gradient method, following \cite{bonnans2023large}. In practice, the averaging step is implemented using empirical measures. However, when the supports of the successive empirical measures are disjoint, the support of the iterates may grow with the number of iterations, potentially leading to memory saturation.

To overcome this issue, we introduce a resampling procedure, which provides a particle-based interpretation of the averaging step. More precisely, we interpret the stepsize $\theta_k \in [0,1]$ as the expected proportion of particles to be replaced at iteration $k \in \mathbb{N}^*$. Given an empirical measure
\[
m_k = \frac{1}{N}\sum_{i=1}^N \delta_{X_k^i},
\]
and the solution $\mu_k$ of the linearized subproblem, we sample independently, for each particle $i$, a Bernoulli random variable $B_k^i$ with parameter $\theta_k$. We then define
\[
X_{k+1}^i =
\begin{cases}
Y_k^i, & \text{if } B_k^i=1,\\
X_k^i, & \text{if } B_k^i=0,
\end{cases}
\qquad Y_k^i \sim \mu_k,
\]
where the samples $(Y_k^i)_{i=1}^N$ are drawn independently from $\mu_k$. The resulting empirical measure is
\[
m_{k+1} = \frac{1}{N}\sum_{i=1}^N \delta_{X_{k+1}^i}.
\]
Conditionally on $m_k$ and $\mu_k$, this construction satisfies
\[
\mathbb{E}[m_{k+1}\mid m_k,\mu_k]
= (1-\theta_k)m_k+\theta_k\mu_k.
\]
Thus, the resampling procedure preserves the conditional expectation of the classical conditional gradient update, while keeping the number of particles fixed throughout the iterations. In particular, $\theta_k$ can be interpreted as the expected fraction of particles replaced by new samples from the linearized minimizer $\mu_k$ at each iteration.

\begin{algorithm}[H]
\caption{Stochastic Conditional Gradient with Resampling}
\label{alg:GCG-varphi-sto}
\begin{algorithmic}[1]
\Require $m_0 = \frac{1}{N}\sum_{i=1}^N\delta_{X_0^i}\in\bar{\mathcal P}_V(\Omega)$.
\For{$k=0,1,2,\dots$}
    \State Solve the linearized subproblem:
    \[
    \mu_k\in\argmin_{\mu\in\mathcal P(\Omega)}
    \left\{
    \int_\Omega \frac{\delta\mathsf G}{\delta m}(m_k)(x)\,\dd\mu(x)
    +\varphi(\mu)
    \right\}.
    \]
    \State Choose a stepsize $\theta_k\in[0,1]$.
    \For{$i=1,\dots,N$}
        \State Sample $B_k^i\sim\mathrm{Bernoulli}(\theta_k)$.
        \If{$B_k^i=1$}
            \State Sample $X_{k+1}^i\sim\mu_k$.
        \Else
            \State Set $X_{k+1}^i=X_k^i$.
        \EndIf
    \EndFor
    \State Set $m_{k+1}=\frac{1}{N}\sum_{i=1}^N\delta_{X_{k+1}^i}$.
\EndFor
\end{algorithmic}
\end{algorithm}
Although the resampling procedure preserves the conditional expectation of the classical conditional gradient update, the convergence of the resulting stochastic algorithm remains to be rigorously established, taking into account the additional variance introduced by the resampling mechanism.

\subsection{Gradient flows}
\label{sec:entropic}

This section is dedicated to the presentation of the link between our numerical method and its continuous-time limit when the step size \((\theta_k)_{k\in\mathbb N}\) tends to \(0\). This section is mostly a discussion section and presents formal results. To lighten the presentation, we assume that \(\Omega=\mathbb R^d\).

We consider the regime \(\theta_k=\tau>0\), with \(\tau\to0\). Recalling the update rule of Algorithm \ref{alg:GCG-varphi}, we have
\[
\frac{m_{k+1}-m_k}{\tau}=\mu_k-m_k,
\]
where \(\mu_k\) is the solution of the linearized subproblem
\[
\mu_k=\argmin_{\mu\in\mathcal P(\mathbb R^d)}
\left\{
\int_{\mathbb R^d}
\frac{\delta\mathsf G}{\delta m}(m_k)(x)\,\mathrm d\mu(x)
+\varphi(\mu)
\right\}.
\]
Passing formally to the continuous-time limit, we obtain the evolution equation
\begin{equation*}
\left\{
\begin{array}{rll}
\partial_t m&=\mu-m,
&(t,x)\in(0,+\infty)\times\mathbb R^d,\\
m(0,x)&=m_0(x),
&x\in\mathbb R^d,
\end{array}
\right.
\end{equation*}
where, at each time \(t\), the measure \(\mu(t,\cdot)\) is defined as the solution of
\begin{equation*}
\mu(t,\cdot)=
\argmin_{\nu\in\mathcal P(\mathbb R^d)}
\left\{
\int_{\mathbb R^d}
\frac{\delta\mathsf G}{\delta m}(m(t,\cdot))(x)\,\mathrm d\nu(x)
+\varphi(\nu)
\right\}.
\end{equation*}
Then the form of $\mu$ is given by the first order conditions of Problem \eqref{pb:semi-linearized} istablished in Remark \ref{remark:FOC-P-delta} with $m(\cdot)$ replaced by $m(t,\cdot)$:

\begin{itemize}
    \item  When $\varphi$ is the entropy $\varepsilon \mathsf{H}$, 
    \begin{equation*}
        \mu(t,x)=Z_t^{-1}
        \exp\left(
        -\frac{1}{\varepsilon}
        \frac{\delta\mathsf G}{\delta m}(m(t,\cdot))(x)
        \right), 
    \end{equation*}
    for almost every $x\in\mathbb{R}^d$ with $Z_t$ a normalizing constant. 
    \item  When $\varphi$ is the Fisher information $\varepsilon \mathsf{I}$, we have that $\dd \mu(t) = \rho_t \dd x$ where $(\lambda_t,\rho_t)$ is the solution to
    \begin{equation*}
            -4\frac{\Delta \sqrt{\rho_t}}{\sqrt{\rho_t}}
            + \frac{\delta G}{\delta m}(m(t)) = \lambda_t, \quad x\in\mathbb{R}^d.
    \end{equation*}
    \item When $\varphi$ is the $L^p$ regularization, we the measure we have $\dd \mu(t) = \rho_t \dd x$ where $\rho_t$ is the solution to 
    \begin{equation*}
        \rho_t(x) = \left(\mathrm{const} - \frac{\delta G}{\delta m}(m(t))(x) \right)_+^{\frac{1}{p-1}},
    \end{equation*}
    for almost every $x\in\mathbb{R}^d$.
\end{itemize}

\paragraph{Mean-field Schr{\"o}dinger gradient flow}
Let us finally discuss another possible semi-linearization strategy, which is closely related to the mean-field Schrödinger dynamics studied in \cite{claisse2026mean}. In our approach, we linearize the energy functional \(\mathsf G\) while keeping the regularization term \(\varphi\) unchanged at each iteration. An alternative consists in keeping the energy functional \(\mathsf G\) intact and instead semi-linearize the entropy at each step. This leads to the following scheme:

\begin{algorithm}[H]
\caption{Conditional Gradient: Linearizing the Entropy}
\label{alg:GCG-entropic}
\begin{algorithmic}[1]
\Require \(m_0\in\mathcal P(\Omega)\).
\For{\(k=0,1,2,\dots\)}
    \State Solve the regularized subproblem:
    \[
    \mu_k=\argmin_{\mu\in\mathcal P(\Omega)}
    \left\{\mathsf G(\mu)+\varepsilon\mathsf H(\mu\vert m_k)\right\}.
    \]
    \State Choose a step size \(\theta_k\in[0,1]\).
    \State Update:
    \[
    m_{k+1}=m_k+\theta_k(\mu_k-m_k).
    \]
\EndFor
\end{algorithmic}
\end{algorithm}

We emphasize that this scheme differs from the entropic mirror descent approaches considered in \cite{aubin2022mirror,ren2022entropic}, where the energy functional is replaced by its first-order (linear) approximation in the minimization step.
This scheme can be viewed as a generalization of the procedure studied in \cite{claisse2026mean}, allowing for adaptive step sizes. In that work, the authors consider a Fisher-information-regularized energy functional associated with a neural network loss, of the form
\begin{equation*}
\mathsf G(m)=\mathsf L(m)+\frac{\sigma^2}{4}\mathsf I(m),
\qquad
\mathsf L(m)\coloneqq
\int_{\mathcal X\times\mathcal Y}
\ell\big(\Phi_m(x),y\big)\,\mathrm d\nu(x,y)
+\int_\Omega U\,\mathrm dm,
\end{equation*}
where \(\mathsf L\) is the loss functional associated with a one-layer (and hence convex) neural network, as introduced in Appendix \ref{appendix:derivative-nn}. Here, \(\nu\) denotes the data distribution, \(\sigma>0\), and \(U\) is a coercive and lower-bounded function.

In particular, when \(\theta_k=1\) for all \(k\in\mathbb N^*\), the update reduces to \(m_{k+1}=\mu_k\), and the scheme coincides with the one studied in \cite{claisse2026mean}:
\begin{equation*}
m_{k+1}=
\argmin_{\mu\in\mathcal P(\Omega)}
\left\{
\mathsf G(\mu)+\varepsilon\mathsf H(\mu\vert m_k)
\right\}.
\end{equation*}
The authors show that, in the limit \(\varepsilon\to0\), this iterative scheme converges to a solution of the evolution equation
\[
\partial_t\ln(m)=-\frac{\delta\mathsf G}{\delta m}(m),
\qquad m(0)=m_0.
\]
In particular, when \(\mathsf G=\mathsf L+\frac{\sigma^2}{4}\mathsf I\), the resulting evolution is related to the mean-field Schrödinger equation studied in \cite{claisse2026mean}. Indeed, introducing the logarithmic transformation \(u=-\ln(m)\), the evolution equation can be rewritten as
\[
\partial_t u+\frac{\sigma^2}{4}
\left(2\Delta u-|\nabla u|^2\right)
=\frac{\delta\mathsf L}{\delta m}(m),
\qquad u(0)=-\ln(m_0),
\]
with \(m =e^{-u}\).

Finally, it is natural to ask whether our theoretical convergence results can also be applied to Algorithm \ref{alg:GCG-entropic}. In the convex setting, this appears to be possible by reversing the roles of the energy and the regularization functional in our analysis: namely, we regard the entropy as the functional being linearized, while keeping \(\mathsf G\) unchanged in the minimization step. Under the appropriate assumptions, our convergence result in the convex case, Theorem \ref{thm:convergence-convex}, should therefore extend to this setting.
However, this argument does not directly extend to non-convex neural network losses. In that case, the minimization problem defining \(\mu_k\) may have multiple solutions, so the minimizer is no longer necessarily unique. This prevents us from directly applying the convergence argument developed for the non-convex setting.

\section{Numerical experiments} \label{sec:num}

This section is devoted to the numerical implementation of the proposed method and the presentation of empirical results. Throughout this section, the regularization term is assumed to be entropic
\begin{equation*}
    \varphi(m) = \varepsilon \mathsf{H}(m), \quad \varepsilon >0.
\end{equation*}

The section is divided into two parts. Subsection \ref{subsec:num-MMD} focuses on the minimization of the MMD to fit a target density. We investigate two examples. The first is a one-dimensional academic example designed to illustrate the main convergence results established in this article. The second is a two-dimensional generative example. Using a particle-based discretization of the algorithm, we demonstrate the performance of the proposed method on generative tasks.

Subsection \ref{sec:neural-net} focuses on the training of mean-field neural networks with one hidden layer (convex setting) or two hidden layers (non-convex setting). We first consider a toy fitting problem in which the probability measure space is discretized using either fixed-support empirical measures or Gaussian mixtures with fixed means and variances. Both approaches are successfully implemented, and the convergence of the primal gap and exploitability is investigated.
Finally, building on the mean-field neural network framework, we investigate the MNIST classification problem. The probability measure space is discretized using a particle-based approximation, with the particle dynamics simulated via the Unadjusted Langevin Algorithm. This experiment illustrates the applicability of the proposed approach to a large-scale learning task.

All experiments were conducted on a Mac equipped with an Apple M1 Pro chip, featuring $16$ GB of unified memory and running macOS $15.5$. The codes are available at
\href{https://pierrelavigne21.github.io/pierre_lavigne.github.io/research/}{our webpage}.

\subsection{Regularized maximum mean discrepancy}
\label{subsec:num-MMD}

We start with the minimization of the maximum mean discrepancy, given a target probability measure \(\nu\in\mathcal P(\Omega)\). The later is chosen to be asymmetric and bimodal, as illustrated in Figure \ref{fig:MMD}.

\subsubsection{Density approximation}
We consider \(\Omega=[-3,3]\) and the objective functional
$$
\mathsf F(m)=\frac12\int_{\Omega\times\Omega}k(x,y)\mathrm d(m-\nu)(x)\mathrm d(m-\nu)(y)+\varepsilon\mathsf H(m).
$$
The Gaussian kernel is used,
$$
k(x,y)=\exp\left(-\frac{|x-y|^2}{2\sigma^2}\right),
$$
with \(\sigma=0.5\). The resulting problem falls within the setting of Section \ref{sec:relative-strong-Lip}.
Hence, following Theorem \ref{thm:main-conv-exp},  we therefore expect a sublinear convergence rate for Algorithm \ref{alg:GCG-varphi} with the predefined step-size rule, and a linear convergence rate when using the line-search strategies. Furthermore,  
Lemma \ref{lemma:varepsilon-leq-sigma} and Lemma \ref{lemma:sigma-leq-varepsilon} yields the existence of a universal constant $C>0$ such that for every $k \in \mathbb{N}$,
\begin{equation*}
\frac{1}{C} \sigma_k \leq  \varepsilon_k \leq \sigma_k,
\end{equation*}
meaning that the exploitability controls the primal error. For this reason, we only show the exploitability in th following. 

\begin{figure}[ht]
    \centering
    \includegraphics[width=0.9\linewidth]{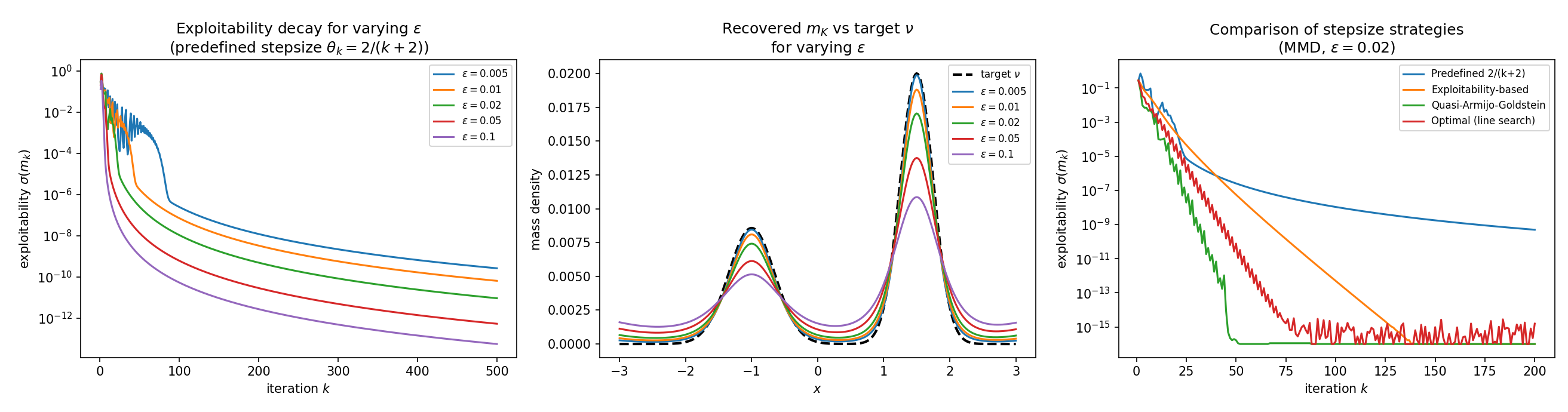}
    \caption{Exploitability for the predefined step size $\theta_k = 2/(k+2)$ and $\varepsilon \in \{0.005, 0.01, 0.02, 0.05, 0.1\}$ (left); target probability measure $\nu$ and output probability measures obtained with the predefined step size $\theta_k = 2/(k+2)$ for $\varepsilon \in \{0.005, 0.01, 0.02, 0.05, 0.1\}$ (middle); exploitability for the line-search step sizes based on exploitability, QAG, and the optimal step size, compared with the predefined step size for $\varepsilon = 0.02$ (right).}
    \label{fig:MMD}
\end{figure}

The left panel of Figure~\ref{fig:MMD} reports the evolution of the exploitability for the predefined step size \(\theta_k=2/(k+2)\), over \(500\) iterations and for \(\varepsilon\in\{0.005,0.01,0.02,0.05,0.1\}\). In all cases, the exploitability decreases steadily, with a decay compatible with the sublinear convergence predicted for the predefined step-size scheme. The regularization parameter also affects the limiting solution: increasing \(\varepsilon\) produces a progressively smoother and less concentrated approximation of the target measure. This effect is illustrated in the middle panel, where the final iterates are compared with \(\nu\).

Finally, we fix \(\varepsilon=0.02\) and compare four step-size strategies over \(200\) iterations. Besides the predefined rule, we consider the exploitability-based rule, a quasi-Armijo--Goldstein backtracking procedure, and the exact line search rules defined defined page \pageref{def:constants}. The next paragraph discuss the implementation details and the value of the constants used in the implementation. 
The right panel shows that adaptive step-size selection substantially accelerates the decrease of exploitability compared with the predefined schedule, with the line-search variants displaying the fastest convergence in this experiment. Overall, these numerical results are consistent with the improved convergence behavior established in Theorem \ref{thm:main-conv-exp}.

\paragraph{Implementation details}
The exact line search is computed by a bounded scalar minimization of the objective along the conditional-gradient segment, with tolerance \(10^{-8}\). For the quasi-Armijo--Goldstein \eqref{def:QAG} procedure, we use \(c=0.5\), a reduction factor \(\tau=0.5\), and at most \(40\) backtracking steps. 

Concerning the exploitability-based rule, we need to compute the curvature constant $C$.
We first derive a curvature constant for the MMD functional in the continuous setting. Let
\begin{equation*}
\mathsf G(m)
=
\frac12\int_{\Omega\times\Omega}
k(x,y)\mathrm d(m-\nu)(x)\mathrm d(m-\nu)(y).
\end{equation*}
Its first variation is given by
\begin{equation*}
\frac{\delta \mathsf G}{\delta m}(m)(x)
=
\int_{\Omega}k(x,y)\mathrm d(m-\nu)(y).
\end{equation*}
For \(m^\theta=(1-\theta)m+\theta\mu\), the quadratic structure of the MMD term gives the exact expansion
\begin{equation*}
\mathsf G(m^\theta)
=
\mathsf G(m)
+\theta
\int_\Omega
\frac{\delta\mathsf G}{\delta m}(m)(x)
\mathrm d(\mu-m)(x)
+\frac{\theta^2}{2}
\int_{\Omega\times\Omega}
k(x,y)\mathrm d(\mu-m)(x)\mathrm d(\mu-m)(y).
\end{equation*}
Using that $\|k\|_{L^\infty(\Omega)} \leq 1$, we have 
\begin{equation*}
\int_{\Omega\times\Omega}
k(x,y)\mathrm d(\mu-m)(x)\mathrm d(\mu-m)(y)
\leq \|\mu-m\|^2_{\mathrm{TV}}.
\end{equation*}
Then by Pinsker's inequality
\begin{equation*}
\mathsf{TV}(\mu,m)^2
\leq
2\mathsf{H}(m\|\mu).
\end{equation*}
Hence, combining the two last diplay with the definition of $\mathsf G$ above yields 
\begin{equation*}
\mathsf G(m^\theta)
\leq 
\mathsf G(m)
+\theta
\int_\Omega
\frac{\delta\mathsf G}{\delta m}(m)(x)
\mathrm d(\mu-m)(x)
+ \theta^2\mathsf{H}(m\|\mu).
\end{equation*}
For the scaled entropy regularizer, the associated Bregman divergence is
\begin{equation*}
d_\varphi(m,\mu)
=
\varepsilon\mathsf{H}(m\|\mu).
\end{equation*}
Consequently, by definition of $\varepsilon$ (see \eqref{def:varepsilon-m})
\begin{equation*}
\varepsilon(m^\theta)
\leq
\varepsilon(m)
-\theta\sigma(m)
+\frac{C\theta^2}{2}d_\varphi(m,\mu)
\end{equation*}
holds with the globally valid choice $C=2/\varepsilon$.

The curvature constant obtained above provides a conservative global bound for the curvature inequality \eqref{ineq:epsilon-sigma-d-k}, and therefore yields a theoretically safe choice for the exploitability-based step-size rule. Empirically this choice of constant leads to an empirical linear but low convergence rate.
For this reason, in the numerical experiment shown here, we therefore use an empirically calibrated value of the form
$$
C_{\mathrm{emp}}=\frac{C}{10},
$$
which results in more aggressive updates and significantly higher empirical rate of convergence.

\subsubsection{Generative problem} 

We consider the domain $\Omega = [-4,4]^2$. Unlike the previous example, the target distribution $\nu$ is not known explicitly: we only have access to independent samples drawn from it. Moreover, a key objective is to obtain samples from the learned distribution at the end of the algorithm. This motivates the use of a particle-based discretization.

At each iteration $k \in \mathbb{N}^*$, given an empirical measure $m_k^N$, the Gibbs measure $\mu_k$ arising in the conditional gradient step is approximated by evolving these particles according to the Unadjusted Langevin Algorithm
\begin{equation*}
X_{t+1}^i = X_t^i
- h \nabla \frac{\delta \mathsf{G}}{\delta m}(m_k^N)(X_t^i)
+ \sqrt{2\varepsilon h}\,\xi^i_t,
\end{equation*}
where $h>0$ is the time step and $(\xi^i_t)_{i \in \{1,\cdots,N\}}$ are independent standard Gaussian random variables. The dynamics are initialized at the current particle configuration and reflected at the boundary of $\Omega$. After a finite number of Langevin steps, the resulting particles provide an approximation 
\begin{equation*}
\widehat{\mu}_k^N = \frac{1}{N}\sum_{i=1}^N \delta_{X_k^i}
\end{equation*}
of the Gibbs measure $\mu_k$.

\begin{figure}[H]
    \centering
    \includegraphics[width=0.5\linewidth]{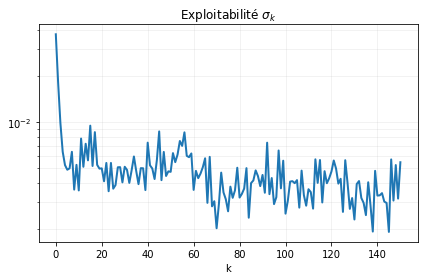}
    \caption{Convergence of the exploitability $\sigma_k$ along the iterations.}
    \label{fig:spiral-conv}
\end{figure}

The conditional gradient update is then performed by sampling $N$ particles from the mixture
\[
(1-\theta_k)m_k^N + \theta_k\widehat{\mu}_k^N,
\]
where $\theta_k$ is understood as the expected fraction of particles replaced by new samples from $\widehat{\mu}_k^N$, as explained in the stochastic version of the algorithm \ref{alg:GCG-varphi-sto}. In this way, the number of particles remains fixed throughout the iterations, and the final particle configuration provides samples from an approximation of the target distribution. At each step, $\theta_k$ is chosen by optimal line-search defined page \pageref{page:optimal}. 
\begin{figure}[H]
    \centering
    \includegraphics[width=\linewidth]{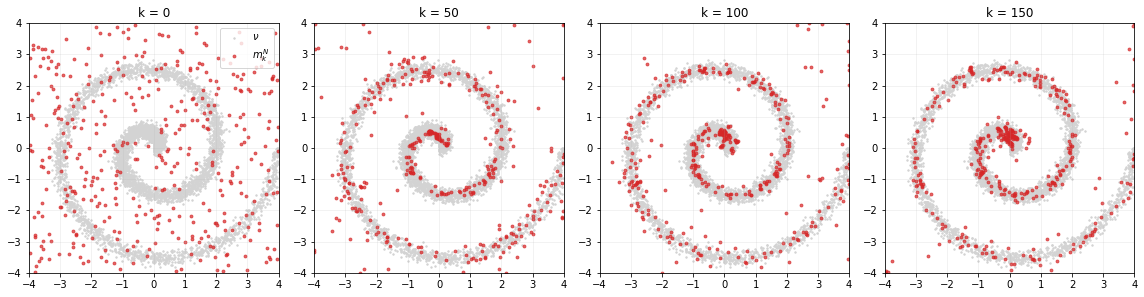}
    \caption{Snapshots of the particles $m_k^N$ (in red) at several iterations $k$.
    The support of the target measure $\nu$ is shown in grey.}
    \label{fig:spiral}
\end{figure}
Figure~\ref{fig:spiral} shows the results obtained after $150$ iterations. The target measure is supported on a spiral (in grey). At initialisation, the particles (in red) are uniformly distributed over $\Omega$. As the iterations progress, they gradually concentrate on the support of the target distribution. Figure~\ref{fig:spiral-conv} then displays the evolution of the exploitability.

This is a typical setting in which the primal gap cannot be computed, since the infimum of the cost functional is unknown. The exploitability is therefore a useful alternative, as it can be evaluated along the iterations without requiring knowledge of the optimal value and provides an upper bound on the primal gap. However, its numerical evaluation involves additional approximations. In particular, since the entropy of an empirical measure is not well-defined, we estimate it using a Gaussian kernel density estimator (KDE), obtained by convolving the empirical measure with a Gaussian distribution of bandwith $h >0$. The entropy is then computed by a resubstitution estimator, evaluating the KDE at the sample points. The same smoothing procedure is applied to both measures involved in the exploitability, ensuring consistency in their numerical comparison, although the resulting estimate remains biased. Furthermore, the Gibbs measure is approximated using a finite number of Unadjusted Langevin Algorithm steps, introducing discretization and sampling errors. Consequently, while exploitability provides a practical convergence diagnostic, its computation relies on particle sampling, kernel density estimation and numerical approximations of the Gibbs measure. These operations can become computationally expensive in high dimensions, particularly due to the cost of KDE-based entropy estimation, which limits the practicality of exploitability as a convergence diagnostic in such settings. When the entropy estimation becomes computationally prohibitive, a possible alternative is to monitor the exploitability without its entropic contribution. This may be particularly reasonable when the regularization term $\varepsilon>0$ is small, as the entropic term then has a limited influence on the objective functional. We adopt this approach in the MNIST classification problem considered below.  However, this modified quantity no longer retains the theoretical upper-bound property of the original exploitability.

\subsection{Training of neural networks} \label{sec:neural-net} 

This last section is devoted to the numerical study of mean-field neural network training with entropic regularization. We consider two learning problems, illustrating different aspects of our framework. In Subsection \ref{subsec:fitting}, we first investigate an academic data-fitting problem in the convex setting. We consider two discretization strategies for the space of probability measures: either fixing the support of empirical measures and optimizing over their weights, or fixing the means and variances of Gaussian components and optimizing over the mixture weights. In Subsection \ref{subsec:MNIST}, we turn to the MNIST classification task, considering both one-hidden-layer networks, corresponding to the convex setting, and two-hidden-layer networks, corresponding to the non-convex setting. In this experiment, the probability measure space is approximated using a particle-based discretization, with the particle dynamics simulated via the Unadjusted Langevin Algorithm.

\subsubsection{Fitting problem} \label{subsec:fitting}

We consider the toy learning task defined on a one-dimensional domain with $N = 200$ training samples 
\begin{equation*}
y_i = f(x_i) + 0.1\xi_i, \quad \xi_i \sim \mathcal U([-1,1]),
\end{equation*}
where $(x_i)_{i \in \{1,\ldots, N\}}$ defines a uniform grid of $[-2,2]$, i.e.,
\[
x_i = -2 + \frac{4(i-1)}{N-1}, \quad i\in\{1,\ldots,200\}
\]
and $f(x) = \max(x,0) - \max(x-1,0)$ is a piecewise affine signal. 

\paragraph{Single hidden layer}
We begin by examining the case of a shallow network consisting of a single layer, useful in the approximation of $\mathbb{R}$-valued functions. These networks have been recently investigated in \cite{chizat2018global,claisse2026mean,hu2021mean}. As observed in the last references, the training objective of such networks can be recast as a convex optimization problem over the space of measures, as we shall see. Consider a data distribution $\nu \in \mathcal{P}_2(\mathcal{X} \times \mathcal{Y})$ where $\mathcal{X}$ and $\mathcal{Y}$ are  subsets of $\mathbb{R}$. Consider a tuple of parameters $\theta = (a,b,c) \in \mathbb{R}^{n \times d} \times \mathbb{R}^n \times \mathbb{R}^n$. 
We define $\Phi_{\theta} \colon \mathbb{R}^{d} \to \mathbb{R}$,
\begin{equation*}
\Phi_{\theta}(x) = \frac{1}{n} \sum_{i = 1}^{n} c^i \sigma\left(a^i \cdot x + b^i \right),
\end{equation*}
where $\sigma \colon \mathbb{R}^{d}\to \mathbb{R}$ is an activation acting coordinates by coordinates (ReLu, SiLu, Tanh, etc...). We define the empirical measure 
\begin{equation*}
    m^n(\theta) = m^n(a,b,c) = \frac{1}{n} \sum_{i = 1}^n \delta_{(a^i,b^i,c^i)}(a,b,c),
\end{equation*}
where $\delta$ denotes the Dirac mass. The neural network can be equivalently defined as
\begin{equation*}
\Phi_{\theta}(x) = \int_{\Omega} c \sigma\left(a \cdot x + b \right) \dd m^n(a,b,c) \eqqcolon \Phi_{m^n}(x).
\end{equation*}
where $ \Omega \subset \mathbb{R}^{d} \times \mathbb{R} \times \mathbb{R}$.
Instead of defining the training task on the parameters of the network, we introduce the limit (as $n \to +\infty$) and regularized mean-field problem
\begin{equation*}
    \inf_{m \in \mathcal{P}(\Omega)} \left\{\mathsf{G}(m)
     + \varphi(m) \right\},
\end{equation*}
where $\mathsf{G}$ denotes the expected loss of the neural network 
\begin{equation*}
\mathsf{G}(m) = \int_{\mathcal{X} \times \mathcal{Y}} \ell\big(\Phi_m(x), y\big)\mathrm{d}\nu(x,y)
\end{equation*}
given the loss function $\ell \colon \mathbb{R}  \times \mathbb{R}  \to \mathbb{R}$.
We compute 
\begin{equation*}
    \frac{\delta \mathsf{G}}{\delta m}(m)(a,b,c) = \int_{\mathcal{X} \times \mathcal{Y}} \partial_z \ell(\Phi_m(x),y) c \sigma\left(a \cdot x + b \right)  \dd \nu(x,y),
\end{equation*}
where $\partial_z \ell$ denotes the gradient with respect to the first variable of $\ell$.

\begin{remark} \label{remark:gaussian-mixture} (Gaussian mixture) While the empirical measure formulation naturally arises from the finite-dimensional neural network parametrization, one can also take a complementary viewpoint by directly discretizing the limiting variational problem posed on the space of probability measures. Instead of approximating probability measures by empirical measures, we consider a smooth finite-dimensional parameterization of $\mathcal{P}(\Omega)$ using Gaussian mixtures. This provides an alternative approximation of the mean-field limit problem, in which measures are no longer represented as sums of Dirac masses, but rather as regularized distributions with non-trivial covariance structure.
    More precisely, we approximate any measure $m \in \mathcal{P}(\Omega)$ by
\begin{equation*}
m = \frac{1}{n} \sum_{i=1}^n \mathcal{N}(\mu_i, \Sigma_i),
\end{equation*}
where each component is a Gaussian distribution on $\Omega$ with mean $\mu_i$ and covariance matrix $\Sigma_i$. Under this representation, the neural network can be rewritten as
\begin{equation*}
\Phi_{m}(x)
= \int_{\Omega} c\sigma(a \cdot x + b) \mathrm{d}m(a,b,c)
= \frac{1}{n}\sum_{i=1}^n \mathbb{E}_{(a,b,c)\sim \mathcal{N}(\mu_i,\Sigma_i)}
\big[c\sigma(a \cdot x + b)\big].
\end{equation*}

This formulation replaces the optimization over probability measures by a finite-dimensional optimization over Gaussian mixture parameters $(\mu_i,\Sigma_i)_{i \in \{1,\ldots,n\}}$, leading to a smooth variational problem amenable to gradient-based optimization methods. Associated numerical results are also presented in the following.
\end{remark}

We consider the entropic case, that is to say $\varphi = \varepsilon \mathsf{H}$. At each  step $k \in \mathbb{N}^*$ of Algorithm \ref{alg:GCG-varphi}, the new measure 
\begin{align*}
    \mu_k  = \argmin_{\mu \in \mathcal{P}(\Omega)} \left\{\int_{\Omega} \frac{\delta \mathsf{G}}{\delta m}(m_k) \dd \mu + \varepsilon \mathsf{H}(\mu) \right\} 
     = Z_k^{-1} \exp\left(- \frac{1}{\varepsilon} \frac{\delta \mathsf{G}}{\delta m}(m_k) \right)  \label{def:mu_k-entropic}
\end{align*}
with $Z_k = \int_{\Omega} \exp\left(- \frac{1}{\varepsilon} \frac{\delta \mathsf{G}}{\delta m}(m_k)(\theta) \right) \dd m_k(\theta)$ a normalizing constant.

Consider the quadratic loss case $\ell(z,y) = \frac{1}{2}|z-y|^2$. We start the procedure by drawing data $(x^i,y^i)_{i \in \{1,\ldots,N\}}$
from the joint law $\nu$. We also draw uniformly $(\theta^i = (a^i,b^i,c^i))_{i \in \{1,\ldots,n\}}$
in 
\begin{equation*}
    \Omega = [-5,5]^3.
\end{equation*}
We start with the initial empirical measure
\begin{equation*}
m_0 = \sum_{i=1}^n w_0^i \delta_{\theta^i},
\quad
w_0^i = \frac1n.
\end{equation*}
At each step $k \in \mathbb{N}^*$, the iterate $m_k$ is represented by
\begin{equation*}
m_k
=
\sum_{i=1}^n
w_k^i \delta_{\theta^i},
\end{equation*}
where only the weights $(w_k^i)_{i \in \{1,\ldots,n\}}$ are updated while the particles $(\theta^i)_{i \in \{1,\ldots,n\}}$ remain fixed throughout the algorithm. Consequently, the neural network prediction is given by
\begin{equation*}
\Phi_{m_k}(x)
=
\sum_{i=1}^n
w_k^i c^i \sigma(a^i \cdot x + b^i).
\end{equation*}
For the quadratic loss, the first variation of the objective functional is
\[
\frac{\delta \mathsf G}{\delta m}(m_k)(a,b,c)
=
\int_{\mathcal X \times \mathcal Y}
\big(
\Phi_{m_k}(x)-y
\big)
 c \sigma(a\cdot x + b)
\dd \nu(x,y).
\]
Using the empirical distribution of the data, we approximate this quantity by
\begin{equation*}
g_k^i
=
\frac1N
\sum_{j=1}^N
\big(
\Phi_{m_k}(x^j)-y^j
\big)
 c^i \sigma(a^i \cdot x^j + b^i),
\end{equation*}
for every particle $i \in \{1,\dots,n\}$.

At each iteration $k \in \mathbb{N}^*$ the theoretical conditional gradient algorithm \ref{alg:GCG-varphi} requires solving at each iteration a linearized problem whose solution $\mu_k$ is given by \eqref{def:mu_k-entropic}. 

Since the support of the measures is restricted to the finite family of particles $(\theta^i = (a^i,b^i,c^i))_{i \in \{1,\ldots,n\}}$, we consider at each step the  probability measure
\begin{equation*}
\mu_k
=
\sum_{i=1}^n
\alpha_k^i \delta_{\theta^i}, \quad \alpha_k^i
=
\frac{
\exp(-g_k^i/\varepsilon)
}{
\sum_{j=1}^n
\exp(-g_k^j/\varepsilon)
}.
\end{equation*}
It corresponds to the minimal argument of the discretized version of the semi-linearized problem \eqref{seq:muk-algo},
\begin{equation*}
    \min_{\alpha \in \Delta_n}
\left\{
\sum_{i=1}^n g_k^i \alpha^i
+
\varepsilon
\sum_{i=1}^n
\alpha^i \log(\alpha^i)
\right\},
\end{equation*}
where we restrict the admissible set to probability measures with finite support that can be written
\begin{equation*}\mu
=
\sum_{i=1}^n
\alpha^i \delta_{\theta^i},
\quad
\alpha \in \Delta_n,
\end{equation*}
where $\Delta_n
=
\left\{
\alpha \in \mathbb R_+^n
:
\sum_{i=1}^n \alpha^i = 1
\right\}$ denotes the simplex of $\mathbb R^n$.

Particles associated with smaller values of the linearized energy receive larger weights. The parameter \(\varepsilon>0\) controls the concentration of the empirical measure support: small values produce sparse support whereas larger values lead to concentrated support.
The exploitability is given by 
\begin{equation*}
\sigma_k
=
\sum_{i=1}^n
g_k^i (w_k^i-\alpha_k^i)
+
\varepsilon
\left(
H(w_k)-H(\alpha_k)
\right),, \quad H(w)
\coloneqq
\sum_{i=1}^n
w^i \log(w^i).
\end{equation*}
Finally, the measure is updated by convex interpolation,
\begin{equation*}
m_{k+1}
=
(1-\theta_k)m_k
+
\theta_k \mu_k,
\end{equation*}
which, at the level of the weights, becomes
\begin{equation*}
w_{k+1}^i
=
(1-\theta_k)w_k^i
+
\theta_k \alpha_k^i.
\end{equation*}

\paragraph{Numerical results}

The particle system consists of $n = 200$ fixed random data $(\theta_i = (a_i,d_i,c_i))_{i \in \{1,\ldots, n\}}$, independently sampled from a uniform distribution on $[-5,5]^3$. The entropy regularization parameter is set to $\varepsilon = 10^{-10}$, placing the method in a near-sparse regime where the Gibbs measures become highly concentrated on a small subset of particles.

We consider several activation functions $\sigma(z)$: ReLU  given by $\max(z,0)$, sigmoid by $(1+e^{-z})^{-1}$, SiLU by $z(1+e^{-z})^{-1}$, softsign by $z/(1+|z|)$ and tanh by $(1-e^{-2z})/(1+e^{-2z})$. This comparison highlights the role of activation regularity and induced feature geometry on both approximation accuracy and optimization behavior.

We compare three step-size strategies for updating the convex combination $w_{k+1} = (1-\theta_k)w_k + \theta_k \mu_k$: the classical Frank--Wolfe rule $\theta_k = \frac{2}{k+2}$, the adaptive exploitability-based rule $\theta_k = \min(\sigma_k/C,1)$ with $C=500$, and a golden-section line search that approximate the optimal stepsize update rule presented page \pageref{page:optimal}. The golden-section procedure is implemented with tolerance $\mathrm{tol} = 10^{-5}$.

\begin{figure}[H]
    \centering
    \includegraphics[width=\linewidth]{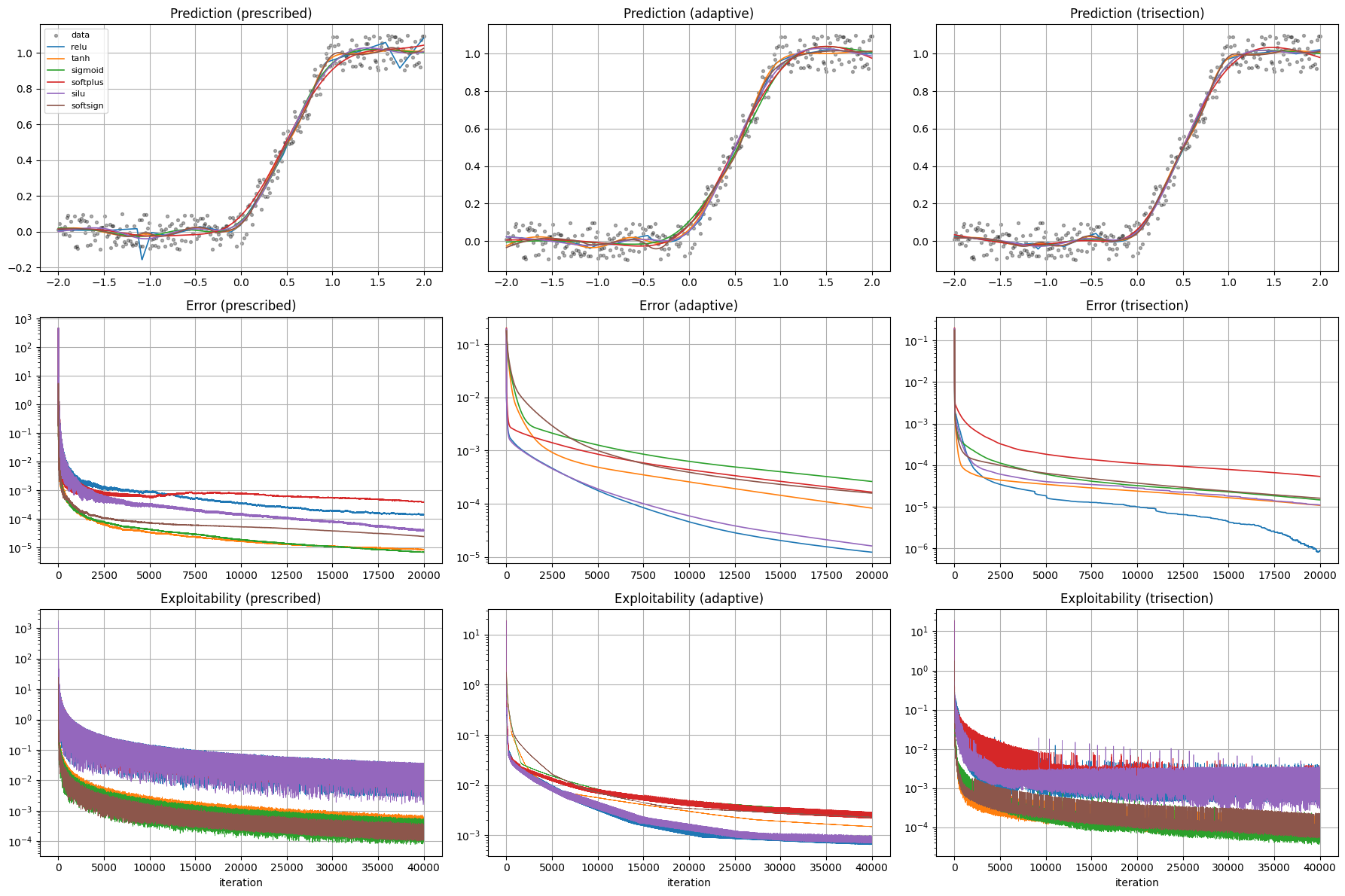}
    \caption{Prediction of the neural network, primal error and exploitability convergence for $\theta_k = 2/(k+2)$ (left column), $\theta_k = \min\{\sigma_k/C,1\}$ (midlle column) and optimal stepsize (right column): Empirical measure case.}
    \label{fig:empirical}
\end{figure}

\begin{figure}[H]
    \centering
    \includegraphics[width=\linewidth]{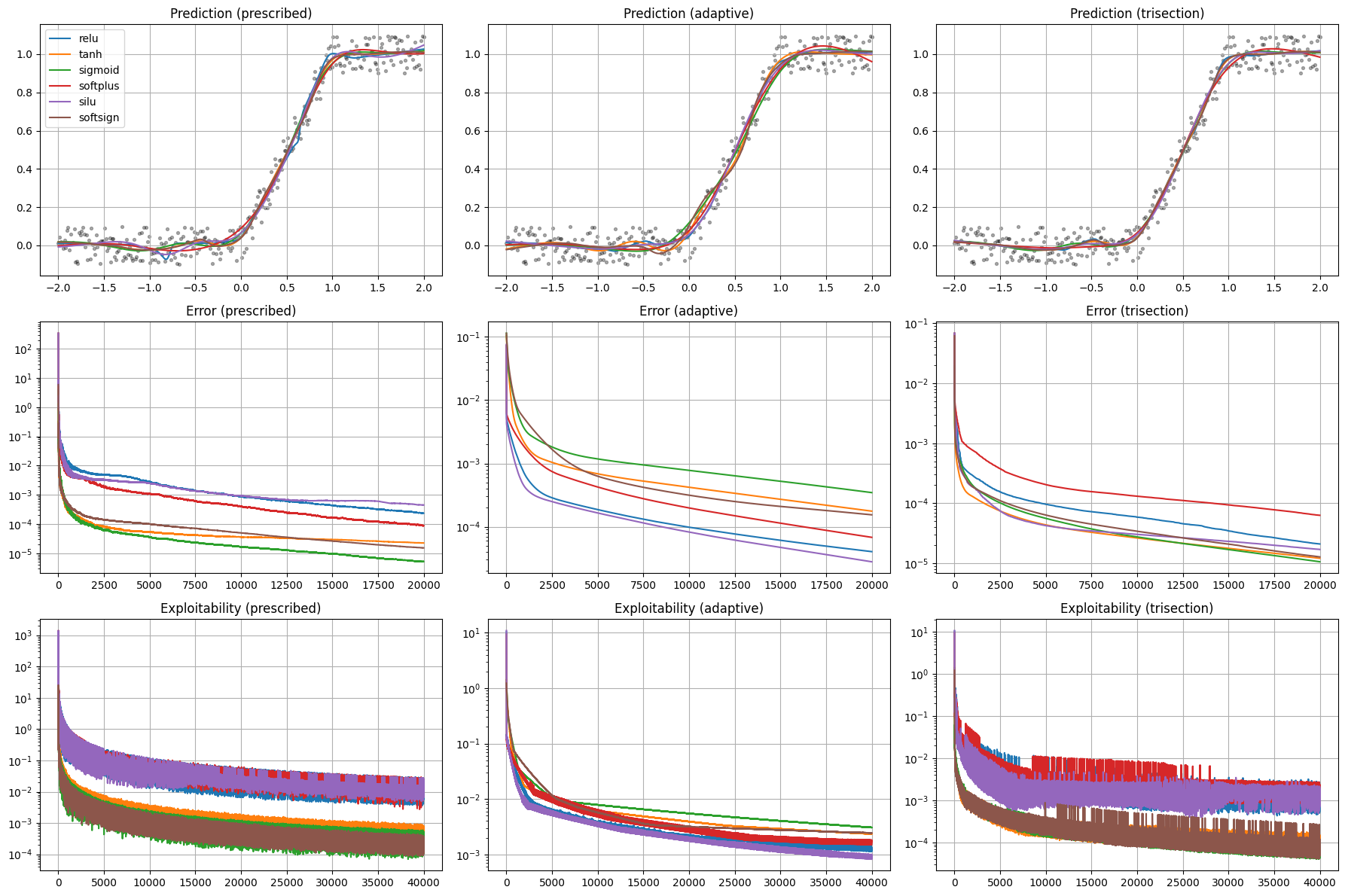}
    \caption{Prediction of the neural network, primal error and exploitability convergence for $\theta_k = 2/(k+2)$ (left column), $\theta_k = \min\{\sigma_k/C,1\}$ (midlle column) and optimal stepsize (right column): Gaussian mixture case.}
    \label{fig:GM}
\end{figure}

The following two figures display, from top to bottom, the fitting objective, the empirical error, and the exploitability as functions of the iteration number. The first column corresponds to the predefined step size, the second column to the adaptive step size, and the third column to the approximately optimal step size obtained using a trisection procedure. Figure~\ref{fig:empirical} presents the results for the empirical measure setting, whereas Figure~\ref{fig:GM} shows the results for the Gaussian mixture setting introduced at the beginning of Section~\ref{sec:neural-net}. 
 
Since the infimum value of the learning problem is unknown a priori, the error at iteration $k$ is approximated by $\varepsilon_k - \varepsilon_N$, where $N = 40000$ is the total number of iterations. To prevent an artificial decay of the error near the end of training, only the first $20000$ iterations are reported.


\begin{figure}[H]
    \centering
    \begin{subfigure}[b]{0.49\linewidth}
        \centering
        \includegraphics[width=\linewidth]{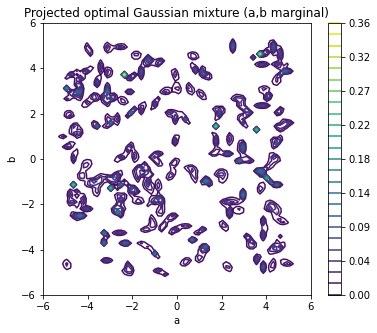}
        \caption{Initial measure.}
    \end{subfigure}
    \hfill
    \begin{subfigure}[b]{0.49\linewidth}
        \centering
        \includegraphics[width=\linewidth]{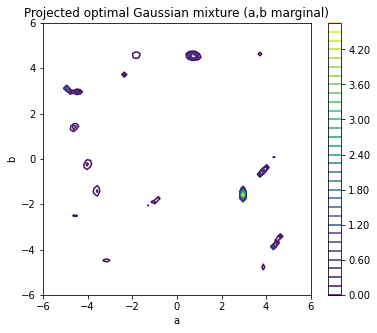}
        \caption{Trained measure.}
    \end{subfigure}
    \caption{Comparison between the initial measure and the trained measure in the Gaussian mixture setting.}
    \label{fig:GM-measure}
\end{figure}

Next, Figure \ref{fig:GM-measure} illustrates the initial measure and the trained measure in the Gaussian mixture setting. We plot the projection on the two first component. We observe that the method assigns significant weight to only a small subset of the initial Gaussian components, while the remaining components receive negligible weights.

\paragraph{$2$- hidden layer case} 

We now go beyond the one layer case. In this situation, convexity of the criterion, in the mean-field sens, does not hold anymore. As such we must rely on the non-convex analysis of Section \ref{non-convex}. 
We now consider the case $L=2$. Following the previous presentation, the risk functional is given by
\begin{equation*}
\mathsf G(m^1,m^2) = 
\int_{\mathcal X\times\mathcal Y}
\ell \left(
\Phi_{(m^1,m^2)}(x),
y
\right)
\mathrm d\nu(x,y).
\end{equation*}
We introduce a regularized multi measure optimization problem associated with the training of the two-layer neural network
\begin{equation*}
\inf_{(m^1,m^2)\in
\mathcal P(\Omega^1)\times\mathcal P(\Omega^2)}
\left\{
\mathsf G(m^1,m^2)
+
\varepsilon \mathsf H(m^1)
+
\varepsilon \mathsf H(m^2)
\right\}.
\end{equation*}
Unlike the single-layer setting, the map
\begin{equation*}
\mathcal P(\Omega^1) \times\mathcal P(\Omega^2) \ni (m^1,m^2)
\mapsto
\Phi_{(m^1,m^2)}
\end{equation*}
is nonlinear because of the composition of the two measure-valued layers. Consequently, even when the loss function $\ell$ is convex, the functional
\begin{equation*}
\mathcal P(\Omega^1) \times\mathcal P(\Omega^2) \ni (m^1,m^2) \mapsto
\mathsf G(m^1,m^2)
\end{equation*}
is generally non-convex.
Moreover, the optimization problem falls within the multi-measure framework introduced in Section \ref{sec:multi-measure}. The following numerical results illustrate Algorithm \ref{alg:BCG-L2}.
The flat derivative of $\mathsf{G}$ are justified in  Proposition \ref{lemma:flat-derivative}. The implementation is analogous to the $1$-hidden layer case.

\begin{figure}
    \centering
    \includegraphics[width=\linewidth]{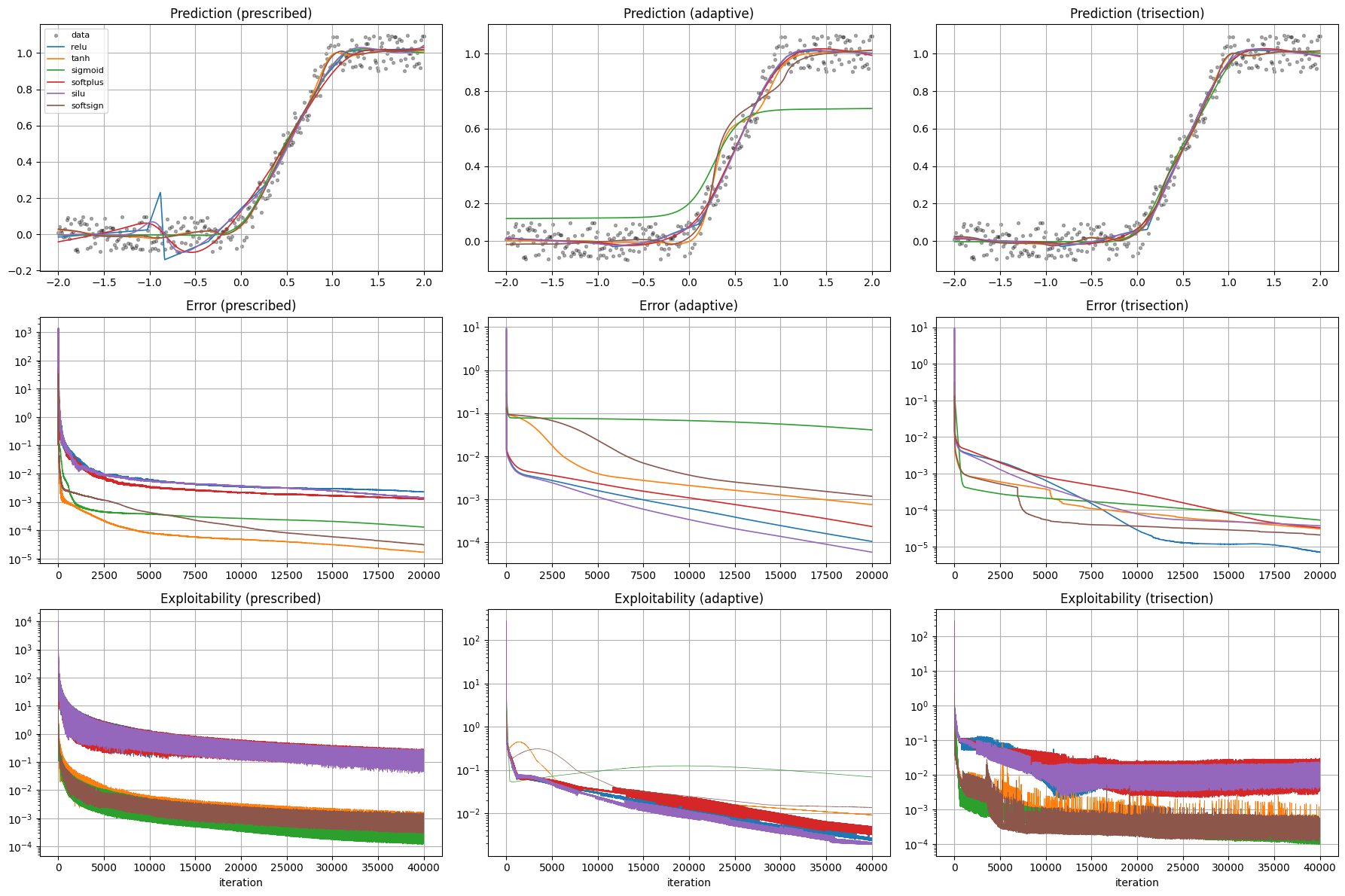
}
    \caption{Prediction of the neural network, primal error and exploitability convergence for $\theta_k = 1/(k+1)$ (left column), $\theta_k = \min\{\sigma_k/C,1\}$ (midlle column) and optimal stepsize (right column): $2$ hidden layer and empirical measure case.}
    \label{fig:empirical-2hL}
\end{figure}

The particle system consists of $n^j = 100$ fixed random data $(\theta^{j}_i = (a_i,d_i,c_i))_{i \in \{1,\ldots, n^j\}}$, for each layer $j\in \{1,2\}$ independently sampled from a uniform distribution on $[-5,5]^3$. The entropy regularization parameter is still set to $\varepsilon = 10^{-10}$. Figure~\ref{fig:empirical-2hL} presents the convergence results.
Most activation functions provide a good approximation of the data. The exceptions are ReLU, Softplus, and SiLU under the prescribed step-size rule, and Sigmoid under the adaptive rule.
Recall that, since the problem is non-convex, no theoretical convergence guarantees are available in this setting. Nevertheless, the optimal step-size strategy performs surprisingly well, even in this challenging context.

\subsubsection{MNIST classification}
\label{subsec:MNIST}

We now turn to the MNIST classification problem, using the dataset introduced in \cite{lecun1998mnist}. We consider fully connected mean-field neural networks with hyperbolic tangent activation functions, and compare two architectures: a one-hidden-layer network, corresponding to the convex setting, and a two-hidden-layer network, corresponding to the non-convex setting. The input images are normalized and flattened into vectors in $\mathbb{R}^{784}$, while the ten output coordinates represent the predicted class scores.
The training objective is the expected quadratic loss between the network output and the one-hot encoding of the corresponding label. More precisely, we consider
\[
\mathsf{G}(m)
=
\int_{\mathbb{R}^{784}\times\mathbb{R}^{10}}
\ell\big(\Phi_m(x),y\big)\,\mathrm{d}\nu(x,y)
+
\int_{\mathbb{R}^{795}} \frac{\varepsilon}{2}|(a,w,b)|^2\,\mathrm{d}m(a,w,b),
\]
where $\nu\in\mathcal{P}(\mathbb{R}^{784}\times\mathbb{R}^{10})$ is the data distribution, and
\[
\ell(z,y)=\frac{1}{2}|z-y|^2,
\qquad z,y\in\mathbb{R}^{10}.
\]

\paragraph{One hidden layer}
The mean-field neural network is defined by
\[
\Phi_m(x)
=
\int_{\mathbb{R}^{795}}
c\,\sigma\left(\frac{a\cdot x}{\sqrt{784}}+b\right)
\,\mathrm{d}m(a,b,c),
\qquad x\in\mathbb{R}^{784},
\]
where $m\in\mathcal{P}(\mathbb{R}^{795})$, $a\in\mathbb{R}^{784}$, $b\in\mathbb{R}$ and $c\in\mathbb{R}^{10}$.
We solve the associated entropically regularized mean-field optimization problem using the stochastic Conditional Gradient algorithm \ref{alg:GCG-varphi-sto}, with exact line-search for the stepsize. At each iteration, the Gibbs measure is approximately sampled using the Unadjusted Langevin Algorithm, with stochastic gradients computed on mini-batches. The Langevin chains are warm-started between successive iterations. To control the growth of the particle support, we employ a stochastic particle-replacement procedure, as described in Algorithm \ref{alg:GCG-varphi-sto}.

For the one-hidden-layer architecture, the numerical experiment is run with $N=4\,000$ particles over $100$ Conditional Gradient iterations. Each ULA update consists of $10$ Langevin steps, using mini-batches of size $4\,096$. The entropic regularization parameter is set to $\varepsilon=5\times 10^{-4}$. The total running time is approximately $1\,019$ seconds. The resulting classifier achieves an accuracy above $92\%$ on both the training and test sets.

\begin{figure}[H]
    \centering
    \includegraphics[width=\linewidth]{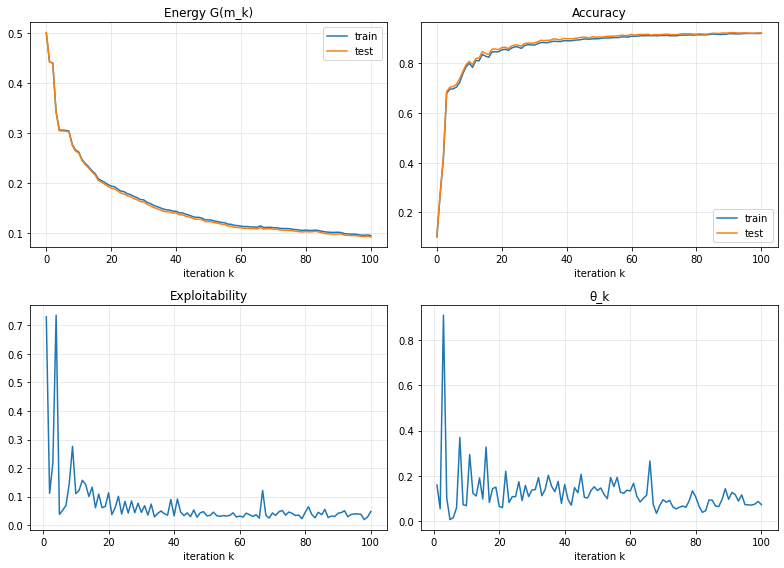}
    \caption{Evolution of the energy (top left), training and test accuracy (top right), exploitability (bottom left), and step size (bottom right) over the iterations: one hidden layer case.}
    \label{fig:training-nn-L-2}
\end{figure}

Figure \ref{fig:training-nn-L-2} displays the evolution of the energy, exploitability, accuracy and step-size along the iterations. Note that the reported exploitability does not account for the entropic contribution, which is computationally expensive to estimate. We observe a decrease in the energy, accompanied by a corresponding increase in both training and test accuracy. The step size $\theta_k$ is determined by an exact line search procedure at each iteration.

\paragraph{Two hidden layer} 

We now consider a fully connected mean-field neural network with two hidden layers, parameterized by two probability measures $m_1$ and $m_2$. The network is defined through the intermediate representation
\[
h_{m_1}(x)
=
\alpha \int_{\mathbb{R}^{1041}}
c_1 \sigma\left(\frac{a_1 \cdot x}{\sqrt{784}}+b_1\right)
 \mathrm{d}m_1(a_1,b_1,c_1),
\qquad x\in\mathbb{R}^{784},
\]
and the final output
\[
\Phi_{m_1,m_2}(x)
=
\int_{\mathbb{R}^{276}}
c_2\,\sigma\left(
\frac{a_2\cdot h_{m_1}(x)}{\sqrt{64}}+b_2
\right)
\,\mathrm{d}m_2(a_2,b_2,c_2),
\]
where $m_1\in\mathcal{P}(\mathbb{R}^{1041})$ and $m_2\in\mathcal{P}(\mathbb{R}^{267})$ and $\alpha = 100$ is a scaling parameter. The parameters belong to
\[
a_1\in\mathbb{R}^{784}, \quad b_1 \in\mathbb{R}, \quad  c_1\in\mathbb{R}^{256},
\]
for the first hidden layer, and
\[
a_2\in\mathbb{R}^{256}, \quad b_2\in\mathbb{R}, \quad c_2\in\mathbb{R}^{10},
\]
for the second hidden layer. Here, $\sigma=\tanh$ is applied componentwise. 

\begin{figure}[H]
    \centering
    \includegraphics[width=\linewidth]{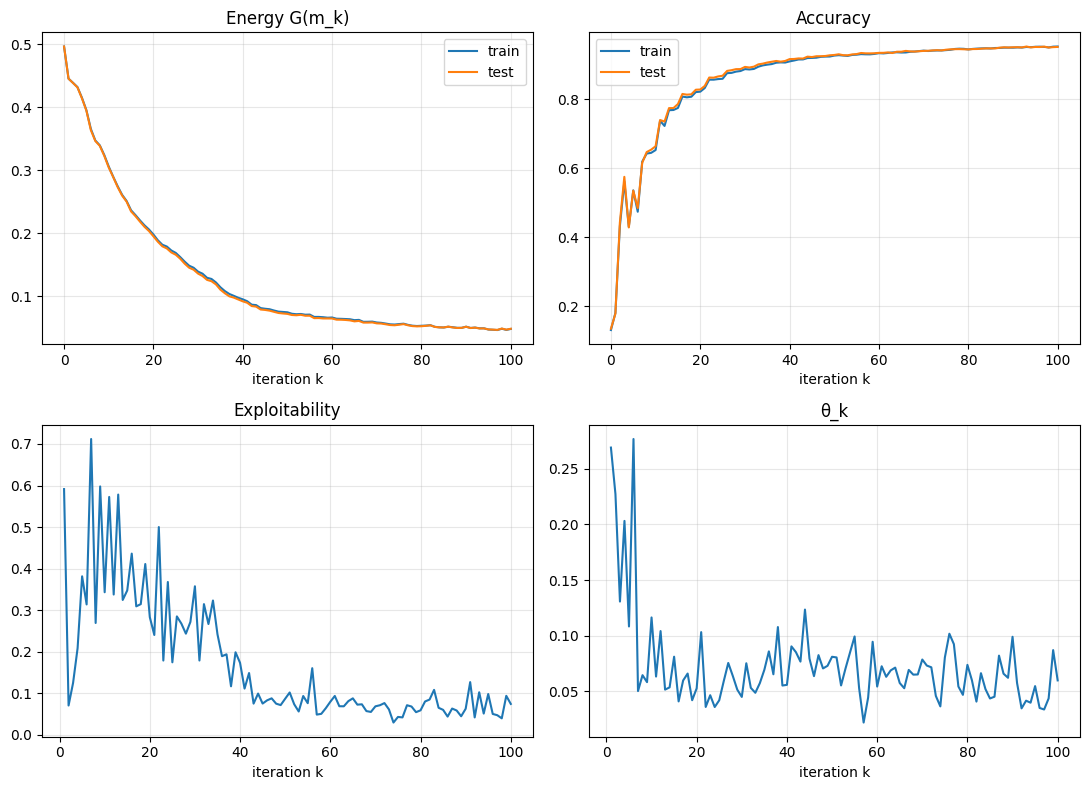}
    \caption{Evolution of the energy (top left), training and test accuracy (top right), exploitability (bottom left), and step size (bottom right) over the iterations: two hidden layer case.}
    \label{fig:training-nn-L-3}
\end{figure}

The same methodology as in the one-layer case is employed. An exact line search is used to determine the step size, as we consider the non-convex setting. The same hyperparameters are retained, and the number of particles remains fixed at $4\,000$ per layer, resulting in a total of $8\,000$ particles. The evolution of the energy, exploitability, accuracy and step-size along the iterations are reported in Figure \ref{fig:training-nn-L-3}
The total running time is $2\,800$ seconds for an accuracy reaching $95.5\%$ percent.


\appendix

\section{Examples of energy functionals}
\label{appendix:functionals}

This appendix provides the mathematical details underlying the examples
presented in Section~\ref{subsection:exemples}. We verify the flat
differentiability, convexity, and finite-curvature properties for the
classes of functionals considered therein. The subsection organization of the section follows the paragraph organization of Section~\ref{subsection:exemples}. 

\subsection{Convex functionals}
\label{appendix:subsection-convex-diff}
We start with convex and differentiable functionals. We first consider internal and interaction energies and then consider cylindrical functionals. In both situations we consider the case $\Omega = \mathbb{R}^d$ and $\Omega$ compact. 

\paragraph{Interaction energies}
Consider a functional of the form
\begin{equation} \label{def:G-internal-interaction-energy}
    \mathsf{G}(m)
    =
    \int_{\Omega} U(x)\,\mathrm{d}m(x)
    +
    \frac{1}{2}
    \int_{\Omega \times \Omega}
    k(x,y)\,\mathrm{d}m(x)\mathrm{d}m(y),
\end{equation}
where $U \colon \Omega \to \mathbb{R}$ and
$k \colon \Omega \times \Omega \to \mathbb{R}$ is a symmetric kernel.

\begin{proposition} \label{prop:analysis-G U-k-R-d}
Let $\Omega = \mathbb{R}^d$. Assume that there exists a constant $C>0$ such that for every $x,y \in \Omega$,
\begin{equation} \label{ineq:growth-V}
    |U(x)| \leq C(1+V(x)), \quad |k(x,y)|
    \leq C\bigl(1+V(x)+V(y)\bigr).
\end{equation}
Then $\mathsf{G}$, defined in \eqref{def:G-internal-interaction-energy}, is flat differentiable on $\mathcal{P}_{V}(\Omega)$,
\begin{equation*}
    \frac{\delta \mathsf{G}}{\delta m}(m) = U
    +
    \int_{\Omega} k(\cdot,y)\,\mathrm{d}m(y) \in L^1_{\mu}(\Omega), \quad \text{for all} \; m,\mu \in \mathcal{P}_{V}(\Omega).
\end{equation*}
In addition
\begin{enumerate}
    \item $\mathsf{G}$ is convex on $\mathcal{P}_V(\Omega)$ if $k$ is positive definite (see definition \eqref{eq:positive-definite-kernel});
    \item $\mathsf{G}$ satisfies the finite-curvature condition
\eqref{eq:finite-curvature} on $\mathcal{P}_{V}(\Omega)$ if $k$ is bounded.
\end{enumerate}
\end{proposition}

\begin{proof}
     The assumption \eqref{ineq:growth-V} ensures that
$\mathsf{G}$ is well-defined on $\mathcal{P}_V(\mathbb{R}^d)$.

   \noindent  \textit{Step 1: flat differentiability.}
Let $m,\mu \in \mathcal{P}_V(\Omega)$ and define
\[
    m^\theta=(1-\theta)m+\theta\mu,
    \qquad \theta\in[0,1].
\]
By linearity of the first term and bilinearity of the interaction term,
\begin{align*}
    \mathsf{G}(m^\theta)
    =&
    (1-\theta)\int_{\Omega} U(x)\,\mathrm{d}m(x)
    +\theta\int_{\Omega} U(x)\,\mathrm{d}\mu(x)
    \\
    &+
    \frac{(1-\theta)^2}{2}
    \int_{\Omega\times\Omega}
    k(x,y)\,\mathrm{d}m(x)\mathrm{d}m(y)
    \\
    &+
    \theta(1-\theta)
    \int_{\Omega\times\Omega}
    k(x,y)\,\mathrm{d}m(x)\mathrm{d}\mu(y)
    \\
    &+
    \frac{\theta^2}{2}
    \int_{\Omega\times\Omega}
    k(x,y)\,\mathrm{d}\mu(x)\mathrm{d}\mu(y).
\end{align*}
Consequently,
\begin{align}
    \label{eq:interaction-expansion}
    \mathsf{G}(m^\theta)
    ={}&
    \mathsf{G}(m)
    +
    \theta
    \int_{\Omega}
    \frac{\delta \mathsf{G}}{\delta m}(m)(x)
    \,\mathrm{d}(\mu-m)(x)
    \nonumber\\
    &+
    \frac{\theta^2}{2}
    \int_{\Omega\times\Omega}
    k(x,y)\,
    \mathrm{d}(\mu-m)(x)\mathrm{d}(\mu-m)(y),
\end{align}
where
\begin{equation*}
    \frac{\delta \mathsf{G}}{\delta m}(m)(x)
    =
    U(x)
    +
    \int_{\Omega} k(x,y)\,\mathrm{d}m(y).
\end{equation*}
Hence, $\mathsf{G}$ is flat differentiable on
$\mathcal{P}_V(\Omega)$.

 \noindent  \textit{Step 2: convexity.}
Then, taking $\nu=\mu-m$ in \eqref{eq:interaction-expansion}, we obtain
\[
    \mathsf{G}(m^\theta)
    \leq
    (1-\theta)\mathsf{G}(m)
    +\theta\mathsf{G}(\mu).
\]
Therefore, $\mathsf{G}$ is convex on $\mathcal{P}_V(\Omega)$.

 \noindent  \textit{Step 3: finite curvature.}
If $k$ is bounded, then the remainder in
\eqref{eq:interaction-expansion} is uniformly bounded. Indeed, if
\[
    \|k\|_{\infty}\leq K,
\]
for some $K>0$ 
then
\[
    \left|
    \int_{\Omega\times\Omega}
    k(x,y)\,
    \mathrm{d}(\mu-m)(x)\mathrm{d}(\mu-m)(y)
    \right|
    \leq
    K\mathsf{TV}(\mu,m)^2
    \leq 4K.
\]
Consequently,
\begin{align*}
    \frac{2}{\theta^2}
    \left(
        \mathsf{G}(m^\theta)-\mathsf{G}(m)
        -
        \theta
        \int_{\Omega}
        \frac{\delta\mathsf{G}}{\delta m}(m)(x)
        \,\mathrm{d}(\mu-m)(x)
    \right)
    \leq 4K.
\end{align*}
Thus, $\mathsf{G}$ satisfies the finite-curvature condition
\eqref{eq:finite-curvature}.
\end{proof}

\begin{proposition} \label{prop:internal-interaction-G-Omega-bounde}
Let $\Omega \subset \mathbb{R}^d$ be a compact set with smooth boundary. Assume that $U \in L^\infty(\Omega)$ and $k \in L^\infty(\Omega \times \Omega)$. 
Then $\mathsf{G}$, defined in \eqref{def:G-internal-interaction-energy}, is flat differentiable on $\mathcal{P}(\Omega)$,
\begin{equation*}
    \frac{\delta \mathsf{G}}{\delta m}(m) = U
    +
    \int_{\Omega} k(\cdot,y)\,\mathrm{d}m(y) \in L^\infty(\Omega), \quad \text{for all} \; m \in \mathcal{P}(\Omega)
\end{equation*}
and satisfies the finite-curvature condition
\eqref{eq:finite-curvature}.
In addition $\mathsf{G}$ is convex on $\mathcal{P}(\Omega)$ if $k$ is positive definite.
\end{proposition}

\begin{proof}
The proof follows the same kind of computation as the proof of Proposition \ref{prop:analysis-G U-k-R-d}. The mapping $\mathsf{G}$ is well defined since $U \in L^\infty(\Omega)$ and $k \in L^\infty(\Omega \times \Omega)$. Let $m,\mu \in \mathcal{P}(\Omega)$ and define
\[
    m^\theta=(1-\theta)m+\theta\mu,
    \qquad \theta\in[0,1].
\]
Then \eqref{eq:interaction-expansion} also holds and $\mathsf{G}$ is flat differentiable on $\mathcal{P}(\Omega)$.
The convexity and finite curvature property of $\mathsf{G}$ are shown as in Step 2 and Step 3 of the proof of Proposition \ref{prop:analysis-G U-k-R-d}.
\end{proof}

\paragraph{Maximum mean discrepancy and kernel Stein discrepancy}

Let $\nu\in\mathcal{P}(\Omega)$ and let $q_\nu\colon
\Omega\times\Omega\to\mathbb{R}$ be a symmetric positive definite
kernel. We consider the functional
\begin{equation*}
    \mathsf{G}_{\nu}(m)
    =
    \frac{1}{2}
    \int_{\Omega\times\Omega}
    q_\nu(x,y)\,
    \mathrm{d}(m-\nu)(x)\mathrm{d}(m-\nu)(y).
\end{equation*}
This formulation encompasses both the Maximum Mean Discrepancy
(MMD) and the Kernel Stein Discrepancy (KSD). In the former case,
$q_\nu=k$ is a positive definite kernel, whereas in the latter,
$q_\nu=k_\nu$ is the Stein kernel associated with a sufficiently
smooth positive definite kernel $k$ and the reference measure $\nu$.
More precisely, if $\nu$ admits a sufficiently smooth density and
$s_\nu=\nabla\log\nu$ denotes its score function, then
\begin{align*}
    k_\nu(x,y)
    ={}&s_\nu(x)^\top s_\nu(y)k(x,y) +s_\nu(x)^\top\nabla_y k(x,y)
    +s_\nu(y)^\top\nabla_x k(x,y)\\
    &+\operatorname{Tr}(\nabla_x\nabla_y k(x,y)).
\end{align*}
Under suitable regularity and boundary conditions, the Stein identity
ensures that the above expression for $\mathsf{G}_\nu$ coincides with
the usual squared KSD (up to the factor $1/2$).

\begin{proposition} \label{prop:MMD-KSD}
Let $\Omega=\mathbb{R}^d$ and $\nu\in\mathcal{P}_V(\Omega)$.
Assume that $q_\nu$ is symmetric and positive definite and that
there exists a constant $C>0$ such that
\begin{equation} \label{ineq:growth-MMD-KSD}
    |q_\nu(x,y)|
    \leq C(1+V(x)+V(y)),
    \qquad x,y\in\Omega.
\end{equation}
Then $\mathsf{G}_\nu$ is flat differentiable on
$\mathcal{P}_V(\Omega)$, with
\begin{equation*}
    \frac{\delta\mathsf{G}_\nu}{\delta m}(m)(x)
    =
    \int_\Omega q_\nu(x,y)\,
    \mathrm{d}(m-\nu)(y)
    \in L^1_\mu(\Omega),
    \qquad m,\mu\in\mathcal{P}_V(\Omega).
\end{equation*}
Moreover, $\mathsf{G}_\nu$ is convex on $\mathcal{P}_V(\Omega)$.
If, in addition, $q_\nu$ is bounded, then $\mathsf{G}_\nu$
satisfies the finite-curvature condition
\eqref{eq:finite-curvature} on $\mathcal{P}_V(\Omega)$.
\end{proposition}

\begin{proof}
Expanding the functional yields
\begin{align*}
    \mathsf{G}_\nu(m)
    ={}&
    \int_\Omega U_\nu(x)\,\mathrm{d}m(x)
    +\frac12\int_{\Omega\times\Omega}
    q_\nu(x,y)\,\mathrm{d}m(x)\mathrm{d}m(y)
    +C_\nu,
\end{align*}
where
\begin{align*}
    U_\nu(x) =-\int_\Omega q_\nu(x,y)\,\mathrm{d}\nu(y),
    \quad C_\nu =\frac12\int_{\Omega\times\Omega}
    q_\nu(x,y)\,\mathrm{d}\nu(x)\mathrm{d}\nu(y).
\end{align*}
The growth condition \eqref{ineq:growth-MMD-KSD} ensures that
$U_\nu$ and $q_\nu$ satisfy the assumptions of Proposition
\ref{prop:analysis-G U-k-R-d}. The flat differentiability and
finite-curvature statements therefore follow from that proposition.
Finally, since $q_\nu$ is positive definite, the interaction
term is convex, and hence so is $\mathsf{G}_\nu$.
\end{proof}

\begin{proposition} \label{prop:MMD-KSD-compact}
Let $\Omega\subset\mathbb{R}^d$ be a compact set with smooth boundary
and let $\nu\in\mathcal{P}(\Omega)$. Assume that $q_\nu$ is symmetric,
positive definite and belongs to
$L^\infty(\Omega\times\Omega)$. Then $\mathsf{G}_\nu$ is flat
differentiable on $\mathcal{P}(\Omega)$, with
\begin{equation*}
    \frac{\delta\mathsf{G}_\nu}{\delta m}(m)(x)
    =
    \int_\Omega q_\nu(x,y)\,
    \mathrm{d}(m-\nu)(y)
    \in L^\infty(\Omega),
    \qquad m\in\mathcal{P}(\Omega).
\end{equation*}
Moreover, $\mathsf{G}_\nu$ satisfies the finite-curvature condition
\eqref{eq:finite-curvature} and is convex on $\mathcal{P}(\Omega)$.
\end{proposition}

\begin{proof}
The result follows directly from Proposition
\ref{prop:internal-interaction-G-Omega-bounde}, applied with
$k=q_\nu$ and $U=U_\nu$, since both are bounded.
Convexity follows from the positive definiteness of $q_\nu$.
\end{proof}

\begin{remark}
The functional $\mathsf{G}_\nu$ also satisfies the quadratic remainder
identity
\begin{equation*}
\begin{aligned}
    &\mathsf{G}_\nu(m)-\mathsf{G}_\nu(\mu)
    -\int_\Omega
    \frac{\delta\mathsf{G}_\nu}{\delta m}(\mu)(x)
    \,\mathrm{d}(m-\mu)(x)\\
    &\qquad =
    \frac12\int_{\Omega\times\Omega}
    q_\nu(x,y)\,\mathrm{d}(m-\mu)(x)\mathrm{d}(m-\mu)(y).
\end{aligned}
\end{equation*}
In particular, the quadratic remainder is itself the squared
MMD associated with $q_\nu$ between $m$ and $\mu$, up to the
factor $1/2$.
\end{remark}

\paragraph{Cylindrical functionals}

Consider now a functional of the form
\begin{equation}
\label{eq:cylindrical-functional}
\mathsf{G}(m)
=
f\left(
\int_{\Omega} g^1(x) \mathrm{d}m(x),
\ldots,
\int_{\Omega} g^d(x) \mathrm{d}m(x)
\right),
\end{equation}
where $f \colon \mathbb{R}^d \to \mathbb{R}$ and 
$(g^i)_{1\leq i\leq d}$ are measurable functions
$g^i \colon \Omega \to \mathbb{R}$.
We denote
\[
    z(m)
    =
    \left(
        \int_{\Omega} g^1\,\mathrm{d}m,
        \ldots,
        \int_{\Omega} g^d\,\mathrm{d}m
    \right),
\]
so that the mapping $\mathsf{G}$ alternatively writes
\begin{equation*}
\mathsf{G}(m)
= f(z(m)).
\end{equation*}

\begin{proposition} \label{prop:cylindrical-omega-r-d}
Let $\Omega=\mathbb{R}^d$. Assume that
\begin{equation}
\label{eq:g-growth}
|g^i(x)|
\leq C(1+V(x)),
\qquad
i\in\{1,\ldots,d\},
\end{equation}
and $f$ is differentiable. 
Then $\mathsf{G}$, defined in \eqref{eq:cylindrical-functional}, is flat differentiable on
$\mathcal{P}_V(\Omega)$,
\begin{equation} \label{def:flat-derivative-cylindrical}
    \frac{\delta\mathsf{G}}{\delta m}(m)
    =
    \sum_{i=1}^d
    \partial_i f(z(m))g^i  \in L^1_{\mu}(\Omega), \quad \text{for all} \; m,\mu \in \mathcal{P}_{V}(\Omega).
\end{equation}
In addition,
\begin{enumerate}
\item $\mathsf{G}$ is convex on $\mathcal{P}_V(\Omega)$ if $f$ is
convex;
\item $\mathsf{G}$ satisfies the finite-curvature condition
\eqref{eq:finite-curvature} if 
$f\in C^2(\Omega)$ with bounded Hessian and the functions
$g^i$ are bounded.
\end{enumerate}
\end{proposition}

\begin{proof}
These assumptions ensure that
$\mathsf{G}$ is well-defined on $\mathcal{P}_V(\mathbb{R}^d)$.
Indeed, \eqref{eq:g-growth} implies that
$g^i\in L^1_m(\Omega)$ for every $m\in\mathcal{P}_V(\Omega)$.

\noindent \textit{Step 1: flat differentiability.}
Since $f$ is differentiable, by the fundamental theorem of calculus we have for any $m, \mu \in \mathcal{P}_V(\Omega)$,
\begin{align*}
    \mathsf{G}(\mu)-\mathsf{G}(m)
    &= 
    \int_0^1\int_{\Omega}
    \nabla f(\theta z(\mu) + (1- \theta) z(m) ) \cdot (z(\mu)- z(m)) \dd \theta\\
    & = \int_0^1\int_{\Omega}
    \sum_{i=1}^d
    \partial_i f(z(m^\theta)) g^i(x) \mathrm{d}(\mu-m)(x) \dd \theta,
\end{align*}
where $m^\theta=(1-\theta)m+\theta\mu$. Clearly $m^\theta \in \mathcal{P}_V(\Omega)$. Hence, the right-hand side is well-defined since each $z^i(m^\theta) <+\infty$  and $g^i \in L^\infty(\Omega)$
for any $i\in\{1,\ldots,d\}$.
Then, $\mathsf{G}$ is flat differentiable on
$\mathcal{P}_V(\Omega)$, with
\begin{equation}
    \label{eq:cylindrical-first-variation}
    \frac{\delta\mathsf{G}}{\delta m}(m)(x)
    =
    \sum_{i=1}^d
    \partial_i f(z(m))g^i(x).
\end{equation}

\noindent \textit{Step 2: convexity.}
Let $m,\mu\in\mathcal{P}_V(\Omega)$ and define
\[
    m^\theta=(1-\theta)m+\theta\mu,
    \qquad \theta\in[0,1].
\]
Assume that $f$ is convex. Then
\begin{align*}
    \mathsf{G}(m^\theta)
    &=
    f\left(
        (1-\theta)z(m)+\theta z(\mu)
    \right)
    \\
    &\leq
    (1-\theta)f(z(m))
    +\theta f(z(\mu))
    \\
    &=
    (1-\theta)\mathsf{G}(m)
    +\theta\mathsf{G}(\mu).
\end{align*}
Hence, $\mathsf{G}$ is convex on $\mathcal{P}_V(\Omega)$.

\noindent \textit{Step 3: finite curvature.}
The flat derivative is given by \eqref{def:flat-derivative-cylindrical}. Hence, for any $\mu, m \in \mathcal{P}_V(\mathbb{R}^d)$
\begin{equation*}
\frac{\delta\mathsf{G}}{\delta m}(\mu)(x)
    -
    \frac{\delta\mathsf{G}}{\delta m}(m)(x)
    =
    \sum_{i=1}^d
    \partial_i (f(z(\mu)) - f(z(m)))g^i(x)
\end{equation*}
Consequently,
\begin{align*}
&\left|
\int_{\mathbb{R}^d}
\left(
\frac{\delta\mathsf{G}}{\delta m}(\mu)(x)
-
\frac{\delta\mathsf{G}}{\delta m}(m)(x)
\right)
\dd(\mu-m)(x)
\right|
\\
&\qquad
\leq 
|\nabla  f(z(\mu)) - \nabla  f(z(m))|
\left|
\int_{\mathbb{R}^d}g(x)\dd(\mu-m)(x)
\right|.
\end{align*}
Using that $\nabla f$ is Lipschitz yields
\[
    |\nabla f(z(\mu)) - \nabla f(z(m))|
    \leq
    \operatorname{Lip}(\nabla f)
    \left|
        \int_{\mathbb{R}^d}g(x)\dd(\mu-m)(x)
    \right|,
\]
and therefore
\[
\begin{aligned}
&\left|
\int_{\mathbb{R}^d}
\left(
\frac{\delta\mathsf{G}}{\delta m}(\mu)(x)
-
\frac{\delta\mathsf{G}}{\delta m}(m)(x)
\right)
\dd(\mu-m)(x)
\right|
\\
&\qquad
\leq
\operatorname{Lip}(\nabla f)
\left|
    \int_{\mathbb{R}^d}g\dd(\mu-m)
\right|^2.
\end{aligned}
\]
Since $g$ is bounded, Pinsker's inequality yields
\[
    \left|
        \int_{\mathbb{R}^d}g\dd(\mu-m)
    \right|^2
    \leq
    2\|g\|_\infty^2
    \mathsf{TV}(\mu,m)^2.
\]
Thus,
\begin{equation}
\label{ineq:delta-G-cylindrical}
\left|
\int_{\mathbb{R}^d}
\left(
\frac{\delta\mathsf{G}}{\delta m}(\mu)(x)
-
\frac{\delta\mathsf{G}}{\delta m}(m)(x)
\right)
\dd(\mu-m)(x)
\right|
\leq
2\operatorname{Lip}(\nabla f)\|g\|_\infty^2 \mathsf{TV}(\mu,m)^2.
\end{equation}
Now let $\theta \in [0,1]$ and denote $m^\theta = (1-\theta) m + \theta \mu$. We have 
    \begin{equation*}
        \mathsf{G}(m^\theta)-\mathsf{G}(m) = \int_0^\theta \int_{\Omega}\frac{\delta \mathsf{G}}{\delta m}(m^s)(x) \dd (\mu - m)(x) \dd s, \quad m^s \coloneqq (1-s) m + s \mu,
    \end{equation*}
    Then  
    \begin{align} \nonumber
        &\mathsf{G}(m^\theta)-\mathsf{G}(m) - \int_{\Omega}\frac{\delta \mathsf{G}}{\delta m}(m)(x) \dd (m^\theta - m)(x)\\
          & = \int_0^\theta \int_{\Omega} \left(\frac{\delta \mathsf{G}}{\delta m}(m^s)(x) -  \frac{\delta \mathsf{G}}{\delta m}(m)(x) \right) \dd (\mu - m)(x) \dd s. \label{eq:G-delta-G-2}
    \end{align}
Applying \eqref{ineq:delta-G-cylindrical} with $\mu = m^\theta$ and combining with \eqref{eq:G-delta-G-2} yields 
\begin{align*}
        \mathsf{G}(m^\theta)-\mathsf{G}(m)
        -
        \theta
        \int_{\Omega}
        \frac{\delta\mathsf{G}}{\delta m}(m)(x)
        \,\mathrm{d}(\mu-m)(x)
    \leq
    2 \operatorname{Lip}(\nabla f)\|g\|_\infty^2 \mathsf{TV}(m^\theta,m)^2.
\end{align*}
Using that 
\begin{equation*}
\mathsf{TV}(m^\theta,m)^2 \leq 4 \theta^2,
\end{equation*}
$\mathsf{G}$ satisfies the finite-curvature condition \eqref{eq:finite-curvature} with $C = 16 \operatorname{Lip}(\nabla f)\|g\|_\infty^2$.
\end{proof}

\begin{proposition} \label{prop:cylindrical-omega}
Let $\Omega \subset \mathbb{R}^d$ be a compact set with smooth boundary. Assume that $g \in L^\infty(\Omega)$ and $f$ is differentiable.
Then $\mathsf{G}$, defined in \eqref{eq:cylindrical-functional}, is flat differentiable on
$\mathcal{P}(\Omega)$,
\begin{equation*} \label{def:flat-derivative-cylindric-omega-unbounded}
    \frac{\delta\mathsf{G}}{\delta m}(m)
    =
    \sum_{i=1}^d
    \partial_i f(z(m))g^i  \in L^\infty(\Omega), \quad \text{for all} \; m \in \mathcal{P}(\Omega).
\end{equation*}
In addition,
\begin{enumerate}
\item $\mathsf{G}$ is convex on $\mathcal{P}(\Omega)$ if $f$ is
convex;
\item $\mathsf{G}$ satisfies the finite-curvature condition
\eqref{eq:finite-curvature} if 
$f\in C^2(\Omega)$ with bounded Hessian.
\end{enumerate}
\end{proposition}

\begin{proof}
These assumptions ensure that $\mathsf{G}$ is well-defined on $\mathcal{P}_{V}(\Omega)$. The flat differentiability, 
convexity and finite curvature follows by analogous computation as in the proof of Proposition \ref{prop:cylindrical-omega-r-d}. From \eqref{eq:cylindrical-first-variation}, it is clear that the flat derivative belongs to $L^\infty(\Omega)$.
\end{proof}

\subsection{Neural network objective function}
\label{appendix:derivative-nn}

Let $\nu \in \mathcal{P}(\mathcal{X} \times \mathcal{Y})$, $\ell(z,y) = \frac{1}{2}|z-y|^2$. Let $(d_i \geq 1)_{i \in \{0,\ldots L\}}$ be a sequence of dimensional constants. Let $\mathcal{X} \subset \mathbb{R}^{d_0}$ and $\mathcal{Y} \subset \mathbb{R}^{d_L}$ be two bounded sets. 
We define $\Phi_m \colon \mathcal{X} \to \mathcal{Y}$,
\begin{equation*}
\Phi_m(x) = \phi^L_{m^L} \circ \cdots \circ \phi^1_{m^1}(x)
\end{equation*}
where $m = (m^1, \ldots, m^L)$ and each function $(\phi^i_{m^i})_{i \in \{1,\ldots,L\}}$ can be described as 
\begin{equation*}
    \phi^i_{m^i}(z) = \int_{\Omega^i} c \psi^i(a \cdot z + b) \dd m^i(a,b,c),
\end{equation*}
for any $z \in \mathbb{R}^{d_{i-1}}$ and where $\psi^i \colon \mathbb{R} \to \mathbb{R}$ for any $i \in \{1,\ldots,L\}$.
We define the loss of the neural network
\begin{equation} \label{eq:nn-loss-def}
    \mathsf{G}(m)
    = \int_{\mathcal{X} \times \mathcal{Y}} \ell\big(\Phi_m(x), y\big)\mathrm{d}\nu(x,y).
\end{equation}

Notice that we are now in the multi-measure case discussed in Section \ref{sec:multi-measure}. In the next Proposition, we verify the assumptions presented in Remark \ref{rem:multi-measure-case}. For simplicity, we restrict our result to the case where $(\Omega^i)_{i \in \{1,\ldots,L\}}$ is a collection of bounded sets.

\begin{proposition} \label{lemma:flat-derivative}
Let $\Omega^i \subset \mathbb{R}^{d_{i-1}} \times \mathbb{R} \times \mathbb{R}^{d_{i}}$ be a bounded set for each $i \in \{1,\ldots,L\}$. Assume that $\mathcal{X} \subset \mathbb{R}^{d_0}$ and $\mathcal{Y} \subset \mathbb{R}^{d_L}$ are also bounded sets.  Assume that 
\[
    \psi^i \in C_b^2(\mathbb{R}^{d_i}),
    \qquad i\in\{1,\ldots,L\}.
\]
Then $\mathsf{G}$, defined in \eqref{eq:nn-loss-def}, is flat differentiable on $\Pi_{i = 1}^L \mathcal{P}(\Omega^i)$
and 
satisfies the finite-curvature condition
\eqref{eq:finite-curvature-multi-measure}. 

For each layer $i \in \{1,\ldots,L-1\}$, define the forward variables
\begin{equation} \label{def:z-recursive}
z_0(x)=x,\quad z_i(x)=\phi_{m^i}^i(z_{i-1}(x)),
\end{equation}
and the backward variables
\begin{equation} \label{def:delta-i}
\delta_L(x,y)=\nabla_{z_L}\ell(z_L(x),y),
\quad
\delta_i(x,y)=(D\phi_{m^{i+1}}^{i+1}(z_i(x)))^\top \delta_{i+1}(x,y).
\end{equation}
Then the flat derivative of $\mathsf G$ with respect to $m^i$ belongs to $L^\infty(\Omega^i)$ for each $i\in \{1,\dots,L\}$ and is given by
\begin{equation} \label{eq:derivative-G}
\frac{\delta \mathsf G}{\delta m^i}(m^1,\dots,m^L)(a,b,c)
=
\int_{\mathcal X\times\mathcal Y}
\left\langle
\delta_i(x,y),
c\psi^i(a\cdot z_{i-1}(x)+b)
\right\rangle
\mathrm d\nu(x,y).
\end{equation}
\end{proposition}

\begin{proof}
\textit{Step 1: uniform bounds.}
We first establish some uniform bounds. Since
\begin{equation} \label{def:recall-domain-psi-c-2}
\text{diam}(\Omega^i) < +\infty, \quad \|\psi^i\|_{L^\infty(\Omega)} <+\infty,
\end{equation}
assuming that $z$ lies in a bounded set, then there exists a constant $C>0$ (independent of $z$) such that 
\begin{align*}
\sup_{i \in \{1,\ldots,L\}} \sup_{m^i \in \mathcal{P}(\Omega^i)} |\phi^i_{m^i}(z)| & \leq  \sup_{i \in \{1,\ldots,L\}} \sup_{m^i \in \mathcal{P}(\Omega^i)} 
\int_{\Omega^i}
|c| |\psi^i(a\cdot z+b)|
\dd m^i(a,b,c)\\
& \leq C.
\end{align*}
Using that $z_0(x) = x$ is bounded on $\mathcal{X}$ since $\mathrm{diam}(\mathcal{X})$ is finite, by induction there exists a universal constant $C>0$ such that 
\begin{equation} \label{ineq:apriori-bound-nn}
\sup_{i \in \{1,\ldots,L\}} \sup_{m^i \in \mathcal{P}(\Omega^i)} \sup_{x \in \mathcal{X}}|\phi^i_{m^i}(z_{i - 1}(x))| \leq C.
\end{equation}

\noindent\textit{Step 2: Last layer, $i = L$.} We prove the differentiability by induction on the layer index.
We have \( \Phi_m(x) = \phi^L_{m^L}(z_{L-1}(x)) \) and the loss can be written as:
\begin{align*}
\mathsf{G}(m) & = \int_{\mathcal{X} \times \mathcal{Y}} \ell\left(\phi^L_{m^L}(z_{L-1}(x)), y \right) \mathrm{d}\nu(x,y) 
\\
& = \int_{\mathcal{X} \times \mathcal{Y}} \ell\left( \int_{\Omega^L} c \psi^L(a \cdot z_{L-1}(x) + b) \mathrm{d}m^L(a,b,c), y \right) \mathrm{d}\nu(x,y).
\end{align*}
For each $y \in \mathcal{Y}$, we have that $ f(\cdot) = \ell(\cdot, y) $ is differentiable and $g$, defined as $g(\theta) = c \psi^L(a \cdot z_{L-1}(x) + b) $, is bounded on $\Omega^L$ for any $x \in \mathcal{X}$ by \eqref{ineq:apriori-bound-nn}.
Then by a direct application of Lemma \ref{prop:cylindrical-omega}, the flat derivative of the term inside the integral is given by 
\begin{equation*}
\left\langle \nabla_{z_L} \ell(\Phi_m(x), y), c \psi^L(a \cdot z_{L-1}(x) + b) \right\rangle,
\end{equation*}
and is bounded on $\Omega^L \times \mathcal{X}$. Let $m_1, m_2 \in \Pi_{i = 1}^L \mathcal{P}(\Omega^i)$. 
Then we can apply dominated convergence theorem,
\begin{align*}
\lim_{\varepsilon \to 0} & \frac{\mathsf{G}(\varepsilon m_2 + (1-\varepsilon)m_1) - \mathsf{G}(m_1)}{\varepsilon} \\
& = \lim_{\varepsilon \to 0}
\int_{\mathcal{X} \times \mathcal{Y}} \frac{\ell\left(\phi^L_{\varepsilon m^{L}_2 + (1-\varepsilon) m^L_1}(z_{L-1}(x)), y \right) -  \ell\left(\phi^L_{m^L_1}(z_{L-1}(x)), y \right)}{\varepsilon}\mathrm{d}\nu(x,y) \\
& = \int_{\mathcal{X} \times \mathcal{Y}} \left\langle \nabla_{z_L} \ell(\Phi_m(x), y), c \psi^L(a \cdot z_{L-1}(x) + b) \right\rangle  \mathrm{d}\nu(x,y).
\end{align*}
Since $ \delta_L(x,y) = \nabla_{z_L} \ell(\Phi_m(x), y) $ by definition \eqref{def:delta-i}, the derivative formula \eqref{eq:derivative-G} holds for $ i = L $ and belongs to $L^{\infty}(\Omega^L)$.

\noindent\textit{Step 3: Inductive step.}
Assume  \eqref{eq:derivative-G} holds for layer \( i+1 \), i.e.,
\[
\frac{\delta \mathsf{G}}{\delta m^{i+1}}(m)(a,b,c) = \int_{\mathcal{X} \times \mathcal{Y}} \left\langle \delta_{i+1}(x,y), c \psi^{i+1}(a \cdot z_i(x) + b) \right\rangle  \mathrm{d}\nu(x,y),
\]
recalling that $\delta_{i+1}$ is defined in \eqref{def:delta-i}. 
We now prove it for layer \( i \). 
Consider the functional $F \colon \mathcal{P}(\Omega^{i}) \to \mathbb{R}$,
\begin{align*}
F(m^i) & = \mathsf{G}(m^1, \dots, m^i, m^{i+1}, \dots, m^L), \\
& = \int_{\mathcal{X} \times \mathcal{Y}} \ell\left( \phi^L_{m^L} \circ \cdots \circ \phi^{i+1}_{m^{i+1}} \left( \int_{\Omega^i} c \psi^i(a \cdot z_{i-1}(x) + b)  \mathrm{d}m^i(a,b,c) \right), y \right)  \mathrm{d}\nu(x,y).
\end{align*}
Let \( \Psi_i(z_i) = \phi^L_{m^L} \circ \cdots \circ \phi^{i+1}_{m^{i+1}}(z_i) \), so that
\[
F(m^i) = \int_{\mathcal{X} \times \mathcal{Y}} \ell\left( \Psi_i \left( \int_{\Omega^i} c \psi^i(a \cdot z_{i-1}(x) + b)  \mathrm{d}m^i(a,b,c) \right), y \right)  \mathrm{d}\nu(x,y).
\]
As in the first step, for each $y \in \mathcal{Y}$, we have that $f = \ell(\Psi_i(\cdot), y)$ is differentiable and $g$, defined as $ g(\theta) = c \psi^i(a \cdot z_{i-1}(x) + b)$, is bounded on $\Omega^L$ for any $x \in \mathcal{X}$ by \eqref{ineq:apriori-bound-nn}.
Then by a direct application of Lemma \ref{prop:cylindrical-omega}, the flat derivative of \( F \) with respect to \( m^i \) is
\[
\frac{\delta F}{\delta m^i}(m^i)(a,b,c) = \int_{\mathcal{X} \times \mathcal{Y}} \left\langle \nabla_{z_i} \ell(\Psi_i(z_i(x)), y) \cdot D\Psi_i(z_i(x)), c \psi^i(a \cdot z_{i-1}(x) + b) \right\rangle  \mathrm{d}\nu(x,y).
\]
The derivative clearly belongs to $L^\infty(\Omega^{i})$. 
By the definition of \( \Psi_i \), its Jacobian is given by the chaine rule
\[
D\Psi_i(z_i(x)) = D\phi^L_{m^L}(z_{L-1}(x)) \cdots D\phi^{i+1}_{m^{i+1}}(z_i(x)).
\]
Using the definition of $\delta_i$ given in \eqref{def:delta-i},
\[
\delta_i(x,y) = (D\phi^{i+1}_{m^{i+1}}(z_i(x)))^\top \delta_{i+1}(x,y),
\]
we have
\[
\nabla_{z_i} \ell(\Psi_i(z_i(x)), y) \cdot D\Psi_i(z_i(x)) = \delta_{i+1}(x,y) \cdot D\phi^{i+1}_{m^{i+1}}(z_i(x)) = \delta_i(x,y).
\]
Substituting this back, we obtain
\[
\frac{\delta \mathsf{G}}{\delta m^i}(m)(a,b,c) = \int_{\mathcal{X} \times \mathcal{Y}} \left\langle \delta_i(x,y), c \psi^i(a \cdot z_{i-1}(x) + b) \right\rangle  \mathrm{d}\nu(x,y)
\]
and the derivative belongs to $L^\infty(\Omega^{i})$. 
This completes the inductive step.

\noindent\textit{Step 4: induction.}
By induction, the result holds for all layers \( i \in \{1, \dots, L\} \), and the flat derivative of \( \mathsf{G} \) with respect to \( m^i \) is given by \eqref{eq:derivative-G}.

\noindent\textit{Step 5: finite curvature.}
For any $\mu, m \in \Pi_{i = 1}^L \mathcal{P}(\Omega^i)$ we highlight the dependence with respect to the measure argument in \eqref{def:z-recursive}-\eqref{def:delta-i} as follows in the forward variables
\begin{equation*}
z^{m}_0(x)=x,\quad z^{m}_i(x)=\phi_{m^i}^i(z^m_{i-1}(x)),
\end{equation*}
and in the backward variables
\begin{equation*}
\delta^{m}_L(x,y)=\nabla_{z_L}\ell(z^{m}_L(x),y),
\quad
\delta^{m}_i(x,y)=(D\phi_{m^{i+1}}^{i+1}(z^{m}_i(x)))^\top \delta^m_{i+1}(x,y).
\end{equation*}
We define $z^{\mu}$ and $\delta^{\mu}$ equivalently. 
Then 
\begin{align} \nonumber
& \left \vert \int_{\Omega^i} \left(\frac{\delta \mathsf G}{\delta m^i}(\mu) - \frac{\delta \mathsf G}{\delta m^i}(m) \right) \dd (\mu^i - m^i) \right \vert 
\\  \nonumber
& \quad =
\left \vert \int_{\Omega^i} \int_{\mathcal X\times\mathcal Y}
\left\langle
\delta^{\mu}_i(x,y) - \delta^{m}_i(x,y),
c\psi^i(a\cdot z^m_{i-1}(x)+b)
\right\rangle
\mathrm d\nu(x,y) \dd (\mu^i - m^i)(a,b,c) \right \vert\\
& \quad  \leq C  \mathsf{TV}(\mu^i,m^i) \int_{\mathcal X\times\mathcal Y}
\left \vert 
\delta^{\mu}_i(x,y) - \delta^{m}_i(x,y)
\right \vert
\mathrm d\nu(x,y) \label{ineq:delta-G}
\end{align}
where the last line follows by \eqref{ineq:apriori-bound-nn}. We now study recursively $(\delta_i^m)_{i \in \{1,\ldots,L\}}$ and $(\delta_i^\mu)_{i \in \{1,\ldots,L\}}$. We start with $(z_i^m)_{i \in \{1,\ldots,L\}}$ and $(z_i^\mu)_{i \in \{1,\ldots,L\}}$. We have that 
\begin{align*}
\sup_{x \in \mathcal{X}} |z_1^m(x) - z_1^\mu(x)|  &= \sup_{x \in \mathcal{X}} |\phi_{m^1}^1(x) - \phi_{\mu^1}^1(x)|  \\
& = \sup_{x \in \mathcal{X}} \left |\int_{\Omega^1} c \psi^1(a \cdot x + b) \dd (m^1 -\mu^1) \right | \\
& \leq C^1  \mathsf{TV}(\mu^1,m^1),
\end{align*}
for some constant $C^1>0$, recalling \eqref{def:recall-domain-psi-c-2}.
Next assume that 
\begin{equation*}
\sup_{x \in \mathcal{X}} |z_i^m(x) - z_i^\mu(x)| \leq C^i  \mathsf{TV}(\mu^i,m^i)
\end{equation*}
for some constant $C^i>0$ and $i \in \{1,\ldots,L-1\}$. It is direct that 
\begin{equation*}
\sup_{x \in \mathcal{X}} |z_{i+1}^m(x) - z_{i+1}^\mu(x)| \leq C  \mathsf{TV}(\mu^{i+1},m^{i+1})
\end{equation*}
for some constant $C^{i+1}>0$. Then, by forward induction, 
\begin{equation*}
\sup_{x \in \mathcal{X}} |z_i^m(x) - z_i^\mu(x)| \leq C  \mathsf{TV}(\mu^i,m^i)
\end{equation*}
for any $i \in \{1,\ldots,L\}$, for some universal constant $C>0$. In addition, 
\begin{align*}
\sup_{(x,y) \in \mathcal{X} \times \mathcal{Y}} |\delta^{\mu}_L(x,y) - \delta^{m}_L(x,y)| & \leq \sup_{x \in \mathcal{X}} |z_L^m(x) - z_L^\mu(x)| \\
& \leq C  \mathsf{TV}(\mu^L,m^L).
\end{align*}
Assume that for any $i \in \{1,\ldots,L-1\}$, 
\begin{equation*}
\sup_{(x,y) \in \mathcal{X} \times \mathcal{Y}} |\delta^{\mu}_{i+1}(x,y) - \delta^{m}_{i+1}(x,y)| \leq C^{i+1}  \mathsf{TV}(\mu^{i+1},m^{i+1})
\end{equation*}
for some constant $C^{i+1}>0$ (different from the previous local constant $C^i$ defined above). Then it is also direct that 
\begin{equation*}
\sup_{(x,y) \in \mathcal{X} \times \mathcal{Y}} |\delta^{\mu}_i(x,y) - \delta^{m}_i(x,y)| \leq C^i  \mathsf{TV}(\mu^i,m^i).
\end{equation*}
 Then, by backward induction, 
\begin{equation*}
\sup_{(x,y) \in \mathcal{X} \times \mathcal{Y}} |\delta^{\mu}_i(x,y) - \delta^{m}_i(x,y)| \leq C  \mathsf{TV}(\mu^i,m^i)
\end{equation*}
for any $i \in \{1,\ldots,L\}$, for some universal constant $C>0$.
Combining the last inequality, together with \eqref{ineq:delta-G} yields
\begin{align} \label{ineq:estim-grad-lip-measure-G-nn}
\left \vert \int_{\Omega^i} \left(\frac{\delta \mathsf G}{\delta m^i}(\mu) - \frac{\delta \mathsf G}{\delta m^i}(m) \right) \dd (\mu^i - m^i) \right \vert \leq C  \mathsf{TV}(\mu^i,m^i)^2.
\end{align}
Now let $\theta \in [0,1]$ and denote $m^\theta = (1-\theta) m + \theta \mu$. We have 
    \begin{equation*}
        \mathsf{G}(m^\theta)-\mathsf{G}(m) = \int_0^\theta \sum_{i = 1}^L \int_{\Omega^i}\frac{\delta \mathsf{G}}{\delta m^i}(m^s)(a,b,c) \dd (\mu^i - m^i)(a,b,c) \dd s,
    \end{equation*}
    where $m^s \coloneqq (1-s) m + s \mu$.

    Then  
    \begin{align} \nonumber
        &\mathsf{G}(m^\theta)-\mathsf{G}(m) - \sum_{i = 1}^L \int_{\Omega^i} \frac{\delta \mathsf{G}}{\delta m}(m^i)(x) \dd (m^{i,\theta} - m^i)(a,b,c)\\
          & = \int_0^\theta \sum_{i = 1}^L \int_{\Omega^i} \left(\frac{\delta \mathsf{G}}{\delta m^i}(m^s) -  \frac{\delta \mathsf{G}}{\delta m^i}(m) \right)(a,b,c) \dd (\mu^i - m^i)(a,b,c) \dd s. \label{eq:G-delta-G-2-nn}
    \end{align}
Applying \eqref{ineq:estim-grad-lip-measure-G-nn} with $\mu = m^\theta$ and combining with \eqref{eq:G-delta-G-2-nn} yields 
\begin{align*}
        \mathsf{G}(m^\theta)-\mathsf{G}(m)
        -
        \theta \sum_{i = 1}^L
        \int_{\Omega^i}
        \frac{\delta\mathsf{G}}{\delta m^i}(m)(a,b,c)
        \,\mathrm{d}(\mu^i-m^i)(a,b,c)
    \leq
    C \sum_{i = 1}^L \mathsf{TV}(m^{i,\theta},m)^2.
\end{align*}
Using that 
\begin{equation*}
\mathsf{TV}(m^{i,\theta},m)^2 \leq 4 \theta^2,
\end{equation*}
$\mathsf{G}$ satisfies the finite-curvature condition \eqref{eq:finite-curvature-multi-measure}.
\end{proof}

\section{Regularization mappings} \label{app:reg-mapping}
This section shows that each of the following three mappings
\begin{equation*}
    \mathcal{P}(\Omega) \ni m \mapsto \mathsf{H}(m),
    \qquad
    \mathcal{P}(\Omega) \ni m \mapsto \mathsf{I}(m),
    \qquad
    \mathcal{P}(\Omega) \ni m \mapsto \mathsf{J}_p(m),
\end{equation*}
for $p>1$, is weakly lower semicontinuous with respect to the narrow topology, whenever it is finite. 
These mappings are clearly proper, strictly convex, and bounded from below. In addition in Lemma \ref{lemma:first-variation} below, we show that the first variation 
\begin{equation} \label{eq:first-variation-varphi}
\delta \varphi[m](\mu-m) = \lim_{\varepsilon \to 0} \frac{\varphi(m + \varepsilon(\mu - m)) - \varphi(m)}{\varepsilon} 
\end{equation}
is well-defined for any $\mu, m \in \bar{\mathcal{P}}_V(\Omega)$ and for each of the above regularization mapping.

\paragraph{Entropy}

We consider the case $\Omega = \mathbb{R}^d$, the case $\Omega$ compact being trivial.

We show that the entropy functional is weakly lower-semicontinuous. Consider a sequence $(m_n)_{n \in \mathbb{N}}$ weakly converging to $m \in \mathcal{P}(\mathbb{R}^d)$ then for any $f \in \mathcal{C}_b(\mathbb{R}^d)$
\begin{equation*}
\int f \dd m_n - \int e^{f - 1} \dd x \leq \sup_{m \in \mathcal{P}(\mathbb{R}^d)} \left\{\int f \dd m_n - \int e^{f - 1} \dd x \right\} = \mathsf{H}(m_n).
\end{equation*}
where the equality holds by duality. Taking the liminf both sides, we have by weak convergence of the sequence that
\begin{equation*}
\int f \dd m - \int e^{f - 1} \dd x \leq \liminf_{n \to +\infty} \mathsf{H}(m_n).
\end{equation*}
Taking the supremum with respect to $m \in \mathcal{P}(\Omega)$ finally yields 
\begin{equation*}
\mathsf{H}(m) \leq \liminf_{n \to +\infty} \mathsf{H}(m_n).
\end{equation*}

\paragraph{Fisher information}
Let $(m_n)_{n \in \mathbb{N}}$ be a sequence in $\mathcal{P}(\Omega)$ weakly converging to $m \in \mathcal{P}(\Omega)$. We may assume that
\begin{equation*}
    \sup_{n \in \mathbb{N}} \mathsf{I}(m_n) < +\infty,
\end{equation*}
which is verified in our applications. For each $n \in \mathbb{N}$, we denote $\rho_n \dd x = \dd m_n$ and  
 we define $u_n = \sqrt{\rho_n}$. Then
\begin{equation*}
    \mathsf{I}(m_n) = 4 \int_{\Omega} |\nabla u_n(x)|^2 \dd x,
\end{equation*}
and, since
\begin{equation*}
    \int_{\Omega} |u_n(x)|^2 \dd x = 1,
\end{equation*}
the sequence $(u_n)_{n \in \mathbb{N}}$ is bounded in $H^1(\Omega)$. Hence, up to extracting a subsequence, there exists $u \in H^1(\Omega)$ such that
\begin{equation*}
    u_n \rightharpoonup u \quad \text{weakly in } H^1(\Omega).
\end{equation*}
Moreover, by Rellich--Kondrachov Theorem, the local compactness embedding
$H^1_{\mathrm{loc}}(\Omega) \hookrightarrow L^2_{\mathrm{loc}}(\Omega)$ holds and we have
\begin{equation*}
    u_n \to u \quad \text{strongly in } L^2_{\mathrm{loc}}(\Omega).
\end{equation*}
In particular,
\begin{equation*}
    u_n^2 \to u^2 \quad \text{strongly in } L^1_{\mathrm{loc}}(\Omega).
\end{equation*}
On the other hand, since $\rho_n = u_n^2$ and $m_n$ converges narrowly to $m$, for every
$f \in \mathcal{C}_b(\Omega)$ we have
\begin{equation*}
    \int_{\Omega} f u^2 \dd x
    = \lim_{n \to +\infty} \int_{\Omega} f u_n^2 \dd x
   = \lim_{n \to +\infty} \int_{\Omega} f \rho_n \dd x = \lim_{n \to +\infty} \int_{\Omega} f \dd m_n
    = \int_{\Omega} f \dd m.
\end{equation*}
Therefore,
\begin{equation*}
    \dd m = u^2 \dd x.
\end{equation*}
Finally, by the weak lower semicontinuity of the $H^1$ seminorm,
\begin{equation*}
    \mathsf{I}(m)
    = 4 \int_{\Omega} |\nabla u(x)|^2 \dd x
    \leq 4 \liminf_{n \to +\infty}
    \int_{\Omega} |\nabla u_n(x)|^2 \dd x
    = \liminf_{n \to +\infty} \mathsf{I}(m_n).
\end{equation*}
This proves the weak lower semicontinuity of the Fisher information with respect to the narrow topology.

\paragraph{$L^p$ norm} As in the previous paragraph, consider a sequence $(m_n)_{n \in \mathbb{N}}$ in $\mathcal{P}(\Omega)$ weakly converging to $m \in \mathcal{P}(\Omega)$, such that 
\begin{equation*}
    \sup_{n \in \mathbb{N}} \mathsf{J}_p(m_n) < +\infty.
\end{equation*}
We define $\rho_n \dd x =  \dd m_n$.
By weak compactness of the $L^p(\Omega)$ norm, there exists $\rho \in L^p(\Omega)$, such that up to a subsequence
\begin{equation*}
    \rho_n \rightharpoonup \rho \quad \text{weakly in } L^p(\Omega).
\end{equation*}
Using that $p > 1$, by the same reasoning as in the Fisher information case, we also have that for every 
$f \in \mathcal{C}_b(\Omega)$ we have
\begin{equation*}
    \int_{\Omega} f |\rho|^p \dd x
    = \lim_{n \to +\infty} \int_{\Omega} f |\rho_n|^p \dd x
   = \lim_{n \to +\infty} \int_{\Omega} f |\rho|^p \dd x.
\end{equation*}
Then $\dd  m = \rho \dd x$. Finally, 
\begin{equation*}
    \mathsf{J}_p(m)
    = \frac{1}{p} \int_{\Omega} |\rho(x)|^p \dd x
    \leq  \liminf_{n \to +\infty}
    \int_{\Omega} |\rho_n(x)|^2 \dd x
    = \liminf_{n \to +\infty} \mathsf{J}_p(m_n).
\end{equation*}
This proves the weak lower semicontinuity of the $L^p$ norm with respect to the narrow topology.

\paragraph{First variations}
We now justify the first variation formulas. We start with the following technical result.
\begin{lemma}[Monotonicity of difference quotients]\label{lem:mono}
Let $\phi:\mathbb{R}_+\to\mathbb{R}\cup\{+\infty\}$ be convex, and let $x,y\in\mathbb{R}_+$
with $\phi(x)<+\infty$. For $\varepsilon\in(0,1]$ set
$x^\varepsilon := x+\varepsilon(y-x)$ and
\begin{equation*}
  q(\varepsilon) := \frac{\phi(x^\varepsilon)-\phi(x)}{\varepsilon}\in(-\infty,+\infty].
\end{equation*}
Then $q$ is nondecreasing on $(0,1]$.
\end{lemma}

\begin{proof}
Let $0<\varepsilon_1<\varepsilon_2\le 1$. If $\phi(x^{\varepsilon_2})=+\infty$ there is
nothing to prove. Otherwise set $\theta:=\varepsilon_1/\varepsilon_2\in(0,1)$. Then
\[
  x^{\varepsilon_1} = x + \theta \varepsilon_2 (y-x) = (1-\theta) x + \theta x^{\varepsilon_2}.
\]
By convexity of $\phi$,
\[
  \phi(x^{\varepsilon_1}) \le (1-\theta)\phi(x) + \theta \phi(x^{\varepsilon_2}).
\]
Subtracting $\phi(x)$ gives
\[
  \phi(x^{\varepsilon_1})-\phi(x) \le \frac{\varepsilon_1}{\varepsilon_2}\bigl(\phi(x^{\varepsilon_2})-\phi(x)\bigr),
\]
and dividing by $\varepsilon_1>0$ yields $q(\varepsilon_1)\le q(\varepsilon_2)$.
\end{proof}

\begin{lemma}[First variations of the regularizations] \label{lemma:first-variation}
For any $m, \mu \in \mathcal{P}(\Omega)$ such that $\varphi(m), \varphi(\mu)  <+\infty$,  the first variation \eqref{eq:first-variation-varphi} is well-defined and 
    \begin{align*}
        \delta \mathsf{H}[m](\mu-m) & = \int_\Omega \ln(\rho_m) \dd (\mu-m), \\
        \delta \mathsf{I}[m](\mu-m) & = \int_{\Omega} \left( -( \rho_\mu - \rho_{m}) |z_m|^2 + 2 \nabla (\rho_\mu - \rho_{m}) \cdot  z_m \right) \dd x,\\
        \delta \mathsf{J}_p[m](\mu-m) & = \int_\Omega |\rho_m|^{p-1} \dd (\mu-m),
    \end{align*}
    where $\rho_m \dd x= \dd m$, $\rho_\mu \dd x= \dd \mu$ and $z_m \colon \Omega \to \mathbb{R}^d$ is a measurable field defined as 
\begin{equation} \label{def:measurable-field}
z_{m}(x) = \begin{cases} 2 \frac{\nabla \rho_m (x)}{\rho_{m} (x)},  & \rho_{m}(x) > 0, \\
    0, & \rho_{m}(x) = 0, \nabla \rho_m(x) = 0.
    \end{cases}
\end{equation}
\end{lemma}

\begin{proof}
    Let $m, \mu \in \bar{\mathcal{P}}_V(\Omega)$ such that $\varphi(m), \varphi(\mu)  <+\infty$. For any $\varepsilon \in (0,1]$, we denote 
    \begin{equation*}
        m^\varepsilon = m + \varepsilon(\mu - m), \quad \rho_m^\varepsilon = \rho_m + \varepsilon(\rho_\mu - \rho_m).
    \end{equation*}

    \noindent \textit{Step 1: Entropic case.} We have that 
\begin{align*}
\frac{1}{\varepsilon}\left(\mathsf{H}(m^\varepsilon) - \mathsf{H}(m) \right) = \frac{1}{\varepsilon} \int_{\Omega} \left(\rho_m^\varepsilon
\log (\rho_m^\varepsilon) - \rho_m \log \rho_m \right) \dd x.
\end{align*}
By Lemma \ref{lem:mono}, convexity of the function $\Omega \ni x \mapsto x \ln x$ ensures that the mapping 
\begin{equation*}
[0,1] \ni \varepsilon \mapsto \frac{1}{\varepsilon}\left( \rho_m^\varepsilon
\log (\rho_m^\varepsilon) \dd x
- \int_{\Omega} \rho_m \log \rho_m\right),
\end{equation*}
is monotone increasing. Then 
\begin{equation*}
\left| \frac{1}{\varepsilon}\left(\rho_m^\varepsilon
\log (\rho_m^\varepsilon) - \rho_m \log \rho_m \right) \right| \leq \left| \rho_\mu
\log (\rho_\mu) \right| + \left|\rho_m \log \rho_m \right|.
\end{equation*}
Using that the entropy of $\rho_m$ and $\rho_\mu$ are finite, the dominated convergence theorem yields
\begin{align*}
\lim_{\varepsilon \to 0} \frac{1}{\varepsilon}\left(\mathsf{H}(m^\varepsilon) - \mathsf{H}(m) \right) = \int_{\Omega} \ln(\rho_{m}) \dd (\mu - m).
\end{align*}

\noindent \textit{Step 2: Fisher information.}
Consider the perspective function $\Phi \colon \mathbb{R}_+ \times \mathbb{R}^d \to \mathbb{R}$
\begin{equation*}
\Phi(a,b)
=
\begin{cases}
\dfrac{|b|^2}{a}, & a>0,\\
0, & a=0,\ b=0,\\
+\infty, & a=0,\ b\neq0.
\end{cases}
\end{equation*}
Then the Fisher information writes 
\begin{equation*}
\mathsf{I}(m)
:=
\int_{\Omega} \Phi(\rho_m(x),\nabla \rho_m(x))\dd x.
\end{equation*}
Hence
\begin{align*}
\frac{1}{\varepsilon}\left(\mathsf{I}(m^\varepsilon) - \mathsf{I}(m) \right) = \frac{1}{\varepsilon} \int_{\Omega} \left(\Phi(\rho^\varepsilon_m(x),\nabla \rho^\varepsilon_m(x)) - \Phi(\rho_m(x),\nabla \rho_m(x)) \right) \dd x.
\end{align*}

The dual of the perspective function is given by 
\begin{equation*}
\Phi^{\star}(y,z) = \chi_{K}(y,z), \quad K \coloneqq \left\{(y,z) \in \mathbb{R} \times \mathbb{R}^d, \; y + \frac{|z|^2}{4} \leq 0 \right\},
\end{equation*}
where $\chi_K \colon \mathbb{R} \times \mathbb{R}^d \to [0,+\infty]$ is the indicator function of the set $K$.
The function $\Phi$ is equal to its bidual since it is lower-semicontinuous and convex. Thus
\begin{align*}
\Phi(a,b) = \Phi^{\star \star}(a,b) & = \sup_{(y,z) \in K} \left\{a y + b \cdot z \right\} \\
& = \sup_{z \in \mathbb{R}^d} \left\{- a \frac{|z|^2}{4} + b \cdot z \right\}.
\end{align*}
The supremum is reached for 
\begin{equation*}
    \argmax_{z \in \mathbb{R}^d} \left\{- a \frac{|z|^2}{4} + b \cdot z \right\} = \begin{cases}\frac{2 b}{a},  & a>0, \\
    \mathbb{R}^d, & a = 0, b = 0,\\ 
    \emptyset , & a = 0, b \neq 0.
    \end{cases}
\end{equation*}
The vector $z_\mu(x)$ (recalling \eqref{def:measurable-field}) belongs to the latter maximal argument when $a = \rho_{\mu}(x)$ and $b = \nabla \rho_\mu(x)$ pointwise. Thus
\begin{align} \nonumber
\lim_{\varepsilon \to 0} \frac{1}{\varepsilon}\left(\Phi(\rho^\varepsilon_m(x),\nabla \rho^\varepsilon_m(x)) - \Phi(\rho_m(x),\nabla \rho_m(x)) \right) \\ = -( \rho_m(x) - \rho_{\mu}(x)) |z_\mu(x)|^2 + 2 \nabla (\rho_m(x) - \rho_{\mu}(x)) \cdot  z_\mu(x). \label{eq:pointwise-first-var-fisher}
\end{align}

By Lemma \ref{lem:mono} again, the convexity of $\Phi$ ensures that the mapping 
\begin{equation*}
[0,1] \ni \varepsilon \mapsto \frac{1}{\varepsilon}\left(\Phi(\rho^\varepsilon_m(x),\nabla \rho^\varepsilon_m(x)) - \Phi(\rho_m(x),\nabla \rho_m(x)) \right),
\end{equation*}
is monotone increasing pointwise. Then using that 
\begin{align*}
    \frac{1}{\varepsilon}\left|\Phi(\rho^\varepsilon_m(x),\nabla \rho^\varepsilon_m(x)) - \Phi(\rho_m(x),\nabla \rho_m(x)) \right| \\
    \leq |\Phi(\rho_\mu(x),\nabla \rho_\mu(x))| + |\Phi(\rho_m(x),\nabla \rho_m(x))|
\end{align*}
and that the Fisher information of $m$ and $\mu$ are finite, the dominated convergence theorem together with \eqref{eq:pointwise-first-var-fisher} yields that 
\begin{align*}
    \delta\mathsf{I}[m](\mu-m)  & \coloneqq \lim_{\varepsilon \to 0} \frac{1}{\varepsilon} \int_{\Omega} \left(\Phi(\rho^\varepsilon_m(x),\nabla \rho^\varepsilon_m(x)) - \Phi(\rho_m(x),\nabla \rho_m(x)) \right) \dd x\\
    & = 
\int_{\Omega} \left( -( \rho_\mu - \rho_{m}) |z_m|^2 + 2 \nabla (\rho_\mu - \rho_{m}) \cdot  z_m \right) \dd x.
\end{align*}

\noindent \textit{Step 3: $L^p$ norm.} 
The $L^p$ case follows by analogous arguments to the entropic case. 
\end{proof}

\section{Existence and uniqueness of the positive ground state} \label{appendix:positive-ground-state}

This section is dedicated to the characterization of the positive ground state, appearing in the analysis of the semi-linear problem \eqref{def:mathcal-E}.

\begin{theorem}[Positive ground-state characterization]\label{thm:semi-spectral}
Consider the case $\Omega=\mathbb{R}^d$ and assume that $V$ is bounded
below and coercive. Let
\begin{equation} \label{def:lambda}
    \lambda
    \coloneqq
    \inf_{u\in\mathcal A}\mathcal Q(u).
\end{equation}
Then the equation
\begin{equation} \label{def:u}
    (-4\Delta+V)u=\lambda u,
\end{equation}
admits a unique strong solution $u\in (\mathcal A \cap H^1(\mathbb{R}^d))$ which is strictly positive
almost everywhere.
\end{theorem}

\begin{proof}
    The proof is divided into three steps. 

\medskip
\noindent\textit{Step 1: Self-adjoint realization and compact resolvent.}
Since $V$ is bounded below, we may choose $\lambda_0\in\mathbb{R}$ such that
\begin{equation*}
    V(x)-\lambda_0\geq 1,
    \quad x\in\mathbb{R}^d.
\end{equation*}
Recall that $\mathcal{Q}$ is defined in \eqref{pb:Q-u},
\begin{equation*}
    \mathcal Q(u)
    =
    4\|\nabla u\|_{L^2(\Omega)}^2
    +
    \int_\Omega V u^2\mathrm dx.
\end{equation*}
Consider the form domain
\begin{equation*}
    D
    \coloneqq
    \left\{
        u\in H^1(\Omega):
        \int_{\Omega}(V(x) - \lambda_0)u(x)^2\mathrm{d}x< + \infty
    \right\}.
\end{equation*}
We introduce the shifted bilinear form
\begin{equation*}
    a_{\lambda_0}[u,v]
    =
    4\int_{\Omega}\nabla u\cdot\nabla v\mathrm{d}x
    +
    \int_{\Omega}
    (V-\lambda_0)uv\mathrm{d}x.
\end{equation*}
Since $V-\lambda_0\geq1$, we have
\begin{equation}
\begin{aligned}
    a_{\lambda_0}[u,u]
    &=
    4\|\nabla u\|_{L^2(\Omega)}^2
    +
    \int_{\Omega}
    (V-\lambda_0)u^2\mathrm{d}x
    \\
    &\geq
    4\|\nabla u\|_{L^2(\Omega)}^2
    +
    \|u\|_{L^2(\Omega)}^2
    \\
    &\geq
    \|u\|_{H^1(\Omega)}^2.
\end{aligned} \label{ineq:H1-form-norm}
\end{equation}
Thus $a_{\lambda_0}$ is coercive on $D$. 
Moreover, $u \mapsto a_{\lambda_0}(u,u)$ is closed on $D$.
Indeed, if $(u_n)_{n\in\mathbb{N}}$ is a Cauchy sequence for the
norm induced by $a_{\lambda_0}$, then it is Cauchy both in
$H^1(\Omega)$ and in $L^2((V-\lambda_0)\mathrm{d}x)$.
Completeness of these spaces yields a limit
$u\in D$, and $u_n\to u$ as $n \to +\infty$ for the norm induced by $a_{\lambda_0}$.
By the representation theorem \cite[Theorem VIII.15]{reed-simon-I} for closed, semibounded quadratic forms,
the form $a_{\lambda_0}$ defines an  operator $H$, i.e. $a_{\lambda_0}[u,v] = \langle H u ,v\rangle_{L^2(\Omega)}$ on
$L^2(\Omega)$, self-adjoint and formally given by
\begin{equation*}
    H=-4\Delta+V.
\end{equation*}

By coercivity of $a_{\lambda_0}$ again, for every
$f\in L^2(\Omega)$, Lax--Milgram's theorem gives a unique
$u\in D$ satisfying
\begin{equation*}
    a_{\lambda_0}[u,v]
    =
    \langle f,v\rangle_{L^2(\Omega)},
    \quad
    \text{for every }v\in D.
\end{equation*}
We denote this solution by
\begin{equation*}
    u=R_{\lambda_0}f.
\end{equation*}
Thus
\begin{equation*}
    R_{\lambda_0}
    =
    (H-\lambda_0)^{-1}.
\end{equation*}

Taking $v=u$ and using the coercivity estimate above, we obtain
\begin{align*}
    \|R_{\lambda_0}f\|_{H^1(\Omega)}^2
    &\leq
    a_{\lambda_0}[R_{\lambda_0}f,R_{\lambda_0}f]
    \nonumber\\
    &=
    \langle f,R_{\lambda_0}f\rangle_{L^2(\Omega)}
    \nonumber\\
    &\leq
    \|f\|_{L^2(\Omega)}
    \|R_{\lambda_0}f\|_{L^2(\Omega)}
    \nonumber\\
    &\leq
    \|f\|_{L^2(\Omega)}
    \|R_{\lambda_0}f\|_{H^1(\Omega)}.
\end{align*}
Consequently,
\begin{equation} \label{ineq:resolvent-estim}
    \|R_{\lambda_0}f\|_{L^2(\Omega)} \leq \|R_{\lambda_0}f\|_{H^1(\Omega)}
    \leq
    \|f\|_{L^2(\Omega)},
\end{equation}
so that $R_{\lambda_0}$ is bounded on $L^2(\Omega)$.
Moreover, $R_{\lambda_0}$ is self-adjoint. Indeed, if
\begin{equation*}
    u=R_{\lambda_0}f,
    \quad
    v=R_{\lambda_0}g,
\end{equation*}
then
\begin{equation*}
    \langle R_{\lambda_0}f,g\rangle_{L^2}
    =
    a_{\lambda_0}[u,v]
    =
    a_{\lambda_0}[v,u]
    =
    \langle f,R_{\lambda_0}g\rangle_{L^2}.
\end{equation*}

We now turn to the compactness of the resolvent operator. First we prove that the embedding
\begin{equation*}
    D \hookrightarrow L^2(\mathbb{R}^d)
\end{equation*}
is compact.
Let $(u_n)_{n\in\mathbb{N}}$ be a sequence bounded in the form norm, that is to say there exists $C>0$ such that
\begin{equation} \label{ineq:Q-bounded}
    \mathcal{Q}(u_n) \leq C,
    \quad
    \text{for every } n\in\mathbb{N}.
\end{equation}
By \eqref{ineq:H1-form-norm}, we have that 
\begin{equation*}
    \mathcal{Q}(u_n)-\lambda_0\|u_n\|_{L^2(\mathbb{R}^d)}^2 \geq \|u_n\|_{H^1(\mathbb{R}^d)}^2.
\end{equation*}
Combining the two last inequalities, it follows that $(u_n)_{n\in\mathbb{N}}$ is bounded in
$H^1(\mathbb{R}^d)$. 
On the one hand, by definition of $\mathcal{Q}$ and \eqref{ineq:Q-bounded}, 
\begin{equation*}
    \int_{\mathbb{R}^d}
        (V-\lambda_0)u_n^2\mathrm{d}x
    \leq C,
    \quad
    \text{for every } n\in\mathbb{N}.
\end{equation*}
Let $\varepsilon>0$. Since $V$ is coercive, by definition there exists $R>0$ such that
\begin{equation*}
    V(x)-\lambda_0
    \geq
    \frac{4C}{\varepsilon^2}
    \quad
    \text{for every } |x|\geq R.
\end{equation*}
Consequently, denoting $B_R$ the centered ball of radius $R>0$ of $\mathbb{R}^d$,
\begin{equation*}
    \int_{\mathbb{R}^d\setminus B_R}
        u_n^2\mathrm{d}x \leq
    \frac{\varepsilon^2}{4C}
    \int_{\mathbb{R}^d\setminus B_R}
        (V-\lambda_0)u_n^2\mathrm{d}x \leq
    \frac{\varepsilon^2}{4}.
\end{equation*}
Thus,
\begin{equation} \label{ineq:uniform-integrability}
    \sup_{n\in\mathbb{N}}
    \int_{\mathbb{R}^d\setminus B_R}
        u_n^2 \mathrm{d}x
    \leq
    \frac{\varepsilon^2}{4}.
\end{equation}
On the other hand, $(u_n)_{n\in\mathbb{N}}$ is bounded in
$H^1(\mathbb{R}^d)$, and therefore its restriction to $B_R$ forms a
bounded sequence in $H^1(B_R)$. By the Rellich--Kondrachov compactness
theorem,
\begin{equation*}
    H^1(B_R)\hookrightarrow L^2(B_R)
\end{equation*}
compactly. Hence, there exist a subsequence, still denoted by
$(u_n)_{n\in\mathbb{N}}$, and some $u\in L^2(B_R)$ such that
\begin{equation*}
    \lim_{n \to +\infty} u_n = u,
\end{equation*}
strongly in $L^2(B_R)$.
In particular, $(u_n)_{n\in\mathbb{N}}$ is a Cauchy sequence in
$L^2(B_R)$. Thus, for $n,m$ sufficiently large,
\begin{equation*}
    \|u_n-u_m\|_{L^2(B_R)}
    \leq \varepsilon.
\end{equation*}
Furthermore, invoking \eqref{ineq:uniform-integrability},
\begin{equation*}
\begin{aligned}
    \|u_n-u_m\|_{L^2(\mathbb{R}^d\setminus B_R)}^2
    &\leq
    2\|u_n\|_{L^2(\mathbb{R}^d\setminus B_R)}^2
    +
    2\|u_m\|_{L^2(\mathbb{R}^d\setminus B_R)}^2 \\
    &\leq
    \varepsilon^2.
\end{aligned}
\end{equation*}

Therefore, combining the two last inequalities, for $n,m$ sufficiently large
\begin{equation*}
\begin{aligned}
    \|u_n-u_m\|_{L^2(\mathbb{R}^d)}^2
    &=
    \|u_n-u_m\|_{L^2(B_R)}^2
    +
    \|u_n-u_m\|_{L^2(\mathbb{R}^d\setminus B_R)}^2 \\
    &\leq
    2\varepsilon^2.
\end{aligned}
\end{equation*}
Hence $(u_n)_{n\in\mathbb{N}}$ is a Cauchy sequence in
$L^2(\mathbb{R}^d)$. Since $L^2(\mathbb{R}^d)$ is complete, it
converges strongly in $L^2(\mathbb{R}^d)$.
We have thus proved that every sequence bounded in $D$ for the form
norm admits a subsequence converging strongly in $L^2(\mathbb{R}^d)$.
Consequently, the embedding
\begin{equation} \label{eq:compact-embedding}
    D\hookrightarrow L^2(\mathbb{R}^d)
\end{equation}
is compact.

We now prove that $R_{\lambda_0}$ is compact.  Equivalently to \eqref{eq:compact-embedding}, the sublevel sets
\begin{equation*}
    \text{Sub}_C \coloneqq \left\{
        u\in D, \mathcal{Q}(u)\leq C
    \right\}
\end{equation*}
are relatively compact in $L^2(\mathbb{R}^d)$ for every $C>0$.
Let $(f_n)_{n\in\mathbb{N}}$ be a bounded sequence in
$L^2(\mathbb{R}^d)$ and set
\begin{equation*}
    u_n=R_{\lambda_0}f_n,
    \quad \text{for every } n\in\mathbb{N}.
\end{equation*}
By the resolvent estimate \eqref{ineq:resolvent-estim}, $(u_n)_{n\in\mathbb{N}}$ is bounded in $L^2(\mathbb{R}^d)$. Furthermore,
\begin{equation*}
    \mathcal{Q}(u_n)
    =
    \lambda_0\|u_n\|_{L^2(\mathbb{R}^d)}^2
    +
    \langle f_n,u_n\rangle_{L^2(\mathbb{R}^d)}.
\end{equation*}
Since both $(f_n)_{n\in\mathbb{N}}$ and
$(u_n)_{n\in\mathbb{N}}$ are bounded in $L^2(\mathbb{R}^d)$, the sequence
$(\mathcal{Q}(u_n))_{n\in\mathbb{N}}$ is bounded from above. Hence
$(u_n)_{n\in\mathbb{N}}$ belongs to a $\text{Sub}_C$ for some $C>0$ large enough, which is relatively compact. It follows that $(u_n)_{n\in\mathbb{N}}$ admits a convergent
subsequence in $L^2(\mathbb{R}^d)$. 
Therefore,
\begin{equation*}
    R_{\lambda_0}:L^2(\mathbb{R}^d) \to L^2(\mathbb{R}^d)
\end{equation*}
is compact.

Thus $H$ is self-adjoint, bounded below, and has compact resolvent.

\medskip
\noindent\textit{Step 2: Spectral decomposition and identification of the
ground-state energy.}
Since $R_{\lambda_0}$ is compact and self-adjoint, the spectral theorem
for compact self-adjoint operators \cite{brezis}[Theorem 6.11]
yields an orthonormal basis $(\phi_n)_{n\in\mathbb{N}}$ of
$L^2(\mathbb{R}^d)$ consisting of eigenfunctions of $R_{\lambda_0}$.
Thus
\begin{equation} \label{eq:eigenvalue-R-lambda-0}
    R_{\lambda_0}\phi_n
    =
    \alpha_n\phi_n,
    \quad
    \text{for every } n\in\mathbb{N},
\end{equation}
where $(\alpha_n)_{n\in \mathbb{N}}$ is the sequence of all distinct nonzero eigenvalues of $R_{\lambda_0}$.
Furthermore,
\begin{equation*}
    \langle R_{\lambda_0}f,f\rangle_{L^2}
    =
    a_{\lambda_0}
    [R_{\lambda_0}f,R_{\lambda_0}f]
    \geq0,
\end{equation*}
so $R_{\lambda_0}$ is a positive operator. Consequently,
\begin{equation*}
    \alpha_n\geq0,
    \quad n\in\mathbb{N}.
\end{equation*}
The operator $R_{\lambda_0}$ is also injective. Indeed, if
$R_{\lambda_0}f=0$, then
\begin{equation*}
    \langle f,v\rangle_{L^2}=0
    \quad
    \text{for every }v\in D.
\end{equation*}
Since $D$ is dense in $L^2(\mathbb{R}^d)$, we obtain $f=0$.
Therefore $0$ is not an eigenvalue of $R_{\lambda_0}$ and
\begin{equation*}
    \alpha_n>0,
    \quad \text{for every } n\in\mathbb{N}.
\end{equation*}
We may therefore order the eigenvalues so that
\begin{equation*}
    \alpha_0\geq\alpha_1\geq\cdots>0,
    \quad
    \lim_{n\to\infty}\alpha_n=0.
\end{equation*}
Since
\begin{equation*}
    R_{\lambda_0}=(H-\lambda_0)^{-1},
\end{equation*}
the eigenvalue equation for $R_{\lambda_0}$ \eqref{eq:eigenvalue-R-lambda-0} implies 
\begin{equation*}
    H\phi_n
    =
    \left(
        \lambda_0+\frac{1}{\alpha_n}
    \right)\phi_n,
    \quad
    \text{for every } n\in\mathbb{N}.
\end{equation*}
Define
\begin{equation*}
    \beta_n
    \coloneqq
    \lambda_0+\frac{1}{\alpha_n},
    \quad
    \text{for every } n\in\mathbb{N}.
\end{equation*}
Then
\begin{equation} \label{eq:spectral-H}
    H\phi_n=\beta_n\phi_n,
    \quad
    \text{for every } n\in\mathbb{N},
\end{equation}
and 
\begin{equation*}
    \beta_0\leq\beta_1\leq\cdots,
    \quad
    \lim_{n\to\infty}\beta_n=+\infty.
\end{equation*}
Since $\phi_0\in D(H)\subset D$ and
$\|\phi_0\|_{L^2(\mathbb{R}^d)}=1$, we have
\begin{equation*}
    \mathcal{Q}(\phi_0)
    =
    \langle H\phi_0,\phi_0\rangle_{L^2}
    =
    \beta_0.
\end{equation*}
Therefore,
\begin{equation*}
    \lambda\leq\beta_0.
\end{equation*}
Conversely, let $u\in D$ with $\|u\|_{L^2(\mathbb{R}^d)}=1$. Since
$(\phi_n)_{n\in\mathbb{N}}$ is an orthonormal basis of
$L^2(\mathbb{R}^d)$, there exists a sequence
$(c_n)_{n\in\mathbb{N}}\subset\mathbb{\mathbb{R}}$ such that
\begin{equation*}
    u
    =
    \sum_{n\in\mathbb{N}}c_n\phi_n,
    \quad
    \sum_{n\in\mathbb{N}}|c_n|^2=1.
\end{equation*}
The spectral representation \eqref{eq:spectral-H} of $H$  gives
\begin{equation*}
    \mathcal{Q}(u)
    =
    \langle H u, u\rangle_{L^2(\mathbb{R}^d)}
    =
    \sum_{n\in\mathbb{N}}\beta_n|c_n|^2
    \geq
    \beta_0
    \sum_{n\in\mathbb{N}}|c_n|^2
    =
    \beta_0.
\end{equation*}
Taking the infimum over $u\in\mathcal A$ in the last inequality yields $\lambda\geq\beta_0$.
Hence
\begin{equation*}
    \lambda=\beta_0
\end{equation*}
and
\begin{equation*}
    H\phi_0=\lambda\phi_0,
    \quad
    \|\phi_0\|_{L^2}=1.
\end{equation*}

\medskip
\noindent\textit{Step 3: Positivity and simplicity of the ground state.}
For $t>0$, consider the semigroup
\begin{equation*}
    T_t=e^{-tH}.
\end{equation*}
Since $H$ is self-adjoint and bounded below, $(T_t)_{t\geq0}$ is a
strongly continuous self-adjoint semigroup on $L^2(\mathbb{R}^d)$.
Moreover, by functional calculus,
\begin{equation*}
    T_t\phi_n
    =
    e^{-t\beta_n}\phi_n,
    \quad
    \text{for every } n\in\mathbb{N}.
\end{equation*}
Since $\beta_n\to+\infty$, we have
\begin{equation*}
    e^{-t\beta_n}\to 0
    \quad
    \text{as }n\to\infty.
\end{equation*}
Thus $T_t$ is compact for every $t>0$.

Under the present assumptions on $V$, the Feynman--Kac formula gives
\begin{equation*}
    T_tf(x)
    =
    \mathbb{E}\left[
        \exp\left(
            -\int_0^t V(X_s^x)\mathrm{d}s
        \right)
        f(X_t^x)
    \right],
\end{equation*}
where $X_t^x=x+\sqrt{8}B_t$ and $(B_t)_{t \geq 0}$ is a Brownian motion. 
The factor $\sqrt{8}$ is due to the coefficient $4$ in front of the
Laplacian, since the generator of $(\sqrt{8}B_t)_{t\geq0}$ is
$4\Delta$.

The Feynman--Kac representation shows that $(T_t)_{t\geq0}$ is
positivity preserving. Moreover, since the transition density of
$X_t^x$ is strictly positive and the Feynman--Kac weight is strictly
positive, the semigroup is positivity improving: if
$f\geq0$ and $f\not\equiv0$, then
\begin{equation*}
    T_tf>0
    \quad
    \text{almost everywhere in }\mathbb{R}^d.
\end{equation*}

We denote the resolvent set 
\begin{equation*}
    \rho(H) = \{ \gamma \in \mathbb{R}, (H -\gamma I) \text{ is bijective from } L^2(\mathbb{R}^d) \to  L^2(\mathbb{R}^d) \}
\end{equation*}
and the spectrum $\sigma(H) = \mathbb{R} \setminus \rho(H)$.
Since $\lambda=\inf\sigma(H)$ is an eigenvalue, the
Perron--Frobenius theorem for positivity-improving Schrödinger
semigroups \cite[Theorem~XIII.44]{reed-simon-IV} implies that
$\lambda$ is a simple eigenvalue and that a corresponding eigenfunction
can be chosen strictly positive almost everywhere.

Therefore,
\begin{equation*}
    \dim\ker(H-\lambda I)=1,
\end{equation*}
and there exists $\phi_0\in D(H)$ such that
\begin{equation*}
    H\phi_0=\lambda\phi_0,
    \quad
    \phi_0>0
    \quad\text{almost everywhere}.
\end{equation*}
After normalization in $L^2(\mathbb{R}^d)$, the eigenfunction is unique
up to multiplication by a scalar of modulus one. Choosing the positive
representative yields a unique element of $\mathcal A$ satisfying
\[
    Hu=\lambda u.
\]
This concludes the proof.
\end{proof}

\begin{lemma}[Log concavity of the solution ($\Omega = \mathbb{R}^d$ case)] \label{lem:Bakry-emery}
    Let $(\lambda,u) \in \mathbb{R} \times (\mathcal{A} \cap H^1(\mathbb{R}^d))$ be the strong solution to \eqref{def:lambda}-\eqref{def:u}.
Then there exists a potential $U$ such that 
\begin{equation*}
    u^2 \dd x = e^{- U} \dd x.
\end{equation*}
Let $V \in C^{k-1,1}_{loc}(\mathbb{R}^d)$ with $k>d/2$. Assume that there exists $c>0$ such that $D^2 V \succcurlyeq c I_d$. Then $u$ satisfies the Bakry-Emery condition: there exists $c'>0$ such that $D^2 U \succcurlyeq c' I_d$.
\end{lemma}
The condition $k>d/2$ is automatically satisfied for $d = 1$.
Indeed, by Theorem \cite[10.4]{rockafellar1970convex}, any convex function is locally Lipschitz and thus locally H{\"o}lder continuous (i.e. $C^{k-1,1}_{loc}(\mathbb{R}^d)$ with $k = 1$).

\begin{proof}
    \textit{Step 1: Regularity of $u$.}
    Using that $u \in H^1(\mathbb{R}^d)$ and $V \in C^{k-1,1}_{loc}(\mathbb{R}^d)$, 
    Theorem \cite[Theorem 8.10]{gilbarg1998elliptic} yields that $u \in H^{k+2}_{loc}(\mathbb{R}^d)$. Since $k>d/2$, we have by Sobolev embedding theorem that $u \in C^2_{loc}(\mathbb{R}^d)$.

\noindent \textit{Step 2: Definition of $U$.} 
First, since $u>0$ almost everywhere by Theorem \ref{thm:semi-spectral} and $u$ is continuous,
$u\geq0$ everywhere. Let $L\coloneqq4\Delta-(V-\lambda)_+$, whose zero-order coefficient is
nonpositive and locally bounded. By \eqref{def:u}, $4\Delta u=(V-\lambda)u$, hence
\begin{equation*}
    Lu=4\Delta u-(V-\lambda)_+u=-(V-\lambda)_-u\leq0 .
\end{equation*}
Assume by contradiction that $u(x_0)=0$ for some $x_0\in\mathbb{R}^d$. Since $u\geq0$, $x_0$ is an interior
minimum point of $u$ with nonpositive value. As $\mathbb{R}^d$ is connected, the strong maximum principle
\cite[Thm~3.5]{gilbarg1998elliptic} implies that $u$ is constant, hence $u\equiv0$, which contradicts
$\|u\|_{L^2(\mathbb{R}^d)}=1$. Therefore $u>0$ everywhere.

Hence, we can define $U = - 2 \ln u \in C^2_{loc}(\mathbb{R}^d)$ and 
\begin{equation*}
u^2 \dd x = e^{-U} \dd x.
\end{equation*}
By definition of $U$, we have that 
\begin{equation*}
\nabla u = - \frac{1}{2} u \nabla U, \quad \Delta u = u \left(\frac{1}{4} |\nabla U|^2 - \frac{1}{2} \Delta U  \right).
\end{equation*}
Plugging into \eqref{def:u} and dividing both sides by $u$, which is striclty positive, yields 
\begin{equation} \label{def:U}
    - 2 \Delta U + |\nabla U|^2  = V - \lambda. 
\end{equation}
To derive the desired result, we study the long-time behavior of the Hessian matrix of the value function of a related stochastic control problem.

\noindent \textit{Step 3: Strong convexity of the dynamical value function.} 
Let $T \geq 1$ be a time horizon and $(\mathcal{O}, \mathcal{F}, \mathbb{P})$ be a probability space equipped with a $d$-dimensional Brownian motion $(B_t)_{t \in [0,T]}$.  The $\mathbb{P}$-complete filtration generated by $(B_t)_{t \in [0,T]}$ is denoted $\mathbb{F} = (\mathcal{F}_t)_{t \in [0,T]}$.
Consider the stochastic control problem
\begin{equation*}
\inf_{\alpha \in L^2(\mathbb{F};\mathbb{R}^d)} J_T(\alpha,x) \coloneqq \mathbb{E}_\mathbb{P} \left[ \int_0^T\left( \frac{1}{4}|\alpha_s|^2 + V(X_s)  \right)\dd s \right],
\end{equation*}
where $X_t = x + \int_0^t \alpha_s \dd s + 2 B_t$ at time $t \in [0,T]$, given an initial position $x \in \mathbb{R}^d$. We further define the value function 
\begin{equation*}
v(T,x) = \inf_{\alpha \in L^2(\mathbb{F};\mathbb{R}^d)} J_T(\alpha,x).
\end{equation*}
The idea is to justify that the value function is uniformly (in time) strongly convex with respect to its second variable and show that its limit converges to the solution of the ergodic HJB equation \eqref{def:U}.

Let $\theta \in [0,1]$, $x^1,x^2 \in \mathbb{R}^d$ and $\alpha^1,\alpha^2 \in L^2(\mathbb{F};\mathbb{R}^d)$ such that 
\begin{equation*}
    J_T(\alpha^1,x^1) <+\infty, \quad  J_T(\alpha^2,x^2) <+\infty.
\end{equation*}
We denote 
\begin{equation*}
x^\theta = \theta x^1 + (1-\theta) x^2, \quad \alpha^\theta = \theta \alpha^1 + (1-\theta)\alpha^2.
\end{equation*}
Let $(X^1_t)_{t \in [0,T]}$, $(X^2_t)_{t \in [0,T]}$ and $(X^{\theta}_t)_{t \in [0,T]}$ denote the solution to 
\begin{align*}
    X^1_t & = x^1  + \int_0^t \alpha^1_s \dd s + 2 B_t, \\
    X^2_t &=  x^2 + \int_0^t \alpha^2_s \dd s + 2 B_t, \\
X^\theta_t & = x^\theta + \int_0^t \alpha_s^\theta \dd s + 2 B_t.
\end{align*}
By linearity of the state equation (the noise is the same), $X^\theta = \theta X^1 + (1-\theta)X^2$.
    The strong convexity of $V$ and the identity
    \begin{equation*}
    \theta|a|^2+(1-\theta)|b|^2-|\theta a+(1-\theta)b|^2 = \theta(1-\theta)|a-b|^2
    \end{equation*}
     give
    \begin{align*}
        V(X^\theta_s) &\leq \theta V(X^1_s) + (1-\theta)V(X^2_s) - \frac{c}{2}\theta(1-\theta)|X^1_s-X^2_s|^2, \\
        \frac14|\alpha^\theta_s|^2 &= \theta\frac14|\alpha^1_s|^2 + (1-\theta)\frac14|\alpha^2_s|^2
            - \frac14\theta(1-\theta)|\alpha^1_s-\alpha^2_s|^2.
    \end{align*}
    Setting $\kappa \coloneqq \min\{c/2,1/4\} = c'$ and integrating, we get
    \begin{align} \label{ineq:convex-J}
        J_T(\alpha^\theta,x^\theta) \leq & \theta J_T(\alpha^1,x^1) + (1-\theta)J_T(\alpha^2,x^2) \\
        & 
        - \kappa\theta(1-\theta)\,\mathbb{E}\int_0^T\left(|X^1_s-X^2_s|^2 + |\alpha^1_s-\alpha^2_s|^2\right)\dd s, \nonumber
    \end{align}
where $c' = \min\{c/2,1/4\}$. By Jensen inequality, we have for any $s \in [0,T]$
\begin{align*}
\frac{1}{2} |x^1 - x^2|^2 & \leq |X^1_s - X^2_s|^2 + \int_0^s \left |\alpha_u^1 - \alpha_u^2\right |^2 \dd u.
\end{align*}
First using that $\int_0^s \left |\alpha_u^1 - \alpha_u^2\right |^2 \dd u \leq \int_0^T \left |\alpha_u^1 - \alpha_u^2\right |^2 \dd u$ since $s \in [0,T]$, then integrating both sides and using that $T\geq1$ yields
\begin{equation} \label{ineq:x-X-alpha}
\frac{1}{2}|x^1 - x^2|^2 \leq \int_0^T |X^1_s - X^2_s|^2 \dd s + \int_0^T \left |\alpha_s^1 - \alpha_s^2\right |^2 \dd s.
\end{equation}
Combining \eqref{ineq:convex-J} and \eqref{ineq:x-X-alpha} yields 
\begin{equation*}
J_T(x^\theta,\alpha^\theta) \leq \theta J_T(x^1,\alpha^1) + (1-\theta) J_T(x^2,\alpha^2) - \frac{c'}{2}\theta(1-\theta) |x^1 - x^2|^2.
\end{equation*}
For any $\alpha^1,\alpha^2 \in L^2(\mathbb{F};\mathbb{R}^d)$ we have that 
\begin{equation*}
\inf_{\alpha \in L^2(\mathbb{F};\mathbb{R}^d)} J_T(x^\theta,\alpha)  \leq J_T(x^\theta,\alpha^\theta).
\end{equation*}
Combining the last inequality with \eqref{ineq:convex-J} and taking the infimum with respect to $\alpha^1,\alpha^2 \in L^2(\mathbb{F};\mathbb{R}^d)$ we have 
\begin{equation} \label{ineq:strong-convex-v}
v(T,x^\theta) \leq \theta v(T,x^1) + (1-\theta)v(T,x^2)  - \frac{c'}{2}\theta(1-\theta) |x^1 - x^2|^2.
\end{equation}
We thus conclude that $v$ is strongly convex with respect to its second variable, uniformly in time.

\noindent \textit{Step 4: Boué-Dupuis formula.}
Since $D^2V\succcurlyeq cI_d$, there exists $C_V>0$ such that
\begin{equation} \label{ineq:V-quadratic}
    V(x)\geq\frac c4|x|^2-C_V,\quad x\in\mathbb{R}^d.
\end{equation}
Consider
\begin{equation*}
\phi(t,x) = \mathbb{E}_{\mathbb{P}}\left[
        \exp\left(
-\int_0^{t} V(x+\sqrt{8}B_s)\mathrm{d}s
        \right)
    \right].
\end{equation*}
Since $V\geq -C_V$, we have $0<\phi(t,x)\leq e^{C_Vt}$.
Let us denote
\begin{equation*}
Z = \mathbb{E}_{\mathbb{P}}[e^{- F}], \quad F = \int_0^{t} V(x+\sqrt{8}B_s)\mathrm{d}s \geq -C_V t,
\end{equation*}
so that $Z=\phi(t,x)$.
Since $F$ is bounded from below, by \cite[Proposition 2.3]{budhiraja2019analysis} we have
\begin{equation} \label{eq:gibbs}
- \ln Z = \inf_{\mathbb{Q}} \left\{\mathsf{H}(\mathbb{Q}\vert \mathbb{P}) + \int F \dd \mathbb{Q} \right\},
\end{equation}
the infimum being attained at the Gibbs measure $\dd \mathbb{Q}^*= Z^{-1} e^{-F} \dd \mathbb{P}$, which has finite entropy.

We relate the right-hand side to the control problem. Let $B'_s \coloneqq B_{2s}/\sqrt2$, which is a Brownian motion for the filtration $\mathcal{F}'_s = \mathcal{F}_{2s}$.
Given $\alpha \in L^2(\mathbb{F};\mathbb{R}^d)$ on $[0,2t]$, set $\beta_s = 2\alpha_{2s}$. So
\begin{equation*}
\tfrac12 J_{2t}(\alpha,x)=\hat J_t(\beta,x)\coloneqq\mathbb{E}\left[\int_0^t\left(\tfrac1{16}|\beta_s|^2+V(X_s)\right)\dd s\right],
\quad X_s=x+\int_0^s\beta_u\dd u+\sqrt8 B'_s.
\end{equation*}
Hence $\hat v(t,x)\coloneqq\inf_\beta\hat J_t(\beta,x)=\frac12 v(2t,x)$, and we need to show $-\ln Z=\hat v(t,x)$.

We start with the inequality $-\ln Z\leq\hat v(t,x)$.
Let $\alpha$ be a control in $L^2(\mathbb{F};\mathbb{R}^d)$ with finite conditional entropy 
\begin{equation*}
\mathsf{H}(\mathbb{Q}_{\alpha} \vert \mathbb{P}) <+\infty, \quad \dd \mathbb{Q}_\alpha = \mathcal{E}_t\left( \frac{1}{\sqrt{8}} \int_0^{\cdot} \alpha_s \dd B_s \right) \dd \mathbb{P},
\end{equation*}
where $\mathcal{E}_t$ denotes the Dol\'eans-Dade exponential. The finite entropy condition is enough to ensure that the 
Dol\'eans-Dade exponential is a true martingale.
By Girsanov's theorem, $\tilde B\coloneqq B-\frac1{\sqrt8}\int_0^\cdot\alpha_s\dd s$ is a $\mathbb{Q}_\alpha$-Brownian motion, so
\begin{equation*}
x+\sqrt8B_s=x+\int_0^s\alpha_r\dd r+\sqrt8\tilde B_s
\end{equation*}
is the controlled process under $\mathbb{Q}_\alpha$. Moreover,
$\mathsf{H}(\mathbb{Q}_\alpha\vert\mathbb{P})=\frac12\mathbb{E}_{\mathbb{Q}_\alpha}\int_0^t\frac{|\alpha_s|^2}{8}\dd s$. Then, by \eqref{eq:gibbs},
\begin{align*}
- \ln Z & \leq  \mathsf{H}(\mathbb{Q}_\alpha \vert \mathbb{P}) + \int F \dd \mathbb{Q}_\alpha \\
& = \mathbb{E}_{\mathbb{Q}_\alpha}\left[ \frac{1}{16}\int_0^t |\alpha_s|^2 \dd s + \int_0^{t} V(x+\sqrt{8}B_s)\mathrm{d}s \right]
= \hat J_t(\alpha,x).
\end{align*}
Hence $-\ln Z\leq\hat v(t,x)$. 

We now show the reverse inequality. 
The Gibbs measure $\mathbb{Q}^*$ has finite entropy:
\begin{equation*}
\mathsf{H}(\mathbb{Q}^*\vert\mathbb{P})=-\mathbb{E}_{\mathbb{Q}^*}[F]-\ln Z< +\infty,
\end{equation*}
since $-C_Vt \leq Fe^{-F} <+\infty$ and hence $\mathbb{E}_{\mathbb{Q}^*}|F|<+\infty$.
By F{\"o}llmer representation of measures with finite entropy on the Wiener space \cite[Theorem 4]{lehec2013representation}, there exists an adapted
process $\theta^*$ such that $\dd\mathbb{Q}^*/\dd\mathbb{P}=\mathcal{E}_t(\int_0^{\cdot}\theta^* \dd B)$ and
$\mathsf{H}(\mathbb{Q}^*\vert\mathbb{P})=\frac12\mathbb{E}_{\mathbb{Q}^*}\int_0^t|\theta^*_s|^2\dd s$.
Setting $\alpha^*\coloneqq\sqrt8\,\theta^*$, we have $\mathbb{Q}^*=\mathbb{Q}_{\alpha^*}$ and
\begin{equation*}
\hat J_t(\alpha^*,x)=\mathsf{H}(\mathbb{Q}^*\vert\mathbb{P})+\mathbb{E}_{\mathbb{Q}^*}[F]=-\ln Z,
\end{equation*}
so $\hat v(t,x)\leq-\ln Z$. Hence
\begin{equation} \label{eq:v-phi}
    \phi(t,x)=e^{-v(2t,x)/2}\quad\text{for all }(t,x)\in[0,\infty)\times\mathbb{R}^d.
\end{equation}
In particular $\phi(t,\cdot)$ is continuous, because $v(2t,\cdot)$ is finite and strongly convex.

\noindent \textit{Step 5: Spectral theory and ergodic limit.} By spectral theory, \eqref{eq:v-phi} writes
\begin{equation} \label{eq:spectral-form-phi}
\phi(t) = T_t \mathds{1}, \quad T_t \coloneqq e^{-t H/2}
\end{equation}
where $\mathds{1}$ denotes the constant and unitary intial condition and  $e^{-t H/2}$ denotes the semi-group generated by $-H/2$ for any $t \in (0,T]$. 
The operator $H$ is studied in the proof of Theorem \ref{thm:semi-spectral}. It admits a sequence of non-decreasing eigenvalues $(\lambda_n)_{n \in \mathbb{N}}$ such that 
\begin{equation*}
\lambda \coloneqq \lambda_0 < \lambda_1
\end{equation*}
and a strictly positive ground state $\psi$ solution to $Hu = \lambda u$. Let $(\psi_n)_{n \in \mathbb{N}}$ be a sequence of eigenfunctions of $H$,
\begin{equation*}
H \psi_n = \lambda_n \psi_n, \quad \psi_0 = \psi.
\end{equation*}
Then for any $f \in L^2(\mathbb{R}^d)$ we have 
\begin{equation*}
f = \sum_{n = 0}^\infty \langle f, \psi_n \rangle \psi_n.
\end{equation*}
Applying the semi-group yields
\begin{equation*}
T_t f = \sum_{n = 0}^\infty e^{-\lambda_n t/2 }\langle f, \psi_n \rangle \psi_n.
\end{equation*}
Mutliplying both sides by $e^{\lambda t/2}$ yields
\begin{equation*}
e^{\lambda t/2} T_t f = \langle f, \psi_0 \rangle \psi_0 + \sum_{n = 1}^\infty e^{-(\lambda_n - \lambda) t/2 }\langle f, \psi_n \rangle \psi_n.
\end{equation*}
Using that $(\psi_n)_{n \in \mathbb{N}}$ forms an orthonormal basis of $L^2(\mathbb{R}^d)$, we have by Parseval equality 
\begin{align} \nonumber
\| e^{\lambda t/2} T_t f -\langle f, \psi_0 \rangle \psi_0 \|^2_{L^2(\mathbb{R}^d)} & = \sum_{n = 1}^\infty e^{-(\lambda_n - \lambda) t }|\langle f, \psi_n \rangle|^2 \\ \nonumber
& \leq e^{-(\lambda_1 - \lambda) t } \sum_{n = 1}^\infty |\langle f, \psi_n \rangle|^2 \\
& \leq e^{-(\lambda_1 - \lambda) t } \| f\|^2_{L^2(\mathbb{R}^d)}, \label{ineq:parceval}
\end{align}
where we used that $\lambda < \lambda_i$ for any $i \in \mathbb{N}^*$. Taking the limit $t \to +\infty$ both sides yields
\begin{equation*}
 \lim_{t \to +\infty} e^{\lambda t/2} T_t f  = c_0 \psi_0,
\end{equation*}
where $c_0 = \langle f, \psi_0\rangle$.
Since the initial condition of \eqref{eq:spectral-form-phi} does not belong to $L^2(\mathbb{R}^d)$, we use the regularising property of the semi-group. Let $t_0 >0$, by the Feynman-Kac formula, we have that
\begin{equation} \label{def:phi-t0}
    \phi(t_0,x) = T_{t_0} \mathds{1}(x)
    =
    \mathbb{E}\left[
        \exp\left(
            -\int_0^{t_0} V(x+\sqrt{8}B_s)\mathrm{d}s
        \right)
    \right].
\end{equation}
 Consider the set 
\begin{equation*}
A_x = \left\{\sup_{s \leq t_0} |\sqrt{8} B_s| \leq |x|/2 \right\}.
\end{equation*}
On $A_x$,
    $|x+\sqrt{8} B_s|\geq|x|/2$ and then 
    $\int_0^{t_0} V(x+\sqrt{8} B_s)\dd s\geq c(t_0|x|^2- 1)$ for some $c>0$. On $A_x^c$ we only use  that $V$ is bounded below, and
    the reflection principle applied to each coordinate gives
    $\mathbb{P}(A_x^c)\leq a e^{- b |x|^2/t_0}$ for some constants $a,b>0$ depending on the dimension $d$. Therefore by \eqref{def:phi-t0},
    \begin{equation*}
        0<\phi(t_0,x) \leq e^{C t_0}\left(e^{-c t_0 |x|^2}+ a e^{- b |x|^2/t_0}\right).
    \end{equation*}
    In particular $\phi(t_0,\cdot)\in L^1\cap L^\infty(\mathbb{R}^d)\subset L^2(\mathbb{R}^d)$.

    At this stage, we know that 
    \begin{equation*}
        E_t \coloneqq  e^{\lambda t/2} T_t f - c_0 \psi_0
    \end{equation*}
    converges to $0$ when $t \to +\infty$ in $L^2(\mathbb{R}^d)$ by \eqref{ineq:parceval} for any $f \in L^2(\mathbb{R}^d)$ and that $\phi(1) \in L^2(\mathbb{R}^d)$. To conclude the step, we show that this convergence holds uniformly. 
    For  $g\in L^2(\mathbb{R}^d)$, using $V\geq-C_V$ and Cauchy--Schwarz inequality we have
    \begin{equation*}
        |T_1g(x)|\leq C \mathbb{E}[|g(x+\sqrt{8}B_1)|]
        =C \int_{\mathbb{R}^d} e^{-|y|^2/16}|g(x+y)|\dd y\leq C \|g\|_{L^2},
    \end{equation*}
    for any $x \in \mathbb{R}^d$ and 
    where $C>0$ is a positive constant wich might have increase. Hence 
    \begin{equation} \label{ineq:Linfty-L2}
        \|T_1g\|_{L^\infty} \leq C \|g\|_{L^2}.
    \end{equation}
    Then, $T_1 E_t \in L^\infty(\mathbb{R}^d)$ since $E_t \in L^2(\mathbb{R}^d)$. We have 
    \begin{align} \nonumber
        T_1 E_t & = T_1 e^{\lambda t/2} T_t f - c_0 T_1 \psi_0 \\
        & = e^{\lambda t/2} T_{t+1} f -  c_0 T_1 \psi_0. \label{eq:T1-Et}
    \end{align}
    Set $f = \phi(1)$, which lies in $L^2(\mathbb{R}^d)$. Then 
    \begin{equation*}
    T_{t+1} f = T_{t+1} \phi(1) = \phi(t+2).
    \end{equation*}
    In addition by the eigenfunction relation
    \begin{equation*}
        T_1 \psi_0 = e^{- \lambda/2} \psi_0.
    \end{equation*}
    By \eqref{ineq:Linfty-L2}, $\psi_0$ thus belongs to $L^\infty(\mathbb{R}^d)$. 
    Combining the two last equalities with \eqref{eq:T1-Et} yields
    \begin{equation} \label{eq:identity-continuous}
        e^{\lambda/2} T_1 E_t = e^{\lambda(t+1) /2} \phi(t+2) - c_0 \psi_0.
    \end{equation}
    The identity holds almost everywhere. Both sides are continuous: $\psi_0$ is continuous by elliptic regularity, and for any $g \in L^2(\mathbb{R}^d)$ the function $T_1 g$ is continuous. Indeed, $T_1 g(x) = \int k(x,y) g(y)\,\mathrm{d}y$ with $0 < k(x,y) \leq C e^{-|x-y|^2/16}$ and $x \mapsto k(x,\cdot)$ is continuous in $L^2(\mathbb{R}^d)$ by dominated convergence. Hence $T_1 E_t$ and $\phi(t+2,\cdot) = T_1 T_t f$ are continuous. Two continuous functions that agree almost everywhere agree everywhere, so the identity \eqref{eq:identity-continuous} holds pointwise.
    
    Hence,
\begin{align*}
    \lim_{t \to +\infty} \sup_{x \in \mathbb{R}^d} \left|e^{\lambda(t+1)/2}\phi(t+2,x)-c_0\psi_0(x)\right|
    & = \lim_{t \to +\infty} \sup_{x \in \mathbb{R}^d} \left|e^{\lambda/2} T_1 E_t (x) \right| \\
    & \leq \lim_{t \to +\infty} C e^{\lambda/2}\|f\|_{L^2}e^{-(\lambda_1-\lambda)t/2} = 0.
\end{align*}
for some constant $C>0$.
Setting $s = t+2$, this means
\begin{equation*}
    e^{\lambda s/2}\phi(s,\cdot) \to e^{\lambda/2}c_0\psi_0
\end{equation*}
uniformly on $ \mathbb{R}^d$ as $s \to +\infty$.
Note that $c_0 = \langle \phi(1), \psi_0\rangle > 0$ since $\phi(1)>0$ and $\psi_0>0$. We may take logarithms and obtain,
locally uniformly,
\begin{equation} \label{eq:conv-v}
    \lim_{s\to+\infty}\left(v(s,x)-\lambda s\right)=-2\ln(c_0\psi_0(x))-\lambda=U(x)-2\ln c_0-\lambda .
\end{equation}
In particular $v(s,x)/s\to\lambda$ as $s\to+\infty$.

    \medskip
    \noindent \textit{Step 6: Convexity of $U$.}
    Subtract $\lambda T$ from both sides of \eqref{ineq:strong-convex-v} (it cancels since
    $\theta+(1-\theta)=1$) and let $T\to+\infty$. By \eqref{eq:conv-v}, the constant $-2\ln c_0$ cancels in the
    same way, so
    \begin{equation*}
        U(x^\theta)\leq\theta U(x^1)+(1-\theta)U(x^2)-\frac\kappa2\theta(1-\theta)|x^1-x^2|^2 .
    \end{equation*}
    Then $U$ is strongly convex, $D^2 U \succcurlyeq \kappa I_d$ which concludes the step and the proof.
\end{proof}

\bibliographystyle{abbrv}
\bibliography{biblio}

\end{document}